\documentclass[12pt]{article}
\usepackage[paperwidth=230mm, paperheight=310mm]{geometry}
\usepackage{graphicx}
\usepackage{amssymb}
\usepackage{mathtools}
\usepackage{amsmath}
\usepackage{enumerate}
\usepackage{amsthm}
\usepackage{amsmath}
\usepackage{float}
\usepackage{hyperref}
\hypersetup{pdfauthor={Ziyi Chen and Jieliang Hong},
  pdftitle={A super-Brownian scaling limit for a self-avoiding branching random walk in four or more dimensions}}
\usepackage{xcolor}   
\usepackage{lineno}
\usepackage{amsmath,amssymb,amsthm}
\usepackage{tikz}
\usetikzlibrary{calc}
\tikzset{
  sir branch/.style={
    line width=.7pt,
    line cap=round,
    line join=round
  },
  sir case/.style={
    sir branch,
    dash pattern=on 2.5pt off 2pt,
    shorten <=5pt,
    shorten >=1pt
  },
  sir text/.style={
    font=\small,
    inner sep=2pt,
    outer sep=1pt
  }
}

\makeatletter
\renewenvironment{proof}[1][\proofname]{%
   \par\pushQED{\qed}\normalfont%
   \topsep6\p@\@plus6\p@\relax
   \trivlist\item[\hskip\labelsep\bfseries#1\@addpunct{.}]%
   \ignorespaces
}{%
   \popQED\endtrivlist\@endpefalse
}
\makeatother

\newtheorem{theorem}{Theorem}
\newtheorem{proposition}[theorem]{Proposition}
 \numberwithin{theorem}{section}
 \newtheorem{corollary}[theorem]{Corollary}
\newtheorem{lemma}[theorem]{Lemma}
\newtheorem{mydef}[theorem]{Definition}

\numberwithin{equation}{section}

\renewcommand{\P}{\mathbb{P}}
\newcommand{\E}{\mathbb{E}}
\newcommand{\R}{\mathbb{R}}

\newcommand{\Z}{\mathbb{Z}}

\newcommand{\N}{\mathbb{N}}

\newcommand{\cA}{\mathcal A}

\newcommand{\cI}{\mathcal I}

\newcommand{\cN}{\mathcal{N}}

\newcommand{\cH}{\mathcal{H}}

\newcommand{\cF}{\mathcal F}
\newcommand{\cM}{\mathcal M}

\newcommand{\cG}{\mathcal G}
\newcommand{\cW}{\mathcal W}

 \newcommand{\nn}{\nonumber}
 \newcommand{\no}{\noindent}

\begin{document}

\author{Ziyi Chen$^{\dagger}$ \qquad Jieliang Hong$^{*}$\\[.55em]
  \small\itshape Department of Mathematics, Southern University of Science and Technology,\\
  \small\itshape Shenzhen, China\\[.35em]
  \small $^{\dagger}$\,E-mail: \texttt{12431004@mail.sustech.edu.cn}\\
  \small $^{*}$\,E-mail: \texttt{hongjl@sustech.edu.cn}}
\title{A super-Brownian scaling limit for a self-avoiding branching random walk in four or more dimensions}
\date{}
\maketitle
\begin{NoHyper}
\makeatletter
\long\def\@makefntext#1{\noindent#1}
\makeatother
\renewcommand{\thefootnote}{}
\footnotetext{This work was supported by the National Natural Science Foundation of China (Grant No.~12571150).\par
}
\end{NoHyper}
\begin{abstract}
We prove a functional scaling limit for the discrete-time self-avoiding branching random walk introduced by Hong for range-$R$ bond percolation. The process suppresses births at sites occupied in earlier generations and retains all successful births at a new site. For $d\geq4$, set $N_R=R^4/\log R$ when $d=4$ and $N_R=R^d$ when $d\geq5$, and take the unrestricted offspring mean to be $1+\theta/N_R$. We accelerate time by $N_R$, divide positions by $\sqrt{N_R}$, and give each particle mass $1/N_R$. If the rescaled deterministic initial measures converge weakly to a finite nonatomic measure, the rescaled process converges in law on path space to super-Brownian motion started from that measure, with branching rate $1$, diffusion coefficient $1/3$, and drift $\theta-b_d$. We show that the cumulative birth losses in two coupled branching random walks have the same first-order approximation, uniformly on bounded time intervals. Its coefficient is the constant $b_d$ from Hong's lower-bound analysis, with $b_4=9/(2\pi^2)$ and a convergent random-walk series for $d\geq5$.
\end{abstract}

\tableofcontents

\section{Introduction}

In the study of range-$R$ bond percolation, Hong \cite{Hong25} introduced a discrete-time branching random walk in which a birth is suppressed whenever its destination has already been occupied by the process. The restriction uses the ranges of all the preceding generations of the population. In the coupling of \cite[Lemma~2.3]{Hong25}, the range of this branching system contains the range of the discrete-time SIR epidemic associated with bond percolation. This comparison allows one to use a first-moment estimate for the branching system to prove a lower bound for the critical percolation probability in dimensions four, five and six. The question in \cite[Remark~2.5]{Hong25} concerns the process itself. Does the rescaled population converge to super-Brownian motion in every dimension $d\geq4$? We prove this convergence and identify the contribution of the suppressed births to the limiting drift.

For $R\in\N$ with $R\geq2$, let $\Z_R^d=\Z^d/R$. We write $x\sim y$ when $0<\|x-y\|_\infty\leq1$, and set
\begin{equation}\label{e1.1}
\cN(x)=\{y\in\Z_R^d:y\sim x\},\qquad V(R)=|\cN(0)|=(2R+1)^d-1.
\end{equation}
If $\mu$ is a finite counting measure on $\Z_R^d$, write $\mu(x)=\mu(\{x\})$, $\mu(\phi)=\int\phi\,d\mu$, and $S(\mu)=\{x:\mu(x)>0\}$. In particular, $\mu(1)$ counts particles with multiplicity. We write $M_p(\Z_R^d)$ for the space of such counting measures.

\begin{mydef}\label{d1.1}
Let $\widetilde Z_0$ be a deterministic finite counting measure on $\Z_R^d$. At time $n$, index the particles at $x$ by $i=1,\ldots,\widetilde Z_n(x)$. Conditional on the history through generation $n$, the birth variables $B_{n,x,i}(y)$, indexed by these particles and their respective neighbours $y\in\cN(x)$, are independent Bernoulli variables with parameter $p(R)$. Set
\begin{equation}\label{e1.2}
\widetilde R_n=\sum_{k=0}^n\widetilde Z_k,\qquad
\widetilde Z_{n+1}(y)
=\mathbf 1_{\{y\notin S(\widetilde R_n)\}}
  \sum_{x\sim y}\sum_{i=1}^{\widetilde Z_n(x)}B_{n,x,i}(y).
\end{equation}
The process $(\widetilde Z_n,n\geq0)$ is the self-avoiding branching random walk.
\end{mydef}

The history before generation zero is empty. The forbidden set for births into generation $n+1$ includes the sites occupied by generation $n$. All birth variables for that step are tested against the same set $S(\widetilde R_n)$. Thus if two particles both give birth at a site outside $S(\widetilde R_n)$, there are two particles at that site in generation $n+1$, and each has its own birth variables at the next step. A site can be occupied in at most one generation, with arbitrary multiplicity in that generation. With a single initial particle at the origin, \eqref{e1.2} gives the self-avoiding branching random walk studied in \cite[Sections 2 and 3]{Hong25}.

For the associated discrete-time epidemic, let $\eta_n$ be the set of newly infected sites at time $n$, and let $\rho_n$ be the set of sites infected before time $n$. Starting with $\rho_0=\varnothing$, the susceptible sites at time $n$ are those outside $\rho_n\cup\eta_n$. An infected site attempts to infect its neighbours independently with probability $p(R)$, and each susceptible site reached by at least one successful attempt is included once in $\eta_{n+1}$. Identifying finite sets with their counting measures gives the history convention
\[
\rho_n=\sum_{k=0}^{n-1}\eta_k,\qquad S(\rho_n+\eta_n)=\bigcup_{k=0}^n\eta_k.
\]
In the comparison of \cite[Lemma~2.3]{Hong25}, the inclusions are for these cumulative sets of sites. In \eqref{e1.2} the full counting measure at each generation is needed to determine the births at the next step.

Consider the unrestricted branching random walk obtained by retaining every successful birth variable. Its offspring distribution is $\mathrm{Bin}(V(R),p(R))$. Write $m_R=V(R)p(R)$, and let $\cF_n$ denote the history up to generation $n$ in the construction of~\eqref{e1.2}. The conditional mean change of the total population in the self-avoiding system is
\begin{align}\label{e1.3}
\E\big[\widetilde Z_{n+1}(1)-\widetilde Z_n(1)\mid\cF_n\big]
&=(m_R-1)\widetilde Z_n(1)\nn\\
&\quad-p(R)\sum_{x\in\Z_R^d}\widetilde Z_n(x)\,|\cN(x)\cap S(\widetilde R_n)|.
\end{align}
The second term is the mean number of births lost to past visits in a single step. When $m_R-1$ is of order $1/N$, the population evolves on the time scale of $N$ generations. To affect the limit on this scale, the fraction of forbidden neighbours of a typical parent has to be of order $1/N$.

The order of the loss in \eqref{e1.3} can be seen from the unrestricted branching random walk. Compare a particle in generation $n$ with another particle in a generation no later than $n$. If their common ancestor is in generation $n-\ell$, there are $\ell$ steps from that ancestor to the first particle and between $0$ and $\ell$ steps to the other particle. The total number $k$ of steps is between $\ell$ and $2\ell$. A walk with such a total length is within distance one of its origin with probability of order $k^{-d/2}$. The corresponding sum over separation times up to $N$ is bounded in $d\geq5$ and grows logarithmically in $d=4$, since
\begin{equation}\label{e1.4}
\sum_{\ell=1}^{[N]}\sum_{k=\ell}^{2\ell}k^{-d/2}
\asymp \sum_{\ell=1}^{[N]}\ell^{1-d/2}.
\end{equation}
Dividing the local count by $V(R)$ gives the order of the fraction of forbidden neighbours from this count. The scales $V(R)\asymp N$ in $d\geq5$ and $V(R)\asymp N\log N$ in $d=4$ balance that fraction with the excess mean. Section~\ref{sec7} makes the pair count precise, including the law of the two displacements at a branching vertex.

Fix $d\geq4$ and $\theta\in\R$. Throughout the paper we use the normalization
\begin{equation}\label{6e1.1}
N=N_R=\begin{cases}
R^d,&d\geq5,\\[1mm]
R^4/\log R,&d=4,
\end{cases}
\end{equation}
and choose $p(R)$ by
\begin{equation}\label{6e1.2}
V(R)p(R)-1=\frac{\theta}{N}
=\begin{cases}
\theta/R^d,&d\geq5,\\[1mm]
\theta\log R/R^4,&d=4.
\end{cases}
\end{equation}
We take $R$ large enough that $0<p(R)<1$. Let $M_F(\R^d)$ denote the space of finite Borel measures on $\R^d$ with the weak topology. For $t\geq0$ set
\begin{equation}\label{5e5.39}
X_t^R=\frac1N\sum_{x\in\Z_R^d}\widetilde Z_{[tN]}(x)\,\delta_{x/\sqrt N},
\end{equation}
where $[tN]=\lfloor tN\rfloor$. The mass of an individual particle is $1/N$, and the time and space scales are $N$ and $\sqrt N$, respectively. Let $D([0,\infty),M_F(\R^d))$ carry the Skorokhod $J_1$ topology. For $k\in\mathbb Z_+\cup\{\infty\}$, let $C_b^k(\mathbb R^d)$ denote the space of bounded continuous functions with bounded continuous partial derivatives up to order $k$.

For a finite measure $X_0$, a super-Brownian motion started from $X_0$ with branching rate $\gamma$, diffusion coefficient $\sigma^2$, and drift $a$ is the continuous measure-valued process characterized by the following martingale problem. For every $\phi\in C_b^2(\R^d)$,
\begin{align}\label{5e10.25}
M_t(\phi)&=X_t(\phi)-X_0(\phi)
-\int_0^t X_s\left(\frac{\sigma^2}{2}\Delta\phi+a\phi\right)ds,\nn\\
\langle M(\phi)\rangle_t&=\gamma\int_0^t X_s(\phi^2)\,ds.
\end{align}
Here $M(\phi)$ is a continuous square-integrable martingale on each bounded time interval. For this martingale characterization and the bounded-pointwise core for the Brownian generator, see \cite[Example~II.2.4, Theorem~II.5.1(a) and Remark~II.5.13]{Per02}. The diffusion coefficient in our limit comes from the step distribution. By the symmetries of~\eqref{e1.1}, a step uniform on $\cN(0)$ is centred, with diagonal covariance matrix. Each diagonal entry is
\[
\frac{(2R+1)^d}{V(R)}\frac{1}{2R+1}\sum_{j=-R}^R\frac{j^2}{R^2}
=\frac{(2R+1)^d}{V(R)}\frac{R+1}{3R}\longrightarrow\frac13.
\]
The offspring variance of the unrestricted walk is $m_R(1-p(R))\to1$. The drift includes a correction due to the loss in~\eqref{e1.3}.

Let $(u_k,k\geq1)$ be independent random vectors uniform on $[-1,1]^d$, and set $U_k=u_1+\cdots+u_k$. Define
\begin{equation}\label{9ec10.64}
b_4=\frac{9}{2\pi^2},\qquad
b_d=2^{-d}\sum_{\ell=1}^\infty\sum_{k=\ell}^{2\ell}\P(U_k\in[-1,1]^d),\quad d\geq5.
\end{equation}
These are the constants appearing in the self-avoiding branching random walk estimates in \cite{Hong25}. In the double sum, each $k\geq1$ occurs $[k/2]+1$ times. The positive constant $b_d$ measures the rate at which births are lost on the time scale in~\eqref{6e1.1}.

\begin{theorem}\label{5t0}
Let $d\geq4$ and $\theta\in\R$. Suppose that the deterministic initial measures $X_0^R$ in \eqref{5e5.39} converge weakly in $M_F(\R^d)$ to a finite measure $X_0$ with no point masses. Then as $R\to\infty$,
\[
(X_t^R,t\geq0)\ \Rightarrow\ (X_t,t\geq0)\qquad\text{in }D([0,\infty),M_F(\R^d)),
\]
where $X$ is super-Brownian motion started from $X_0$ with branching rate $1$, diffusion coefficient $1/3$, and drift $\theta-b_d$.
\end{theorem}

The no-atoms assumption is used to control collisions between descendants of different initial particles. In fact, set $A_\delta=\{(u,v)\in\R^d\times\R^d:\|u-v\|_\infty\leq\delta\}$. The mass of pairs of initial labels at rescaled distance at most $\delta$, divided by $N^2$, is $(X_0^R\otimes X_0^R)(A_\delta)$. By weak convergence and the Portmanteau theorem,
\begin{equation}\label{e1.10}
\lim_{\delta\downarrow0}\limsup_{R\to\infty}(X_0^R\otimes X_0^R)(A_\delta)
\leq (X_0\otimes X_0)\{(u,v):u=v\}=0.
\end{equation}
Lemma~\ref{SIR-lemma5.1} uses \eqref{e1.10} for the nearby initial labels and a random-walk tail bound for the other pairs. The weak limit of the initial condition specifies how the macroscopic mass in Theorem~\ref{5t0} is distributed.

We follow the method of Hong \cite[Section~1.2]{Hong26} for the continuous-time SIR epidemic, based on the branching random walk approximations of Durrett and Perkins \cite{DP99}. Start an unrestricted branching random walk $Z^0$ from $\widetilde Z_0$, with a common set of possible child labels and birth variables for the processes to be compared. Write $R_n^j=\sum_{k=0}^n Z_k^j$ for the cumulative counting measure of $Z^j$. For each $j\geq1$, take $Z_0^j=Z_0^0$ and form $Z_{n+1}^j$ from the offspring of the surviving parents of $Z_n^j$ by suppressing births onto $S(R_n^{j-1})$. The support of $R_n^{j-1}$ is determined by time $n$. Marks for generation $n+1$ are shared between processes whenever the corresponding parent label occurs in both.

\begin{lemma}\label{l1.3}
On this coupling, for all $n\geq0$,
\begin{equation}\label{5e1.2}
Z_n^1\leq\widetilde Z_n\leq Z_n^2\leq Z_n^0.
\end{equation}
The inequalities hold for the sets of surviving labels and hence for the counting measures.
\end{lemma}
\begin{proof}
Each process is obtained by suppressing births of $Z^0$, so its labels are a subset of those of $Z^0$ in each generation. In particular $S(\widetilde R_n)\subseteq S(R_n^0)$ for all $n$. Every child label retained by $Z^1$ has a successful birth mark and is born outside $S(R_n^0)$. Starting with the common initial labels, induction gives its survival in $\widetilde Z$, since the parent survives in $\widetilde Z$ and the destination is outside $S(\widetilde R_n)$. This gives $S(R_n^1)\subseteq S(\widetilde R_n)$ for all $n$. Induction in the other direction gives survival in $Z^2$ of each child retained in $\widetilde Z$, since its parent survives in $Z^2$ and its destination is outside $S(R_n^1)$. This proves \eqref{5e1.2}.
\end{proof}

In the stopping-time notation $\zeta_\beta(\mu)$ of Section~2, the path used for $\widetilde Z$ is $\mu_n=\widetilde R_n$. The test for the birth of the ancestor of $\beta$ in generation $m$ uses $S(\widetilde R_{m-1})$. For $j=0,1,2$, write the rescaled versions of the approximations as
\begin{equation}\label{5e1.7}
X_t^{j,R}=\frac1N\sum_{x\in\Z_R^d}Z_{[tN]}^j(x)\,\delta_{x/\sqrt N}.
\end{equation}
The unrestricted process has the following limit.

\begin{proposition}\label{p1.4}
Let $d\geq4$ and $\theta\in\R$. If the deterministic initial measures $X_0^{0,R}$ converge weakly to $X_0$ in $M_F(\R^d)$, then $X^{0,R}$ converges in distribution in $D([0,\infty),M_F(\R^d))$ to super-Brownian motion with initial measure $X_0$, branching rate $1$, diffusion coefficient $1/3$, and drift $\theta$.
\end{proposition}

Frei and Perkins considered this branching random walk with all initial particles at the origin and nonnegative drift \cite{FP16}. Section~2 proves Proposition~\ref{p1.4} for the initial measures and drift parameters stated here. The two propositions needed for the self-avoiding process concern $X^{1,R}$ and $X^{2,R}$.

\begin{proposition}\label{DP-prop1}
Under the hypotheses of Theorem~\ref{5t0}, for every $T>0$,
\[
\E\left[\sup_{0\leq t\leq T}\big|X_t^{2,R}(1)-X_t^{1,R}(1)\big|\right]\longrightarrow0.
\]
\end{proposition}

\begin{proposition}\label{DP-prop2}
Under the hypotheses of Theorem~\ref{5t0}, $X^{1,R}$ converges in distribution in $D([0,\infty),M_F(\R^d))$ to the super-Brownian motion in that theorem.
\end{proposition}

\begin{proof}[Proof of Theorem~\ref{5t0}]
By \eqref{5e1.2}, we have $0\leq X_t^R-X_t^{1,R}\leq X_t^{2,R}-X_t^{1,R}$ as measures. Proposition~\ref{DP-prop1} therefore gives, for every $T>0$,
\[
\E\left[\sup_{0\leq t\leq T}\|X_t^R-X_t^{1,R}\|_{\rm TV}\right]
\leq\E\left[\sup_{0\leq t\leq T}\big(X_t^{2,R}(1)-X_t^{1,R}(1)\big)\right]\longrightarrow0,
\]
where $\|\cdot\|_{\rm TV}$ is the total variation norm. This gives convergence to zero in probability of the uniform distance on $[0,T]$ in the bounded Lipschitz metric for weak convergence. Since the limit in Proposition~\ref{DP-prop2} has continuous paths and $T$ is arbitrary, $X^R$ has the same limit in $D([0,\infty),M_F(\R^d))$.
\end{proof}

The main estimate for both propositions identifies the accumulated conditional mean of the suppressed births. For $j=1,2$ and $\phi\in C_b^3(\R^d)$, the collision term $K_t^j(\phi)$ in Section~2 can be written as
\[
K_t^j(\phi)=\frac{p(R)}{N}\sum_{n=0}^{[tN]-1}\sum_{x\in\Z_R^d} Z_n^j(x)
\sum_{y\in\cN(x)\cap S(R_n^{j-1})}\phi\left(\frac{y}{\sqrt N}\right).
\]
Indeed, each particle at $x$ has exactly one possible child at each neighbour $y$. If $y$ belongs to the forbidden set at time $n$, the contribution of this suppressed birth to $K_{(n+1)/N}^{j}(\phi)$ is $p(R)\phi(y/\sqrt N)/N$. Theorem~\ref{SIR-theorem6.1} shows that, uniformly on bounded intervals in $L^1$, both $K_t^1(\phi)$ and $K_t^2(\phi)$ are approximated by
\[
b_d\int_0^t X_s^{1,R}(\phi)\,ds.
\]
In particular, $\E\sup_{t\le T}|K_t^2(\phi)-K_t^1(\phi)|\to0$ for each $T<\infty$. Taking $\phi=1$ controls the difference of the two loss terms in the mass equation of Proposition~\ref{DP-prop1}. In the equation for $X^{1,R}$ itself the loss enters with a minus sign, changing the drift from $\theta$ to $\theta-b_d$.

We describe the source of the coefficient in this estimate. Let $S_k^R$ be the sum of $k$ independent steps uniform on $\cN(0)$. For pairs sharing a common ancestor within the most recent $\tau_N$ generations, the normalized first moment in \eqref{e7.first-moment-exact} differs by $o(1)$ as $R\to\infty$ from the sum
\[
\frac{N}{V(R)}\sum_{\ell=1}^{\tau_N}\sum_{k=\ell}^{2\ell}\P(S_k^R\in[-1,1]^d).
\]
At finite $R$, \eqref{e7.first-moment-exact} retains the offspring-mean weights and a correction for the two distinct displacements at a split. Estimate \eqref{e7.first-moment-error} controls these two effects, and \eqref{e7.constant-reduction} gives the displayed approximation. The indices have the interpretation in \eqref{e1.4}. The first branch has length $\ell$ and the second branch can end at any of the $\ell+1$ generations starting from the common ancestor. The factor $N/V(R)$ comes from averaging over the possible directions and then counting the number of generations per unit time. When $d\geq5$, $N/V(R)\to2^{-d}$. For each fixed $k$, $S_k^R$ converges in distribution to $U_k$ and the boundary of $[-1,1]^d$ has zero $U_k$-probability. The bound $C(1+k)^{-d/2}$ on the neighbourhood probabilities justifies summing these limits, by~\eqref{e1.4}.

In four dimensions the logarithm comes from the range $1\ll\ell\leq\tau_N$. The local limit estimate of \cite[Lemma~5.2(i)]{Hong25} gives the leading term $16(2\pi/3)^{-2}k^{-2}$ for $\P(S_k^R\in[-1,1]^4)$. Since $\sum_{k=\ell}^{2\ell}k^{-2}=1/(2\ell)+O(\ell^{-2})$ and $N/V(R)\sim1/(16\log R)$, the logarithmic part of the random-walk sum is
\[
\frac{1}{16\log R}\,16(2\pi/3)^{-2}\,\frac12\log\tau_N
=\frac{9}{8\pi^2}\frac{\log\tau_N}{\log R}.
\]
Here $\tau_N=[N/\log N]$ for $d=4$, so $\log\tau_N/\log R\to4$. This gives $b_4$ in \eqref{9ec10.64}. Section~\ref{sec7} controls the error in the first-moment calculation and bounds the second moment of the local collision count.

Section~\ref{SIR-section4} first bounds the cumulative loss using pairs of labels in the unrestricted branching random walk. Section~\ref{SIR-section5} shows that collisions between distinct initial families and between distant relatives have vanishing contribution, which permits the restriction to close relatives in Section~\ref{SIR-section6}. For a fixed parent, a neighbouring site visited by $k$ close relatives gives an excess of $(k-1)^+$ when the site count is replaced by the label count. Bounding this excess by $k(k-1)$ leads to a sum over the parent and two relatives occupying that site. This gives the three-label estimate used in Lemma~\ref{SIR-lemma6.3}.

Section~\ref{SIR-section6} also replaces the survival tests on the two labels at their respective generations by tests at generation $n-\tau_N$, with the errors controlled in Section~\ref{sec8}. The two labels then share the same ancestral label, say $\alpha$, at the testing time. For $j=1$ the two tests ask for survival of $\alpha$ in $Z^1$ and $Z^0$, and for $j=2$ they ask for survival in $Z^2$ and $Z^1$. In each case the joint condition is survival of $\alpha$ in $Z^1$, by \eqref{5e1.2}. This explains why the two approximations have the same leading loss term.

After the location of the test function is also moved to $Y^\alpha$, different labels $\alpha$ give conditionally independent contributions from unrestricted descendant trees. The centering in \eqref{e6.family-centered-sum} subtracts $b_d^\tau$ times the number of descendants in generation $n$ from the local collision count of the family. The second moment of the centered contribution of one family is bounded by $C\tau_N$. There are $O(N)$ such labels in expectation at each testing time. Taking the square root of the bound for their centered sum, summing over at most $[TN]$ generations, and using the normalization $N^{-2}$ in \eqref{e6.family-centered-sum} bounds the accumulated error in $L^1$ by $C\sqrt{\tau_N/N}$. The final time shift replaces the resulting weighted descendant count by the integral of $X^{1,R}$.

Section~2 gives the martingale decomposition and proves Propositions~\ref{p1.4}--\ref{DP-prop2} from the estimates for its terms. Appendix~\ref{app:four-easy} contains the drift, diffusion and martingale estimates used there.

\no {\bf Convention on constants.} A constant of the form $C(a,b,\dots)$ depends on the indicated parameters. Constants denoted by $C,C_d,c,c_d,\dots$ may change from line to line. They may depend on $d$, the drift parameter $\theta$, the time horizon $T$, and the test function $\phi$. Dependence on the initial mass is displayed in the estimates.

\clearpage

\section{Outline of the proof}

Let \(d\ge4\) and \(\theta\in\mathbb R\). Our processes take values on \(\mathbb Z_R^d\). Set
\begin{equation}\label{6e1.3}
N=N_R:=
\begin{cases}
R^d,&d\ge5,\\[1mm]
R^4/\log R,&d=4.
\end{cases}
\end{equation}
We always take \(R\ge2\) sufficiently large that \(N>2|\theta|\).

Define
\begin{align}\label{6e1.4}
p(R)=\frac{1+\frac{\theta}{N}}{V(R)}.
\end{align}
 We first introduce a labelling system for our branching random walks. Let \[\cI=\cup_{n=0}^\infty \N\times \{1,\cdots, V(R)\}^n.\]
 We collect various notations for the labeling system that will be used frequently below:
\begin{itemize}
\item If $\beta=(\beta_0, \beta_1, \cdots, \beta_n)\in \cI$, we set $|\beta|=n$ to be the generation of $\beta$. 
\item Write $\beta|i=(\beta_0, \cdots, \beta_i)$ for each $0\leq i\leq |\beta|$. For $|\beta|\geq1$ its parent is $\pi\beta=\beta|(|\beta|-1)$.
\item For each $|\beta|=n$ with some $n\geq 0$, set $\beta \vee i=(\beta_0, \beta_1, \cdots, \beta_n, i)$ to be the $i$-th offspring of $\beta$ for $1\leq i\leq V(R)$.
\item For $\beta, \gamma \in \cI$ with $\beta_0=\gamma_0$, let $\beta\wedge \gamma$ be their most recent common ancestor, so that $|\beta\wedge\gamma|=\max\{0\leq k\leq |\beta|\wedge |\gamma|: \beta|k=\gamma|k\}$
\item Write $ \beta\geq \gamma$ if $\beta$ is a descendant of $\gamma$ and $\beta>\gamma$ if it is strict.
\item Write \(\gamma\le\beta\) if \(\gamma=\beta|k\) for some \(0\le k\le|\beta|\), and \(\gamma<\beta\) if additionally \(\gamma\ne\beta\).\\
\end{itemize}
 
For each $\beta\in\cI$, choose the offspring displacements $(W^{\beta\vee i})_{1\le i\le V(R)}$ as a uniform random permutation of $\cN(0)$, independently for different $\beta$. Independently of all these permutations, take i.i.d. Bernoulli variables $\{B^\beta:\beta\in\cI,\ |\beta|>0\}$ with parameter $p(R)$. The mark $B^\beta$ records the success of the birth attempt from $\pi\beta$ to $\beta$.

Let $Z_0^0=\widetilde Z_0=\sum_{i=1}^{|Z_0|}\delta_{x_i}$, where $|Z_0|=|Z_0^0|=\widetilde Z_0(1)$ and the list of initial positions may contain repetitions. Write $\beta\approx n$ if $|\beta|=n$, $\beta_0\le |Z_0|$, and $B^{\beta|i}=1$ for all $1\le i\le n$. For each label $\beta$ with $1\le\beta_0\le |Z_0|$, define its historical path by
\begin{align}\label{5e6.51}
{Y}_k^\beta=x_{\beta_0}+\sum_{i=1}^{|\beta|} 1(i\leq k) W^{\beta|i},  \quad \forall k\geq 0.
\end{align}
We denote its current location by
\begin{align}\label{5e7.31}
{Y}^\beta=
\begin{cases}
x_{\beta_0}+\sum_{i=1}^{|\beta|}  W^{\beta|i}, &\text{ if } \beta\approx |\beta|,\\
\Delta, &\text{ otherwise. }
\end{cases}
\end{align}
If $|\beta|=0$, we let ${Y}^\beta=x_{\beta_0}$ for all $1\leq \beta_0\leq |{Z}_0^0|$ and ${Y}^\beta=\Delta$ otherwise. \\

Throughout the rest of the paper, we only consider $\beta$ with $1\leq \beta_0\leq |{Z}_0^0|$. \(d\ge4\), \(T>0\), \(\theta\in\mathbb R\), and \(\phi\in C_b^3(\mathbb R^d)\) are fixed. We use \(N=N_R\) from \eqref{6e1.3} and assume weak convergence of the deterministic initial measures. The nonatomicity assumption of Theorem~\ref{5t0} is imposed for the collision estimates and the self-avoiding limit. We write \(X_0^0=X_0^{0,R}\); in particular, \(\sup_R X_0^0(1)<\infty\). Let \(\tau_N\) be as in \eqref{e5.10}. Constants \(C\) may depend on \(d,T,\theta,\phi\), but not on \(R\) or the initial condition $X_0^0$. We set $\Delta+w=\Delta$ and assign value zero to empty sums and to summands involving $\Delta$.\\

For any $\phi$, we define
\begin{align}\label{5e1.32}
{Z}_n^0(\phi)=\sum_{|\beta|=n} \phi({Y}^\beta),
\end{align}
where it is understood that $\phi(\Delta)=0$. In this way, ${Z}^0$ gives the empirical distribution of a branching random walk where in generation $n$, each particle gives birth to one offspring to its $V(R)$ neighboring positions independently with probability $p(R)$.

For a path $(\mu_n)_{n\ge0}$ of finite counting measures on $\Z_R^d$, define
\[
\zeta_\beta(\mu)=\inf\{1\leq m\leq |\beta|: Y^{\beta|m} \in S(\mu_{m-1}) \text{ or } B^{\beta|m}=0 \}\wedge (|\beta|+1)
\]
with $\inf\varnothing=\infty$. Thus $\zeta_\beta(\mu)>|\beta|$ precisely when all birth marks on the ancestral line succeed and each birth into generation $m$ lands outside $S(\mu_{m-1})$. Since the displacements of the children of each parent enumerate its neighbours, recursion~\eqref{e1.2} gives, on this probability space,
\[
\widetilde Z_n(\phi)=\sum_{|\beta|=n}\phi(Y^\beta)
            \mathbf1_{\{\zeta_\beta(\widetilde R)>n\}},
\qquad \widetilde R_n=\sum_{k=0}^n\widetilde Z_k .
\]
For $j\geq1$, set $Z_0^j=Z_0^0$. To construct $Z_n^j$ for $n\geq1$, suppress births onto the support of $R_{n-1}^{j-1}=\sum_{k=0}^{n-1}Z_k^{j-1}$, so that
\begin{align}\label{5e1.4}
Z_n^j(\phi)=\sum_{|\beta|=n} \phi(Y^\beta) 1_{\{\zeta_\beta^j>|\beta|\}} \text{ where } \zeta_\beta^{j}=\zeta_\beta(R^{j-1}).
\end{align}
By letting $Z^{-1}\equiv 0$, we get 
\begin{align}\label{5e1.24}
\zeta_\beta^0&=\inf\{1\leq m\leq |\beta|: B^{\beta|m}=0\}\wedge (|\beta|+1).
\end{align}
In this way, we have $\zeta_\beta^0>|\beta|$ if and only if $Y^\beta \neq \Delta$, and so \eqref{5e1.4} continues to hold for $j=0$ (see \eqref{5e1.32}).
This event depends only on the birth marks and is independent of the displacements. Lemma~\ref{l1.3} gives the inclusion of surviving labels in \eqref{5e1.2} for these processes.

For each label $\beta\in\cI$, let $\cH_\beta$ be the $\sigma$-field generated by its ancestral marks through generation $|\beta|$,
\begin{align}\label{5e11.24}
\cH_\beta=\sigma\{B^{\beta\vert m}, W^{\beta\vert m}: 1\leq m\leq \vert \beta\vert \}.
\end{align}
Then \(Y^\beta\) and \(\zeta_\beta^0\) are \(\mathcal H_\beta\)-measurable. For \(n\ge0\) and \(t\ge0\), set
\begin{equation}\label{e2.filtrations}
\mathcal G_n:=\bigvee_{|\beta|\le n}\mathcal H_\beta,
\qquad
\mathcal F_t^N:=\mathcal G_{[tN]}.
\end{equation}
The histories $R_n^j$ and $\widetilde R_n$ are $\mathcal G_n$-measurable. Consequently $\zeta_\beta(R^j)$ and $\zeta_\beta(\widetilde R)$ are stopping times for $(\mathcal G_n)$.

In order to prove Propositions \ref{DP-prop1} and \ref{DP-prop2}, we need to derive the associated martingale problem. For any $j\geq 0$ and $n\geq 0$, by \eqref{5e1.4} we have
\begin{align*}
Z_{n+1}^j(\phi)=&\sum_{|\beta|=n+1} \phi(Y^\beta)1_{\{\zeta_\beta^j>|\beta|\}}=\sum_{|\beta|=n}\sum_{i=1}^{V(R)} \phi(Y^{\beta\vee i})1_{\{\zeta_{\beta\vee i}^j>|{\beta\vee i}|\}}\\
=&\sum_{|\beta|=n} 1_{\{\zeta_\beta^j>|\beta|\}} \sum_{i=1}^{V(R)} \phi(Y^\beta+W^{\beta \vee i})B^{\beta \vee i}1_{\{Y^\beta+W^{\beta \vee i} \notin {S}(R_{n}^{j-1})\}},
\end{align*}
where the last equality follows from $\mathbf1_{\{\zeta_{\beta\vee i}^j>n+1\}} =\mathbf1_{\{\zeta_\beta^j>n\}}B^{\beta\vee i} \mathbf1_{\{Y^\beta+W^{\beta\vee i}\notin S(R_n^{j-1})\}}$ for $|\beta|=n$. Using this identity and \eqref{5e1.4}, we obtain
\begin{align}\label{5e1.5}
&Z_{n+1}^j(\phi)-Z_{n}^j(\phi)=[Z_{n+1}^j(\phi)-\Big(1+\frac{\theta}{N}\Big) Z_{n}^j(\phi)]+\frac{\theta}{N} Z_{n}^j(\phi)\nn\\
=&\sum_{|\beta|=n} 1_{\{\zeta_\beta^j>|\beta|\}} \sum_{i=1}^{V(R)} \Big[\phi(Y^\beta+W^{\beta \vee i})B^{\beta \vee i}1_{\{Y^\beta+W^{\beta \vee i} \notin {S}(R_{n}^{j-1})\}}-\phi(Y^\beta)\frac{1+\frac{\theta}{N}}{V(R)}\Big]+\frac{\theta}{N} Z_{n}^j(\phi)\nn\\
=&\sum_{|\beta|=n} 1_{\{\zeta_\beta^j>|\beta|\}} \sum_{i=1}^{V(R)} \Big[\phi(Y^\beta+W^{\beta \vee i})B^{\beta \vee i}1_{\{Y^\beta+W^{\beta \vee i} \notin {S}(R_{n}^{j-1})\}}-\phi(Y^\beta)B^{\beta \vee i}\Big]\nn\\
&\quad +\sum_{|\beta|=n} 1_{\{\zeta_\beta^j>|\beta|\}} \sum_{i=1}^{V(R)} \Big[\phi(Y^\beta)B^{\beta \vee i} -\phi(Y^\beta) p(R)\Big] +\frac{\theta}{N} Z_{n}^j(\phi),
\end{align}
where in the last equality we have used \eqref{6e1.4}. Rewrite the first term on the right-hand side above as
\begin{align}\label{5e1.6}
&\sum_{|\beta|=n} 1_{\{\zeta_\beta^j>|\beta|\}} \sum_{i=1}^{V(R)} \Big[\phi(Y^\beta+W^{\beta \vee i})B^{\beta \vee i}-\phi(Y^\beta)B^{\beta \vee i}\Big]\nn\\
&+\quad \sum_{|\beta|=n} 1_{\{\zeta_\beta^j>|\beta|\}} \sum_{i=1}^{V(R)} \Big[\phi(Y^\beta+W^{\beta \vee i})B^{\beta \vee i}1_{\{Y^\beta+W^{\beta \vee i} \notin {S}(R_{n}^{j-1})\}}-\phi(Y^\beta+W^{\beta \vee i})B^{\beta \vee i}\Big]\nn\\
=&\sum_{|\beta|=n} 1_{\{\zeta_\beta^j>|\beta|\}} \sum_{i=1}^{V(R)}B^{\beta \vee i} \Big[\phi(Y^\beta+W^{\beta \vee i})-\phi(Y^\beta)\Big]\nn\\
&-\quad \sum_{|\beta|=n} 1_{\{\zeta_\beta^j>|\beta|\}} \sum_{i=1}^{V(R)} \phi(Y^\beta+W^{\beta \vee i})B^{\beta \vee i}1_{\{Y^\beta+W^{\beta \vee i} \in {S}(R_{n}^{j-1})\}}\nn\\
=&\sum_{|\beta|=n} 1_{\{\zeta_\beta^j>|\beta|\}} \sum_{i=1}^{V(R)}B^{\beta \vee i} \Big[\phi(Y^\beta+W^{\beta \vee i})-\phi(Y^\beta)\Big]\nn\\
&+\quad \sum_{|\beta|=n} 1_{\{\zeta_\beta^j>|\beta|\}} \sum_{i=1}^{V(R)} \phi(Y^\beta+W^{\beta \vee i}) (p(R)-B^{\beta \vee i})1_{\{Y^\beta+W^{\beta \vee i} \in {S}(R_{n}^{j-1})\}}\nn\\
&-\quad \Big(1+\frac{\theta}{N}\Big)\sum_{|\beta|=n} 1_{\{\zeta_\beta^j>|\beta|\}} \frac{1}{V(R)}\sum_{i=1}^{V(R)} \phi(Y^\beta+W^{\beta \vee i}) 1_{\{Y^\beta+W^{\beta \vee i} \in {S}(R_{n}^{j-1})\}}.
\end{align}
Now for any $M\geq 1$, we add \eqref{5e1.5} over $0\leq n\leq M-1$ and use \eqref{5e1.6} to arrive at 
\begin{align}\label{5e1.8}
Z_{M}^j(\phi)-Z_0^j(\phi)=&\frac{\theta}{N}\sum_{n=0}^{M-1} Z_{n}^j(\phi)+\sum_{n=0}^{M-1}\sum_{|\beta|=n}\!1_{\{\zeta_\beta^j>n\}} \sum_{i=1}^{V(R)}  \phi(Y^\beta)(B^{\beta \vee i} - p(R))\\
&+\sum_{n=0}^{M-1} \sum_{|\beta|=n}\!1_{\{\zeta_\beta^j>n\}} \sum_{i=1}^{V(R)}B^{\beta \vee i} \Big[\phi(Y^\beta+W^{\beta \vee i})-\phi(Y^\beta)\Big]\nn\\
&+\sum_{n=0}^{M-1} \sum_{|\beta|=n}\!1_{\{\zeta_\beta^j>n\}} \sum_{i=1}^{V(R)} \phi(Y^\beta+W^{\beta \vee i}) (p(R)-B^{\beta \vee i})1_{\{Y^\beta+W^{\beta \vee i} \in {S}(R_{n}^{j-1})\}}\nn\\
&- \Big(1+\frac{\theta}{N}\Big)\sum_{n=0}^{M-1} \sum_{|\beta|=n}\!1_{\{\zeta_\beta^j>n\}} \frac{1}{V(R)}\sum_{i=1}^{V(R)} \phi(Y^\beta+W^{\beta \vee i}) 1_{\{Y^\beta+W^{\beta \vee i} \in {S}(R_{n}^{j-1})\}}.\nn
\end{align}
This is the so-called martingale problem of the branching random walk where the martingale term will be specified below. Before that, by doing a space-time scaling as in \eqref{5e1.7}, we define for any $t\geq 0$ that
\begin{align}\label{5e1.9}
X_{t}^{j}(\phi):=\frac{1}{N}\sum_{x\in \Z_R^d} Z_{[tN]}^j(x)\phi\Big(\frac{x}{\sqrt{N}}\Big)=\frac{1}{N} Z_{[tN]}^j\Big(\phi\Big(\frac{\cdot}{\sqrt{N}}\Big)\Big).
\end{align}
By replacing $\phi$ with $\phi(\frac{\cdot}{\sqrt{N}})$, letting $M=[tN]$ and assigning $1/N$ to both sides in \eqref{5e1.8}, one may arrive at
\begin{align}\label{5e1.11}
&\frac{1}{N} Z_{[tN]}^j\Big(\phi\Big(\frac{\cdot}{\sqrt{N}}\Big)\Big)=\frac{1}{N} Z_{0}^j\Big(\phi\Big(\frac{\cdot}{\sqrt{N}}\Big)\Big)+\frac{1}{N}\frac{\theta}{N}\sum_{n=0}^{[tN]-1} Z_{n}^j(\phi(\frac{\cdot}{\sqrt{N}}))\nn\\
&\quad +\frac{1}{N}\sum_{n=0}^{[tN]-1}\sum_{|\beta|=n} 1_{\{\zeta_\beta^j>|\beta|\}} \phi\Big(\frac{Y^\beta}{\sqrt{N}}\Big) \sum_{i=1}^{V(R)}(B^{\beta\vee i}-p(R))\nn\\
&\quad +\frac{1}{N}\sum_{n=0}^{[tN]-1}\sum_{|\beta|=n} 1_{\{\zeta_\beta^j>|\beta|\}} \sum_{i=1}^{V(R)} B^{\beta \vee i}\Big[\phi\Big(\frac{Y^\beta+W^{\beta\vee i}}{\sqrt{N}}\Big) -\phi(\frac{Y^\beta}{\sqrt{N}}) \Big]\nn\\
&\quad +\frac{1}{N}\sum_{n=0}^{[tN]-1}  \sum_{|\beta|=n} 1_{\{\zeta_\beta^j>|\beta|\}} \sum_{i=1}^{V(R)} \phi\Big(\frac{Y^\beta+W^{\beta\vee i}}{\sqrt{N}}\Big) (p(R)-B^{\beta \vee i})1_{\{Y^\beta+W^{\beta \vee i} \in {S}(R_{n}^{j-1})\}}\nn\\
&\quad -\frac{1}{N}\Big(1+\frac{\theta}{N}\Big)\sum_{n=0}^{[tN]-1} \sum_{|\beta|=n} 1_{\{\zeta_\beta^j>|\beta|\}} \frac{1}{V(R)}\sum_{i=1}^{V(R)} \phi\Big(\frac{Y^\beta+W^{\beta\vee i}}{\sqrt{N}}\Big) 1_{\{Y^\beta+W^{\beta\vee i} \in S(R_{n}^{j-1})\}}.
\end{align}
Use \eqref{5e1.9} to see that the left-hand side term is $X_{t}^{j}(\phi)$ and the first term on the right-hand side is $X_{0}^{j}(\phi)$. Introduce notation for the other terms to rewrite \eqref{5e1.11} as 
\begin{align}\label{5e1.10}
X_{t}^j(\phi)&= X_{0}^j(\phi)+D_t^{1,j}(\phi)+M_{t}^j(\phi)+D_t^{2,j}(\phi)+E_{t}^j(\phi)-K_t^j(\phi),
\end{align}
where $D_t^{1,j}(\phi)$ represents the drift term, $M_{t}^j(\phi)$ the martingale term, $D_t^{2,j}(\phi)$ the diffusion term, $E_{t}^j(\phi)$ the error term and $K_t^j(\phi)$ is the collision term. We note when $j=0$, \eqref{5e1.10} continues to hold since we set $Z^{-1}\equiv 0$ and so $E_{t}^0(\phi)=K_t^0(\phi)=0$. For $j\geq 1,$ the collision term $K_t^j(\phi)$ will be the most difficult one, so we postpone its proof.

\begin{lemma}\label{l2.1}
For any $T>0$, we have
\begin{align*}
\lim_{R\to \infty} \E\Big(\sup_{t\leq T}\Big|D_t^{1,j}(\phi)-\theta\int_0^t X_s^j(\phi)ds\Big|\Big)=0.
\end{align*}
\end{lemma}

\begin{lemma}\label{l2.2}
For each $j\ge0$, the process $(M_{t}^j(\phi))_{t\ge0}$ is a square-integrable $\mathcal{F}_t^N$-martingale with 
\begin{align*}
 \langle M^j(\phi)\rangle_t
  &=
  \Big(1+\frac{\theta}{N}\Big)(1-p(R))
  \frac1{N^2}\sum_{n=0}^{[tN]-1}\sum_{|\beta|=n}
  1_{\{\zeta_\beta^j>|\beta|\}}
  \phi^2\Big(\frac{Y^\beta}{\sqrt N}\Big) \\
  &=
  \Big(1+\frac{\theta}{N}\Big)(1-p(R))
  \int_0^{[tN]/N}X_s^j(\phi^2)\,ds,
\end{align*}
and 
\begin{align*}
 \langle M^2(\phi)-M^1(\phi)\rangle_t
  &=
  \Big(1+\frac{\theta}{N}\Big)(1-p(R))
  \frac1{N^2}\sum_{n=0}^{[tN]-1}\sum_{|\beta|=n}
  \big(1_{\{\zeta_\beta^2>|\beta|\}}
       -1_{\{\zeta_\beta^1>|\beta|\}}\big)
  \phi^2\Big(\frac{Y^\beta}{\sqrt N}\Big) \\
  &=
  \Big(1+\frac{\theta}{N}\Big)(1-p(R))
  \int_0^{[tN]/N}
  \bigl(X_s^2(\phi^2)-X_s^1(\phi^2)\bigr)\,ds .
\end{align*}
\end{lemma}

\begin{lemma}\label{l2.3}
For any $T>0$, we have
\begin{align*}
\lim_{R\to \infty} \E\Big(\sup_{t\leq T}\Big|D_t^{2,j}(\phi)-\int_0^t X_s^j\Big(\frac{\Delta}{6}\phi\Big)ds\Big|\Big)=0.
\end{align*}
\end{lemma}

\begin{lemma}\label{l2.4}
For any $T>0$, we have
\begin{align*}
\lim_{R\to \infty} \E\Big(\sup_{t\leq T}|E_t^{j}(\phi)|\Big)=0.
\end{align*}
\end{lemma}

\begin{lemma}\label{l1.0}
For every $T>0$, there exists a constant $C=C(d,T,\theta)<\infty$ such that, for all sufficiently large \(R\),
\[
\mathbb E\bigg[
 \frac1N\sum_{n=0}^{[TN]-1}\sum_{|\beta|=n}
 \mathbf 1_{\{\zeta^0_\beta>|\beta|\}}
 \frac1{V(R)}\sum_{i=1}^{V(R)}
 \mathbf 1_{\{Y^\beta+W^{\beta\vee i}\in S(R_n^0)\}}
\bigg]
\le C\left(X_0^0(1)+X_0^0(1)^2\right).
\]
\end{lemma}

\medskip
The collision estimate proved in Theorem~\ref{SIR-theorem6.1} is the following.
For $j=1,2$ and every $T>0$,
\begin{align}\label{e2.16}
\lim_{R\to \infty} \E\Big(\sup_{t\leq T} \Big|K_t^j(\phi)-b_d\int_ 0^t X_s^1(\phi) ds\Big|\Big)=0.
\end{align}

\medskip
The proofs of Lemmas~\ref{l2.1}--\ref{l2.4} are given in Appendix~\ref{app:four-easy}.
The proof of Lemma~\ref{l2.4} uses Lemma~\ref{l1.0}, proved in Section~\ref{SIR-section4}.

\medskip

\begin{proof}[Proof of Proposition~\ref{DP-prop1}]
Taking \(\phi\equiv1\) in \eqref{5e1.10}, subtracting the identity for \(j=1\) from that for \(j=2\), and using Lemmas~\ref{l2.1}--\ref{l2.4} and Theorem~\ref{SIR-theorem6.1}, we obtain
\[
\begin{aligned}
X_t^2(1)-X_t^1(1)
=M_t^2(1)-M_t^1(1)+\theta\int_0^t
\bigl(X_s^2(1)-X_s^1(1)\bigr)\,ds
+\widetilde E_t,
\end{aligned}
\]
where, for every \(T>0\),
\[
\mathbb E\Big[
\sup_{0\le t\le T}|\widetilde E_t|
\Big]\longrightarrow0.
\]
Moreover, Lemma~\ref{l2.2} gives
\[
\begin{aligned}
\langle M^2(1)-M^1(1)\rangle_t
=\Big(1+\frac{\theta}{N}\Big)(1-p(R))\int_0^{[tN]/N}
\bigl(X_s^2(1)-X_s^1(1)\bigr)\,ds.
\end{aligned}
\]
Put $G_t=X_t^2(1)-X_t^1(1)\ge0$, $L_t=M_t^2(1)-M_t^1(1)$ and
$e_R=\E\sup_{t\le T}|\widetilde E_t|$. Taking expectations gives
$\E G_t\le e_R+|\theta|\int_0^t\E G_s\,ds$. Gronwall's inequality yields
$\sup_{t\le T}\E G_t\le e_R e^{|\theta|T}$. The bracket formula and Doob's inequality now give
\[
\E\sup_{t\le T}|L_t|\le 2(\E\langle L\rangle_T)^{1/2}
 \le C_T\sqrt{e_R}.
\]
Taking the supremum in the equation for $G$ and then expectations yields
$\E\sup_{t\le T}G_t\le C_T(\sqrt{e_R}+e_R)\to0$.
\end{proof}

\begin{proof}[Proof of Propositions~\ref{p1.4} and~\ref{DP-prop2}]
Fix $j\in\{0,1\}$ and put $a_0=\theta$, $a_1=\theta-b_d$, and
$A_j\phi=\Delta\phi/6+a_j\phi$. For each $\phi\in C_b^3(\R^d)$,
\eqref{5e1.10} gives
\[
 X_t^j(\phi)=X_0^j(\phi)+M_t^j(\phi)+\int_0^tX_s^j(A_j\phi)\,ds
                  +r_t^{j,R}(\phi),\qquad
 \E\sup_{t\le T}|r_t^{j,R}(\phi)|\longrightarrow0 .
\]
For $j=1$ this follows from Lemmas~\ref{l2.1}--\ref{l2.4} and \eqref{e2.16}.
For $j=0$ both $E^0$ and $K^0$ vanish identically, and the drift and diffusion estimates in Appendix~\ref{app:four-easy} use only the uniform bound on initial mass. The case $j=0$ thus applies to every initial measure in Proposition~\ref{p1.4}.

Write $m=1+\theta/N$, $Q_n=Z_n^0(1)$, and $k_T=[TN]$. By
\eqref{eq:four-easy-mass-bound}, $\E\max_{n\le k_T}Q_n^2\le C_TN^2$.
Here and below the constants may depend on $\sup_R X_0^{0,R}(1)$.
For $M=M^j(\phi)$ put $\Delta_{n+1}M=M_{(n+1)/N}-M_{n/N}$.
For each parent $\beta$, centre its number of successful birth marks before
suppression. By \eqref{5e1.11},
\[
 U_\beta=\sum_{i=1}^{V(R)}(B^{\beta\vee i}-p(R)),\qquad
 \Delta_{n+1}M=\frac{1}{N}\sum_{\substack{|\beta|=n\\ \zeta_\beta^j>n}}
             \phi(Y^\beta/\sqrt N)\,U_\beta .
\]
Given $\mathcal G_n$, the surviving labels and their positions are known.
The $U_\beta$ for these parents are independent and centred, with uniformly
bounded second and fourth moments, since the first four factorial moments of
a $\mathrm{Bin}(V(R),p(R))$ variable are bounded by the corresponding powers
of $m$. In the conditional fourth moment of the sum, only terms with one
parent repeated four times or with two parents each repeated twice contribute.
There are at most $Q_n$ surviving parents, so
\[
 \E[(\Delta_{n+1}M)^4\mid\mathcal G_n]
       \le \frac{C_\phi}{N^4}(Q_n+Q_n^2),
 \qquad
 \sum_{n<k_T}\E|\Delta_{n+1}M|^4\le \frac{C_{T,\phi}}{N}.
\]
For every $\eta>0$, the sum of the conditional expectations of
$(\Delta_{n+1}M)^2\mathbf1_{\{|\Delta_{n+1}M|>\eta\}}$ thus tends to zero
in $L^1$, and $\max_{n<k_T}|\Delta_{n+1}M|\to0$ in probability.

For stopping times $\sigma\le\tau\le(\sigma+\delta)\wedge T$, optional sampling
and Lemma~\ref{l2.2} give
\[
 \E|M_\tau-M_\sigma|^2
 =\E(\langle M\rangle_\tau-\langle M\rangle_\sigma)
 \le C_\phi(\delta+N^{-1})\,\E\sup_{t\le T}X_t^0(1).
\]
Aldous' criterion and the bound on the maximum jump yield tightness of $M$
with continuous limit points. For $0\le s<t\le T$ the drift satisfies
\[
 \left|\int_s^t X_u^j(A_j\phi)\,du\right|
 \le (t-s)\|A_j\phi\|_\infty\sup_{u\le T}X_u^0(1).
\]
Thus the drift terms have Lipschitz constants bounded in probability.
The decomposition yields tightness of $X^j(\phi)$ with continuous limit points.

We next prove compact containment for the weak topology on $M_F(\R^d)$.
Let $B_L=\{x:\|x\|_\infty\le L\}$ and let $H_n(L)$ count the unrestricted
particles alive in generation $n$ whose ancestral path, including its initial
point, has left $B_{L\sqrt N}$ by generation $n$. Each child of such a particle
inherits this property, so $m^{-n}H_n(L)$ is a nonnegative submartingale.
Let $S_r^R$ be a walk started from zero with independent steps uniform on
$\cN(0)$. For each initial label, summing over its $V(R)^{k_T}$ possible
lines of descent, each alive with probability $p(R)^{k_T}$ independently
of its displacements, gives
\[
 m^{-k_T}\E H_{k_T}(L)
 =\sum_{i=1}^{|Z_0|}
       \P\!\left(\max_{0\le r\le k_T}\|x_i+S_r^R\|_\infty>L\sqrt N\right).
\]
If $x_i\in B_{L\sqrt N/2}$ this probability is at most $C_dT/L^2$ by the
$L^2$ maximal inequality applied to each coordinate of $S^R$.
Since $NX_{n/N}^0(B_L^c)\le H_n(L)$, the maximal inequality for the
nonnegative submartingale yields, for $\eta>0$,
\[
 \P\!\left(\sup_{t\le T}X_t^0(B_L^c)>\eta\right)
 \le \frac{C_T}{\eta}\left(X_0^0(B_{L/2}^c)+\frac{C_dT}{L^2}X_0^0(1)\right).
\]
The initial measures are uniformly tight by weak convergence. The last
display also holds with $X^j$ on the left, since $X^j\le X^0$. Given
$\varepsilon>0$, choose $L_h\uparrow\infty$ so that the probabilities for
$\eta=2^{-h}$ are bounded by $\varepsilon2^{-h-1}$, $h\ge1$. Choose $K$
so that $\P(\sup_{t\le T}X_t^0(1)>K)<\varepsilon/2$ uniformly in $R$.
The measures $\nu$ with $\nu(1)\le K$ and $\nu(B_{L_h}^c)\le2^{-h}$ for all
$h$ form a compact set by Prokhorov's theorem and lower semicontinuity on
open sets. It contains $X_t^j$ for all $t\le T$ with probability at least
$1-\varepsilon$. Applying the measure-valued tightness criterion
\cite[Theorem~II.4.1]{Per02} with the separating class
$C_c^\infty(\R^d)+\R$ gives tightness of $X^j$ with continuous limit points.

Fix a subsequential limit $X$. Truncation in \eqref{eq:four-easy-mass-bound}
gives $\E\sup_{t\le T}X_t(1)^2<\infty$. For $f\in C_b(\R^d)$, evaluation
against $f$ and time integration of this evaluation are continuous under
$J_1$ at continuous paths. Hence the decomposition for $\phi\in C_b^3(\R^d)$
and Lemma~\ref{l2.2} give the joint convergence
\[
 (X^j,M^j(\phi),\langle M^j(\phi)\rangle)
 \ \Rightarrow\ (X,M(\phi),V(\phi)),
\]
where
\[
 M_t(\phi)=X_t(\phi)-X_0(\phi)-\int_0^tX_s(A_j\phi)\,ds ,
 \qquad
 V_t(\phi)=\int_0^tX_s(\phi^2)\,ds .
\]
Indeed, the bracket prefactor $m(1-p(R))$ tends to one, and moving its upper
endpoint from $[tN]/N$ to $t$ contributes at most
$C_\phi N^{-1}\sup_{s\le T}X_s^0(1)$ on $[0,T]$.

To pass the martingale identities to the limit, write $M^R=M^j(\phi)$
and $[M^R]_t=\sum_{n<[tN]}(\Delta_{n+1}M^R)^2$. The martingale
$[M^R]-\langle M^R\rangle$ satisfies
\[
 \E\big([M^R]_T-\langle M^R\rangle_T\big)^2
       \le\sum_{n<k_T}\E|\Delta_{n+1}M^R|^4,
 \qquad
 \E\langle M^R\rangle_T^2\le C_{T,\phi}\E\sup_{t\le T}X_t^0(1)^2.
\]
The discrete Burkholder--Davis--Gundy inequality now gives
$\sup_R\E\sup_{t\le T}|M_t^R|^4<\infty$. Thus $M_t^R$, $(M_t^R)^2$ and
$\langle M^R\rangle_t$ are uniformly integrable for $t\le T$. For
$0\le t_1\le\cdots\le t_k\le s<t\le T$, multiply the increments on
$[s,t]$ of $M^R$ and $(M^R)^2-\langle M^R\rangle$ by a bounded continuous
function of $(X_{t_1}^j,\ldots,X_{t_k}^j)$ and take expectations.
The expectations vanish before passage to the limit and, by joint
convergence and uniform integrability, also in the limit. A monotone class
argument proves that $M(\phi)$ and $M(\phi)^2-V(\phi)$ are martingales for
the natural filtration of $X$.

Finally, given $\phi\in C_b^2(\R^d)$, convolution with smooth compactly
supported mollifiers gives $\phi_h\in C_b^3(\R^d)$ whose derivatives through
order two are uniformly bounded and converge locally uniformly to those of
$\phi$. At each fixed time the formula for $M(\phi_h)$ converges to
$M(\phi)$ in $L^2$ by dominated convergence and the second moment bound for
$\sup_{t\le T}X_t(1)$. The same argument gives $V_t(\phi_h)\to V_t(\phi)$ in $L^1$.
Both martingale identities therefore extend to $\phi$. This identifies
\eqref{5e10.25} with branching rate $1$, diffusion coefficient $1/3$, and
drift $a_j$. For the Brownian generator $A=\Delta/6$, the class
$C_b^\infty(\R^d)$ is a bounded-pointwise core
\cite[Example~II.2.4 and Remark~II.5.13]{Per02}. The same mass bound
and dominated convergence preserve both martingale identities under bounded
pointwise convergence of $f$ and $Af$, so the identities extend to $D(A)$.
Uniqueness in \cite[Theorem~II.5.1(a)]{Per02} identifies every subsequential
limit, and the assertion follows since $T$ is arbitrary.
\end{proof}

\newpage

\section{Upper bounds for the collision term}
\label{SIR-section4}
In this section we prove Lemma \ref{l1.0}. Fix \(T>0\) and set
\begin{equation}\label{JRT}
J_R(T):=\frac1N\sum_{n=0}^{[TN]-1}\sum_{|\beta|=n}
\mathbf 1_{\{\zeta^0_\beta>|\beta|\}}
\frac1{V(R)}\sum_{i=1}^{V(R)}
\mathbf 1_{\{Y^\beta+W^{\beta\vee i}\in S(R_n^0)\}}.
\end{equation}
Thus, Lemma~\ref{l1.0} aims to prove
\[
\mathbb E[J_R(T)]
\le C\bigl(X_0^0(1)+X_0^0(1)^2\bigr).
\]
By \eqref{5e1.4} and \eqref{5e1.24}, we have $R_n^0=\sum_{k=0}^n Z_k^0$ and $Z_k^0=\sum_{|\gamma|=k} \delta_{Y^\gamma} \mathbf 1_{\{\zeta_\gamma^0>|\gamma|\}}$. Hence
\[
S(R_n^0)
=
\bigl\{Y^\gamma:|\gamma|\le n,\ \zeta^0_\gamma>|\gamma|\bigr\}.
\]
The union bound therefore gives
\begin{align}\label{e4.1}
\mathbb E[J_R(T)]
&\le \frac1{NV(R)}\sum_{n=0}^{[TN]-1}\sum_{|\beta|=n}
\sum_{i=1}^{V(R)}\sum_{|\gamma|\le n}
\mathbb E\Bigl[
\mathbf 1_{\{\zeta^0_\beta>|\beta|\}}
\mathbf 1_{\{\zeta^0_\gamma>|\gamma|\}}
\mathbf 1_{\{Y^\beta+W^{\beta\vee i}=Y^\gamma\}}
\Bigr].
\end{align}
On the event \(\{\zeta_\beta^0>|\beta|,\ \zeta_\gamma^0>|\gamma|\}\), \(Y^\beta,Y^\gamma\ne\Delta\). Since \((W^{\beta\vee1},\ldots,W^{\beta\vee V(R)})\) is a permutation of \(\mathcal N(0)\) and \(-\mathcal N(0)=\mathcal N(0)\), we get
\[
\sum_{i=1}^{V(R)}
\mathbf1_{\{Y^\beta+W^{\beta\vee i}=Y^\gamma\}}
=\mathbf1_{\{Y^\gamma-Y^\beta\in\mathcal N(0)\}}
=\mathbf1_{\{Y^\beta-Y^\gamma\in\mathcal N(0)\}}.
\]
Substituting this into \eqref{e4.1}, we obtain
\begin{align}\label{e4.2}
\mathbb E[J_R(T)]
&\le \frac1{NV(R)}\sum_{n=0}^{[TN]-1}\sum_{|\beta|=n}
\sum_{|\gamma|\le n}
\mathbb P\bigl(
\zeta^0_\beta>|\beta|,\ \zeta^0_\gamma>|\gamma|,
\ Y^\beta-Y^\gamma\in\mathcal N(0)
\bigr).
\end{align}
For $|\beta|=n$ and $|\gamma|\le n$, define
\begin{equation}
\operatorname{nbr}_{\beta,\gamma}(n)
:=\mathbf 1_{\{\zeta^0_\beta>n\}}
  \mathbf 1_{\{\zeta^0_\gamma>|\gamma|\}}
  \mathbf 1_{\{Y^\beta-Y^\gamma\in\mathcal N(0)\}}.
\label{e4.3}
\end{equation}
Then \eqref{e4.2} becomes
\begin{align}\label{e4.2.1}
\mathbb E[J_R(T)]
&\le \frac1{NV(R)}\sum_{n=0}^{[TN]-1}\sum_{|\beta|=n}\sum_{|\gamma|\le n}
\mathbb E [\operatorname{nbr}_{\beta,\gamma}(n)].
\end{align}
Set
\begin{equation}
I(m):=1+\sum_{k=1}^{m}k^{1-d/2},\qquad m\ge0.
\label{e4.4}
\end{equation}
The following estimates are the discrete-time analogues of \cite[Lemma~3.2]{Hong26}.

\medskip

\begin{lemma}\label{SIR-lemma4.1}
For every \(T>0\), there exists $C=C(d,\theta,T)>0$ such that, for all sufficiently large \(R\) and every integer \(0\le n<[TN]\),
\begin{align}
(i)\quad\mathbb E\bigg[
\sum_{|\beta|=n}\sum_{|\gamma|\le n, \gamma_0\neq\beta_0}
\operatorname{nbr}_{\beta,\gamma}(n)
\bigg]
&\le \frac{C(NX_0^0(1))^2}{(1+n)^{d/2-1}},
\label{e4.5}\\
(ii)\quad\mathbb E\bigg[
\sum_{|\beta|=n}\sum_{|\gamma|\le n, \gamma_0=\beta_0}
\operatorname{nbr}_{\beta,\gamma}(n)
\bigg]
&\le CNX_0^0(1) I(n).
\label{e4.6}
\end{align}
\end{lemma}

\begin{proof}[Proof of Lemma~\ref{l1.0} assuming
Lemma~\ref{SIR-lemma4.1}]
By \eqref{6e1.3}, \(V(R)=(2R+1)^d-1\), and \eqref{e4.4}, we obtain
\[
\frac{N}{V(R)}\le
\begin{cases}
C,&d\ge5,\\
C/\log R,&d=4,
\end{cases}
\qquad
I([TN])\le
\begin{cases}
C,&d\ge5,\\
C_T\log N,&d=4.
\end{cases}
\]
Since \(\log N\sim4\log R\) when \(d=4\), further we have
\begin{equation}\label{e4.7}
\frac{NI([TN])}{V(R)}\le C_T.
\end{equation}
Applying \eqref{e4.5} and \eqref{e4.6} to \eqref{e4.2.1}, we obtain
\begin{align*}
\mathbb E[J_R(T)]
&\le \frac{C}{NV(R)}\sum_{n=0}^{[TN]-1}
\left\{
\frac{(NX_0^0(1))^2}{(1+n)^{d/2-1}}+NX_0^0(1)I(n)
\right\}\\
&\le \frac{C(NX_0^0(1))^2I([TN])}{NV(R)}
   +\frac{CNX_0^0(1)[TN]I([TN])}{NV(R)}\\
&=C X_0^0(1)^2\frac{NI([TN])}{V(R)}
  +C X_0^0(1)\frac{[TN]I([TN])}{V(R)}\\
&\le C_T\bigl(X_0^0(1)^2+X_0^0(1)\bigr),
\end{align*}
where the last line uses $[TN]\le TN$ and \eqref{e4.7}.
\end{proof}

\begin{proof}[Proof of Lemma~\ref{SIR-lemma4.1}]
Let $u_1^R,u_2^R,\cdots$ be i.i.d uniform on $\mathcal{N}(0)$. Define $S_k^R=u_1^R+\cdots+u_k^R$, for each $k\ge1$, and set $S_0^R=0$. By \cite[Lemma~5.1]{Hong25}, there exists \(C=C(d)>0\) independent of \(R\), such that
\begin{equation}
\sup_{x\in\mathbb R^d}
\mathbb P\bigl(x+S_k^R\in[-1,1]^d\bigr)
\le \frac{C}{(1+k)^{d/2}},
\qquad k\ge0.
\label{e4.8}
\end{equation}
Writing \(\theta^+:=\max\{\theta,0\}\), \eqref{6e1.4} gives, for \(0\le k\le2[TN]\),
\begin{equation}
(V(R)p(R))^k=\Big(1+\frac{\theta}{N}\Big)^k
\le \exp\Big(\frac{k \theta^+}{N}\Big)
\le e^{2T\theta^+}.
\label{e4.9}
\end{equation}
For fixed \(\beta,\gamma\) with \(|\beta|=n\), \eqref{5e1.24} gives
\[
\{\zeta_\beta^0>n,\ \zeta_\gamma^0>|\gamma|\}
=\bigcap_{i=1}^{n}\{B^{\beta|i}=1\}
\cap\bigcap_{i=1}^{|\gamma|}\{B^{\gamma|i}=1\}.
\]
This event depends only on the birth marks and is independent of all the displacements.

\medskip
\noindent\textit{(i) Distinct initial ancestors.} 
Fix distinct initial labels \(a,b\in\{1,\ldots,NX_0^0(1)\}\) with respective positions \(x_a,x_b\), and labels \(\beta,\gamma\) satisfying \(|\beta|=n\), \(\beta_0=a\), \(|\gamma|=m\le n\), and \(\gamma_0=b\). The variables \(W^{\beta|i}, 1\le i\le n\), and \(W^{\gamma|i}, 1\le i\le m\) have distinct parents and are mutually independent and uniform on \(\mathcal N(0)\). By symmetry of $\mathcal{N}(0)$, conditional on \(\{\zeta_\beta^0>n,\ \zeta_\gamma^0>m\}\), \(Y^\beta-Y^\gamma=x_a-x_b+\sum_{i=1}^n W^{\beta|i}-\sum_{i=1}^m W^{\gamma|i}\) has the same distribution as \(x_a-x_b+S_{n+m}^R\). There are \(V(R)^{n+m}\) such ordered pairs of $(\beta,\gamma)$, each with \(\mathbb P(\zeta_\beta^0>n,\ \zeta_\gamma^0>m)=p(R)^{n+m}\). Thus, \eqref{e4.3} gives
\begin{align*}
\sum_{\substack{|\beta|=n,\\ \beta_0=a}}
 \sum_{\substack{|\gamma|=m,\\ \gamma_0=b}}
 \mathbb E\bigl[\operatorname{nbr}_{\beta,\gamma}(n)\bigr]
 &=\sum_{\substack{|\beta|=n,\\ \beta_0=a}}
 \sum_{\substack{|\gamma|=m,\\ \gamma_0=b}}
 p(R)^{n+m}
 \mathbb P(Y^\beta-Y^\gamma\in\mathcal{N}(0) \mid \zeta_\beta^0>n,\zeta_\gamma^0>m)\\
&\le
(V(R)p(R))^{n+m}
\mathbb P\bigl(x_a-x_b+S_{n+m}^R\in[-1,1]^d\bigr)\\
&\le
\frac{C}{(1+n+m)^{d/2}},
\end{align*}
where the last inequality uses \eqref{e4.9} and the bound in \eqref{e4.8}, which is uniform in \(x_a-x_b\) and hence also holds when \(x_a=x_b\). Summing over $0\le m\le n$ and noticing that there are at most  \((NX_0^0(1))^2\) ordered pairs of distinct initial ancestors $(a,b)$, we obtain
\[
\sum_{a\neq b}\sum_{m=0}^{n}
\sum_{\substack{|\beta|=n,\\ \beta_0=a}}
\sum_{\substack{|\gamma|=m,\\ \gamma_0=b}}
\mathbb E\bigl[\operatorname{nbr}_{\beta,\gamma}(n)\bigr]
\le \sum_{m=0}^{n}\frac{C(NX_0^0(1))^2}{(1+n+m)^{d/2}}
\le \frac{C(NX_0^0(1))^2}{(1+n)^{d/2-1}}.
\]
This proves \eqref{e4.5}.

\medskip
\noindent\textit{(ii) A common initial ancestor.}
Fix an initial ancestor \(a\). The terms with \(\gamma=\beta\) vanish since \(0\notin\mathcal N(0)\); in particular, the sum is zero when \(n=0\). For \(n\ge1\) and \(\gamma\ne\beta\), set \(\alpha=\beta\wedge\gamma\), \(r=|\alpha|\), \(\ell=n-r\), and \(q=|\gamma|-r\), where \(1\le\ell\le n\) and \(0\le q\le\ell\). We first prove
\begin{equation}
\mathbb P\left(
Y^\beta-Y^\gamma\in\mathcal N(0)
\,\middle|\,
\zeta_\beta^0>n,\ \zeta_\gamma^0>|\gamma|
\right)
\le
\frac{C}{(1+\ell+q)^{d/2}}.
\label{e4.10}
\end{equation}
If $q=0$, then $\gamma=\alpha$. Since $\gamma$ is an ancestor of $\beta$, $\{\zeta_\beta^0>n\}\subseteq\{\zeta_\gamma^0>|\gamma|\}.$ On the event $\{\zeta_\beta^0>n\}$, \(Y^\beta-Y^\gamma=\sum_{i=r+1}^{n}W^{\beta|i}\). By \eqref{5e1.24} and \eqref{e4.8},
\[
\begin{aligned}
&\mathbb P\left(
Y^\beta-Y^\gamma\in\mathcal N(0)
\,\middle|\,
\zeta_\beta^0>n,\ \zeta_\gamma^0>|\gamma|
\right)=
\mathbb P\left(S_\ell^R\in\mathcal N(0)\right)\\
&\le
\mathbb P\left(S_\ell^R\in[-1,1]^d\right)
\le
\frac{C}{(1+\ell)^{d/2}}
=
\frac{C}{(1+\ell+q)^{d/2}},
\end{aligned}
\]
Suppose \(q\ge1\), and recall \(\mathcal H_\alpha\) from \eqref{5e11.24}. On \(\{\zeta_\beta^0>n,\ \zeta_\gamma^0>|\gamma|\}\),
\[
Y^\beta-Y^\gamma
=W^{\beta|(r+1)}-W^{\gamma|(r+1)}
+\sum_{i=r+2}^{n}W^{\beta|i}
-\sum_{i=r+2}^{r+q}W^{\gamma|i}.
\]
For distinct \(u,v\in\mathcal N(0)\), conditional on the two first displacements and using symmetry and applying \eqref{e4.8}, we obtain
\begin{align*}
&\mathbb P\left(
Y^\beta-Y^\gamma\in\mathcal N(0)\,\middle|\,\mathcal H_\alpha,\,\zeta_\beta^0>n,\,\zeta_\gamma^0>|\gamma|,\,W^{\beta|(r+1)}=u,\,W^{\gamma|(r+1)}=v\right)\\
&= \mathbb P\left(u-v+S_{\ell+q-2}^R\in\mathcal N(0)\right)
\le\sup_{x\in\mathbb R^d}\mathbb P\left(x+S_{\ell+q-2}^R\in[-1,1]^d\right)\\
&\le\frac{C}{(1+\ell+q-2)^{d/2}}
\le\frac{C}{(1+\ell+q)^{d/2}}.
\end{align*}
The last inequality holds since $\ell+q\ge2$. Taking conditional expectations proves \eqref{e4.10}.

For fixed \(\ell,q\), there are \(V(R)^n\) choices of \(\beta\) with \(\beta_0=a\). If \(q=0\), then \(\gamma=\beta|r\) is determined by \(\beta\). If \(q\ge1\), the first child index after \(\alpha\) must be different on the two lines, giving \((V(R)-1)V(R)^{q-1}\) choices of \(\gamma\). Thus there are at most \(V(R)^{n+q}\) ordered pairs $(\beta,\gamma)$. The variables \(B^{\beta|i}\), \(1\le i\le n\), and \(B^{\gamma|i}\), \(r+1\le i\le r+q\), are \(n+q\) distinct independent Bernoulli variables, so
\[
\mathbb P(\zeta_\beta^0>n,\ \zeta_\gamma^0>|\gamma|)
=p(R)^{n+q}.
\]
Using this count and summing over the \(NX_0^0(1)\) initial ancestors, \eqref{e4.3}, \eqref{e4.9}, \eqref{e4.10}, and \eqref{e4.4} yield 
\begin{align*}
\sum_{1\le a\le NX_0^0(1)}\sum_{\substack{|\beta|=n,\\ \beta_0=a}}
 \sum_{\substack{|\gamma|\le n,\\ \gamma_0=a}}
 \mathbb E\bigl[\operatorname{nbr}_{\beta,\gamma}(n)\bigr]
&\le CNX_0^0(1)\sum_{\ell=1}^{n}\sum_{q=0}^{\ell}
\frac{(1+\theta/N)^{n+q}}{(1+\ell+q)^{d/2}}\\
&\le CNX_0^0(1)\sum_{\ell=1}^{n}
\frac{\ell+1}{(1+\ell)^{d/2}}
\le CNX_0^0(1)I(n). 
\end{align*}
The proof is completed.
\end{proof}

\newpage

\section{Refined estimates for the collision term}
\label{SIR-section5}

We refine Lemma~\ref{SIR-lemma4.1} by showing that collisions between distinct initial ancestors and between distant relatives are negligible. These estimates will justify restricting the collision term to close relatives in the next section.

\subsection{Collisions between distinct initial ancestors}

Define the nonnegative random variables
\begin{equation}
J_0(t):=\frac1{NV(R)}\sum_{n=0}^{[tN]-1}
\sum_{|\beta|=n}
\sum_{\substack{|\gamma|\le n\\~\gamma_0\ne\beta_0}}
\operatorname{nbr}_{\beta,\gamma}(n),
\qquad 0\le t\le T.
\label{e5.1}
\end{equation}

\begin{lemma}\label{SIR-lemma5.1}
Assume $X_0^{0,R}$ is deterministic and converges weakly to a finite measure $X_0$ without atoms. Then for every $T>0$,
\begin{equation}
\lim_{R\to\infty}\mathbb E[J_0(T)]=0.
\label{e5.2}
\end{equation}
\end{lemma}
\begin{proof}
Fix \(T>0\), and write \(X_0^0=X_0^{0,R}\). Recall that
\[
X_0^{0,R}=\frac1N\sum_{a=1}^{NX_0^0(1)}\delta_{x_a/\sqrt N}
\longrightarrow X_0
\quad\text{in }M_F(\mathbb R^d).
\]
In particular, \(\sup_R X_0^0(1)<\infty\). All sums over initial ancestors \((a,b)\) below range over \(1\le a,b\le NX_0^0(1)\). The calculation for distinct initial ancestors in Lemma~\ref{SIR-lemma4.1}, together with \eqref{e4.9}, gives
\begin{equation}
\begin{aligned}
\mathbb E[J_0(T)]
&\le\frac1{NV(R)}\sum_{a\ne b}
\sum_{n=0}^{[TN]-1}\sum_{k=0}^{n}
[V(R)p(R)]^{n+k}
\mathbb P\bigl(x_a-x_b+S_{n+k}^R\in[-1,1]^d\bigr)\\
&\le\frac{C}{NV(R)}\sum_{a\ne b}
\sum_{n=0}^{[TN]-1}\sum_{k=0}^{n}
\mathbb P\bigl(x_a-x_b+S_{n+k}^R\in[-1,1]^d\bigr).
\end{aligned}
\label{e5.3}
\end{equation}
Fix \(\delta>0\). We split the initial pairs $(a,b)$ according to whether \(\|x_a-x_b\|_\infty\le\delta\sqrt N\) or \(\|x_a-x_b\|_\infty>\delta\sqrt N\).

\medskip
Suppose first that \(d\ge5\). By \eqref{e5.3} we have
\begin{align}\label{J0T}
\mathbb E[J_0(T)]
&\le\frac{C}{NV(R)}
\sum_{\substack{a\ne b\\\|x_a-x_b\|_\infty\le\delta\sqrt N}}
\sum_{n=0}^{[TN]-1}\sum_{k=0}^{n}
\mathbb P\bigl(x_a-x_b+S_{n+k}^R\in[-1,1]^d\bigr)\notag\\
&\quad+\frac{C}{NV(R)}
\sum_{\substack{a\ne b\\\|x_a-x_b\|_\infty>\delta\sqrt N}}
\sum_{n=0}^{[TN]-1}\sum_{k=0}^{n}
\mathbb P\bigl(x_a-x_b+S_{n+k}^R\in[-1,1]^d\bigr).
\end{align}
For the first sum, the definition of \(X_0^{0,R}\) gives
\[
\begin{aligned}
\sum_{\substack{a\ne b\\\|x_a-x_b\|_\infty\le\delta\sqrt N}}1
&\le\sum_{a,b}
\mathbf1_{\{\|x_a-x_b\|_\infty\le\delta\sqrt N\}}
=N^2(X_0^{0,R}\times X_0^{0,R})
\bigl(\{(x,y):\|x-y\|_\infty\le\delta\}\bigr).
\end{aligned}
\]
Moreover, by \eqref{e4.8} we have
\[
\begin{aligned}
\sum_{k=0}^{n}
\mathbb P\bigl(x_a-x_b+S_{n+k}^R\in[-1,1]^d\bigr)
&\le C\sum_{k=0}^{n}(1+n+k)^{-d/2}
\le C(1+n)^{1-d/2}.
\end{aligned}
\]
Summing over \(n\) and applying \eqref{e4.7}, we bound the first sum in \eqref{J0T} by
\[
\begin{aligned}
&C\frac{NI([TN])}{V(R)}
(X_0^{0,R}\times X_0^{0,R})
\bigl(\{(x,y):\|x-y\|_\infty\le\delta\}\bigr)\\
&\qquad\le C(X_0^{0,R}\times X_0^{0,R})
\bigl(\{(x,y):\|x-y\|_\infty\le\delta\}\bigr).
\end{aligned}
\]
For the second sum, if \(\|x_a-x_b\|_\infty>\delta\sqrt N\) and \(x_a-x_b+S_{n+k}^R\in[-1,1]^d\), one may notice that
\[
\delta\sqrt N<1+\|S_{n+k}^R\|_\infty
\le1+n+k\le1+2n.
\]
Thus, for all sufficiently large \(R\), the terms in the second sum with \(n<[\delta\sqrt N/4]\) are zero. There are at most \([NX_0^0(1)]^2\) initial pairs $a\neq b$ in the sum. Therefore, the second sum in \eqref{J0T} is bounded by
\[
C\frac{N}{V(R)}X_0^0(1)^2
\sum_{n=[\delta\sqrt N/4]}^{[TN]-1}(1+n)^{1-d/2}
\longrightarrow0,
\]
since \(N/V(R)\le C\), \([\delta\sqrt N/4]\to\infty\), and \(\sum_{n=0}^{\infty}(1+n)^{1-d/2}<\infty\). Therefore
\begin{align*}
\mathbb E[J_0(T)]
&\le C\frac{NI([TN])}{V(R)}
(X_0^{0,R}\times X_0^{0,R})
\bigl(\{(x,y):\|x-y\|_\infty\le\delta\}\bigr)\\
&\quad+C\frac{N}{V(R)}X_0^0(1)^2
\sum_{n=[\delta\sqrt N/4]}^{[TN]-1}(1+n)^{1-d/2}.
\end{align*}
By weak convergence of the product measures and closedness of \(\{(x,y):\|x-y\|_\infty\le\delta\}\), we conclude that
\[
\limsup_{R\to\infty}\mathbb E[J_0(T)]
\le C(X_0\times X_0)
\bigl(\{(x,y):\|x-y\|_\infty\le\delta\}\bigr),
\]
where $C$ is independent of \(\delta\). As \(\delta\downarrow0\), the right-hand side of the above becomes
\[
C(X_0\times X_0)(\{(x,x):x\in\mathbb R^d\})
=C\int X_0(\{x\})\,X_0(dx)=0.
\]
The last equality follows from the atomlessness of $X_0$. This proves the result for \(d\ge5\).

\medskip
Suppose now that \(d=4\).
Set \(L_N:=[N/(\log N)^3]\), and take \(R\) sufficiently large that \(1\le[\delta\sqrt{N}/4]\le L_N<[TN]-1\). For the pairs with \(\|x_a-x_b\|_\infty>\delta\sqrt N\), we further split the generations into \(n\le L_N\) and \(n>L_N\). Thus \eqref{e5.3} gives
\begin{equation}
\begin{aligned}
\mathbb E[J_0(T)]
&\le\frac{C}{NV(R)}
\sum_{\substack{a\ne b\\\|x_a-x_b\|_\infty\le\delta\sqrt N}}
\sum_{n=0}^{[TN]-1}\sum_{k=0}^{n}
\mathbb P\bigl(x_a-x_b+S_{n+k}^R\in[-1,1]^4\bigr)\\
&\quad+\frac{C}{NV(R)}
\sum_{\substack{a\ne b\\\|x_a-x_b\|_\infty>\delta\sqrt N}}
\sum_{n=0}^{L_N}\sum_{k=0}^{n}
\mathbb P\bigl(x_a-x_b+S_{n+k}^R\in[-1,1]^4\bigr)\\
&\quad+\frac{C}{NV(R)}
\sum_{\substack{a\ne b\\\|x_a-x_b\|_\infty>\delta\sqrt N}}
\sum_{n=L_N+1}^{[TN]-1}\sum_{k=0}^{n}
\mathbb P\bigl(x_a-x_b+S_{n+k}^R\in[-1,1]^4\bigr)\\
&=:I_1+I_2+I_3.
\end{aligned}
\label{e5.4}
\end{equation}

\smallskip
\noindent\textit{Estimate of \(I_1\).}
The near-pair estimate used for $d\ge5$ gives
\[
\begin{aligned}
I_1
&\le C\frac{NI([TN])}{V(R)}
(X_0^{0,R}\times X_0^{0,R})
\bigl(\{(x,y):\|x-y\|_\infty\le\delta\}\bigr)\\
&\le C(X_0^{0,R}\times X_0^{0,R})
\bigl(\{(x,y):\|x-y\|_\infty\le\delta\}\bigr),
\end{aligned}
\]
Consequently, we use $X_0^{0,R}\to X_0$ in $M_F(\R^d)$ to see
\[
\limsup_{R\to\infty}I_1
\le C(X_0\times X_0)
\bigl(\{(x,y):\|x-y\|_\infty\le\delta\}\bigr).
\]

\smallskip
\noindent\textit{Estimate of \(I_2\).}
The same bounded-step argument used for $d\ge5$ shows that the terms with \(n<[\delta\sqrt N/4]\) are zero. We may therefore restrict the sum to
\[
[\delta\sqrt N/4]\le n\le L_N,\qquad 0\le k\le n.
\]
We use the random-walk bound
\begin{equation}
\mathbb P(\|S_n^R\|_\infty\ge z)
\le C\exp(-cz^2/n),
\qquad n\ge1,\quad 0<z/n\le\tfrac12,
\label{e5.5}
\end{equation}
where \(c,C>0\) are independent of \(R\). Indeed, for $x\in\mathbb{R}^d$, let $x_q$ denote the $q$-th coordinate of $x, 1\le q\le d$. Then we have \(\mathbb E(S_1^R)_q=0\) and \(|(S_1^R)_q|\le1\).  Taylor's formula gives, for \(|\lambda|\le1/2\),
\[
\mathbb E[\exp\{\lambda(S_1^R)_q\}]
\le1+\tfrac12e^{1/2}\lambda^2.
\]
Independent increments and the exponential Markov inequality with \(\lambda=z/n\in(0,1/2]\) imply
\[
\mathbb P\bigl((S_n^R)_q\ge z\bigr)
\le\exp\!\left\{-\left(1-\tfrac12e^{1/2}\right)z^2/n\right\}.
\]
By the symmetry of $\mathcal{N}(0)$, we get the same bound for $-(S_n^R)_q$. Therefore,
\begin{align*}
\mathbb P(\|S_n^R\|_\infty\ge z)
&\le\sum_{q=1}^d \Big[\mathbb P\bigl((S_n^R)_q\ge z\bigr)+\mathbb P\bigl((S_n^R)_q\le -z\bigr)\Big]\\
&\le 2d\exp\!\left\{-\left(1-\tfrac12e^{1/2}\right)z^2/n\right\},
\end{align*}
which proves \eqref{e5.5}.

\medskip
Put \(z=\sqrt n\log N\). Uniformly in $[\delta\sqrt N/4]\le n\le L_N$ and $0\le k\le n$, we have
\[
\frac{z}{n+k}
\le\frac{\log N}{\sqrt n}
\le\frac{\log N}{\sqrt{[\delta\sqrt N/4]}}
\longrightarrow0,
\qquad R\to\infty.
\]
Moreover, since $L_N\le N/(\log N)^3$, uniformly in $[\delta\sqrt N/4]\le n\le L_N$, we have for all sufficiently large $R$, 
\[
z\le\frac{\sqrt N}{\sqrt{\log N}}
\le\frac{\delta\sqrt N}{2}.
\]
For any initial pair $(a,b)$ in \(I_2\), $\|x_a-x_b\|_\infty>\delta\sqrt{N}$ and  \(x_a-x_b+S_{n+k}^R\in[-1,1]^4\) imply
\[
\|S_{n+k}^R\|_\infty
>\delta\sqrt N-1
\ge\frac{\delta\sqrt N}{2}\ge z.
\]
Hence \eqref{e5.5} gives, uniformly in these initial pairs,
\begin{align*}
\mathbb P\bigl(x_a-x_b+S_{n+k}^R\in[-1,1]^4\bigr)
&\le\mathbb P\bigl(\|S_{n+k}^R\|_\infty\ge\sqrt n\log N\bigr)\\
&\le C\exp\!\left\{-c\frac{n(\log N)^2}{n+k}\right\}\\
&\le C\exp\{-c(\log N)^2\},
\end{align*}
There are at most \((NX_0^0(1))^2\) ordered initial pairs, and \(\sum_{n=0}^{L_N}(n+1)\le CN^2\). Since \(N/V(R)\le C/\log N\), we obtain
\begin{align*}
I_2
&\le C\frac{N}{V(R)}X_0^0(1)^2 \sum_{n=0}^{L_N}\sum_{k=0}^n\exp\{-c(\log N)^2\}\\
&\le \frac{C X_0^0(1)^2N^2}{\log N}
\exp\{-c(\log N)^2\}\longrightarrow0.
\label{e5.6}
\end{align*}

\medskip
\noindent\textit{Estimate of \(I_3\).}
Use \eqref{e4.8} and bound the number of initial pairs by \((NX_0^0(1))^2\) to get
\begin{align*}
I_3
&\le C\frac{N}{V(R)}X_0^0(1)^2
\sum_{n=L_N+1}^{[TN]-1}\sum_{k=0}^{n}(1+n+k)^{-2}\\
&\le\frac{C X_0^0(1)^2}{\log N} \sum_{n=L_N+1}^{[TN]-1}\frac1{n+1}\\
&\le\frac{C X_0^0(1)^2}{\log N}\log\frac{[TN]}{L_N+1}\\
&\le C_T X_0^0(1)^2 \frac{1+\log\log N}{\log N}\longrightarrow0.
\end{align*}

Combining the estimates for \(I_1,I_2,I_3\) yields
\begin{equation}
\limsup_{R\to\infty}\mathbb E[J_0(T)]
\le C(X_0\times X_0)
\bigl(\{(x,y):\|x-y\|_\infty\le\delta\}\bigr),
\label{e5.7}
\end{equation}
with \(C\) independent of \(\delta\). Letting \(\delta\downarrow0\) and using the fact that \(X_0\) has no atoms completes the proof.
\end{proof}

\noindent\textit{The role of nonatomicity in Lemma~\ref{SIR-lemma5.1}.}
Put $M=\lfloor N\rfloor$ initial labels at the origin, so that $X_0^{0,R}\to\delta_0$.
For $d\ge5$ and fixed $T>0$, take just $n=1$ and $|\gamma|=0$ in \eqref{e5.1}. Each living child is adjacent to the other $M-1$ roots. Consequently
\[
\mathbb E J_0(T)\ \ge\ \frac{m_R M(M-1)}{NV(R)}\ \longrightarrow\ 2^{-d}.
\]
In $d=4$, take $\lceil\log N\rceil\le n\le\lfloor\sqrt N\rfloor$ and $0\le k=|\gamma|\le n$.
The two families evolve independently, so the contribution for each $(n,k)$ is
\[
\frac{M(M-1)}{NV(R)}\,m_R^{n+k}\,\mathbb P(S_{n+k}^R\in\mathcal N(0)).
\]
Here $m_R^{n+k}\to1$ uniformly. By \eqref{e7.uniform-local-limit} and the single-site bound preceding \eqref{e7.origin-error}, the probability is at least $c(n+k)^{-2}$ throughout this range for large $R$. Summing first over $k$ gives a lower bound of order $n^{-1}$ for the sum of the probabilities. The sum over $n$ is therefore at least $c'\log N$. Since $N/V(R)\asymp1/\log N$, we again obtain $\liminf_{R\to\infty}\mathbb E J_0(T)>0$. This example concerns the auxiliary count $J_0(T)$, which counts different initial labels at a common site separately.

\subsection{Collisions between distant relatives}

For an integer $\tau\ge1$, define
\begin{equation}
J(t,\tau):=\frac1{NV(R)}\sum_{n=\tau}^{[tN]-1}
\sum_{|\beta|=n}
\sum_{\substack{|\gamma|\le n\\~\gamma_0=\beta_0}}
\operatorname{nbr}_{\beta,\gamma}(n)
\mathbf1_{\{|\beta\wedge\gamma|\le n-\tau\}}.
\label{e5.8}
\end{equation}
Here $\tau$ is measured in generations, not in rescaled time.

\begin{lemma}\label{SIR-lemma5.2}
For any $T>0$, there exists $C=C(d,T,\theta)<\infty$ such that, for every integer $\tau\ge1$ and all sufficiently large $R$,
\begin{equation}
\mathbb E[J(T,\tau)]
\le C X_0^0(1)\frac{N}{V(R)}
\sum_{\ell=\tau}^{[TN]}(1+\ell)^{1-d/2},
\label{e5.9}
\end{equation}
where the constant $C$ is independent of $\tau$.
\end{lemma}

\begin{proof}
If $\tau\ge [TN]$, then $J(T,\tau)=0$, so that we may assume $1\le\tau<[TN]$. Fix an initial ancestor $a$ and a label pair $(\beta,\gamma)$. Set
\[
\alpha=\beta\wedge\gamma,\qquad
\ell=n-|\alpha|,\qquad q=|\gamma|-|\alpha|.
\]
The additional restriction in \eqref{e5.8} is precisely $\ell\ge\tau$, and $0\le q\le\ell$. For fixed $n,\ell,q$, the same counting in the proof of Lemma~\ref{SIR-lemma4.1} gives at most $V(R)^{n+q}$ ordered label pairs $(\beta,\gamma)$ and $\P(Y^\beta\neq\Delta, Y^\gamma\neq\Delta)=p(R)^{n+q}$. Using \eqref{e4.10} and then \eqref{e4.9}, we obtain
\begin{align*}
\mathbb E[J(T,\tau)]
&\le\frac{CNX_0^0(1)}{NV(R)}
\sum_{n=\tau}^{[TN]-1}\sum_{\ell=\tau}^{n}\sum_{q=0}^{\ell}
\frac{(1+\theta/N)^{n+q}}{(1+\ell+q)^{d/2}}\\
&\le\frac{C X_0^0(1)}{V(R)}
\sum_{n=\tau}^{[TN]-1}\sum_{\ell=\tau}^{n}(1+\ell)^{1-d/2}\\
&\le C X_0^0(1)\frac{N}{V(R)}
\sum_{\ell=\tau}^{[TN]}(1+\ell)^{1-d/2},
\end{align*}
\end{proof}

For all sufficiently large $R$, choose
\begin{equation}
\tau_N:=
\begin{cases}
[N/\log N],&d=4,\\[1mm]
[\sqrt N],&d\ge5.
\end{cases}
\label{e5.10}
\end{equation}
Then $\tau_N\to\infty$ and $\tau_N/N\to0$. In particular, for every fixed \(T>0\), \(1\le\tau_N<[TN]\) for all sufficiently large \(R\). Since $\sup_R X_0^{0,R}(1)<\infty$, Lemma~\ref{SIR-lemma5.2} implies
\begin{equation}
\mathbb E[J(T,\tau_N)]\longrightarrow0.
\label{e5.11}
\end{equation}
Indeed, when $d\ge5$,
\[
\frac{N}{V(R)}\sum_{\ell=\tau_N}^{[TN]}(1+\ell)^{1-d/2}
\le C\tau_N^{\,2-d/2}\longrightarrow0.
\]
When $d=4$, since $N/V(R)\le C/\log N$, for sufficiently large $R$,
\[
\frac{N}{V(R)}\sum_{\ell=\tau_N}^{[TN]}\frac1{1+\ell}
\le\frac{C}{\log N}\log\frac{[TN]+1}{\tau_N}
\le\frac{C_T(1+\log\log N)}{\log N}
\longrightarrow0.
\]

\begin{corollary}\label{SIR-corollary5.3}
Under the assumptions of Lemma~\ref{SIR-lemma5.1}, with $\tau_N$ as in \eqref{e5.10},
\begin{equation}
\mathbb E\Big[
\frac1{NV(R)}\sum_{n=0}^{\tau_N-1}
\sum_{|\beta|=n}\sum_{|\gamma|\le n}
\operatorname{nbr}_{\beta,\gamma}(n)
\Big]
\longrightarrow0.
\label{e5.12}
\end{equation}
\end{corollary}

\begin{proof}
Fix $T>0$. For all sufficiently large $R$, $\tau_N\le[TN]$. The terms in \eqref{e5.12} with $\gamma_0\ne\beta_0$ are bounded by $\mathbb E[J_0(T)]$, which tends to zero by Lemma \ref{SIR-lemma5.1}.
For the terms with $\gamma_0=\beta_0$, \eqref{e4.6} and the monotonicity of $I$ give
\begin{align*}
\frac1{NV(R)}\sum_{n=0}^{\tau_N-1}
\mathbb E\Big[
\sum_{|\beta|=n}\sum_{\substack{|\gamma|\le n \\ ~\gamma_0=\beta_0}}
\operatorname{nbr}_{\beta,\gamma}(n)
\Big]
&\le C X_0^0(1)\frac{\tau_N I(\tau_N)}{V(R)}\\
&\le C X_0^0(1)\frac{\tau_N}{N}
\frac{NI([TN])}{V(R)}
\longrightarrow0,
\end{align*}
where the last step follows from \eqref{e4.7} and \eqref{e5.10}. The proof is now complete.
\end{proof}

Together, \eqref{e5.2}, \eqref{e5.11}, and \eqref{e5.12} allow us to discard the initial generations $n<\tau_N$, and for $\tau_N\le n\le [TN]-1$, restrict the sum to pairs satisfying
\[
\beta_0=\gamma_0,\qquad
|\beta\wedge\gamma|>n-\tau_N.
\]
We apply this reduction in the next section.
\newpage

\section{Convergence of the collision term}
\label{SIR-section6}

Recall that for $j=1,2$, the collision term $K_t^j(\phi)$ is given by
\begin{align}
K_t^j(\phi)
&=\frac{1+\theta/N}{NV(R)}
\sum_{n=0}^{[tN]-1}\sum_{|\beta|=n}
\mathbf1_{\{\zeta_\beta^j>n\}}
\sum_{i=1}^{V(R)}
\phi\bigg(\frac{Y^\beta+W^{\beta\vee i}}{\sqrt N}\bigg)
\mathbf1_{\{Y^\beta+W^{\beta\vee i}\in S(R_n^{j-1})\}},
\label{e6.collision}
\end{align}

\medskip
In this section, we prove the following theorem.
\begin{theorem}\label{SIR-theorem6.1}
Under the hypotheses of Theorem~\ref{5t0}, for $j=1,2$, $\phi\in C_b^3(\mathbb R^d)$ and every $T>0$, we have
\[
\lim_{R\to\infty} \mathbb E\bigg[ \sup_{0\leq t\leq T} \bigg| K_t^j(\phi)-b_d\int_0^tX_s^1(\phi)\,ds \bigg| \bigg]=0.
\]
\end{theorem}

To do this, we will approximate $K_t^j(\phi)$ in several steps below. Here is our first step of approximation.
\begin{align}\label{5e1.21}
K_t^{j,0}(\phi)=&\frac{1}{N}\sum_{n=0}^{[tN]-1} \sum_{|\beta|=n} 1_{\{\zeta_\beta^j>|\beta|\}} \frac{1}{V(R)}\sum_{i=1}^{V(R)} \phi\Big(\frac{Y^\beta}{\sqrt{N}}\Big) 1_{\{Y^\beta+W^{\beta\vee i} \in S(R_{n}^{j-1})\}}.
\end{align}

\begin{lemma}\label{SIR-lemma6.1}
For \(j=1,2\) and every \(T>0\),
\begin{equation}
\lim_{R\to\infty}\mathbb E\Big[
\sup_{0\le t\le T}
\left|K_t^j(\phi)-K_t^{j,0}(\phi)\right|
\Big]=0.
\label{e6.first-approximation}
\end{equation}
\end{lemma}

\begin{proof}
Since $\phi\in C_b^3(\R^d)$ and $\mathcal N(0)\subset[-1,1]^d$, we have for any $x\in\mathbb R^d$ and $w\in\mathcal N(0)$,
\begin{align*}
\left|\Big(1+\frac{\theta}{N}\Big)\phi\Big(\frac{x+w}{\sqrt N}\Big)
-\phi\Big(\frac{x}{\sqrt N}\Big)\right|
&\le
\left|\phi\Big(\frac{x+w}{\sqrt N}\Big)
-\phi\Big(\frac{x}{\sqrt N}\Big)\right|
+\frac{|\theta|}{N}\|\phi\|_\infty\\
&\le C\left(N^{-1/2}+N^{-1}\right).
\end{align*}
Every label alive in \(Z_n^j\) is alive in the free process, so
\(\mathbf1_{\{\zeta_\beta^j>n\}}\le\mathbf1_{\{\zeta_\beta^0>n\}}\).
Also \(S(R_n^{j-1})\subseteq S(R_n^0)\) for \(j=1,2\). Thus, with \(J_R(T)\) defined in \eqref{JRT},
\[
\sup_{0\le t\le T}
\left|K_t^j(\phi)-K_t^{j,0}(\phi)\right|
\le C\left(N^{-1/2}+N^{-1}\right)J_R(T).
\]
Taking expectations and applying Lemma~\ref{l1.0}, we obtain
\[
\mathbb E\Big[
\sup_{0\le t\le T}
\left|K_t^j(\phi)-K_t^{j,0}(\phi)\right|
\Big]
\le C\left(N^{-1/2}+N^{-1}\right)
\left(X_0^0(1)+X_0^0(1)^2\right)\longrightarrow0.
\]
\end{proof}

Next we deal with $K_t^{j,0}(\phi)$. Recall that $S(R_n^{j-1})=\{Y^\gamma:|\gamma|\le n,\zeta_\gamma^{j-1}>|\gamma|\}$, for $|\beta|=n$ and $Y^\beta\ne\Delta$, we define
\begin{equation}
\begin{aligned}
\nu^{j-1}(\beta)
&:=\left| \{Y^\beta+w:w\in\mathcal N(0)\} \cap S(R_n^{j-1})\right|\\
&=\left|\left\{Y^\gamma:
|\gamma|\le n, \zeta_\gamma^{j-1}>|\gamma|, Y^\beta-Y^\gamma\in\mathcal N(0)
\right\}\right|,
\end{aligned}
\label{5e1.20}
\end{equation}
and $\nu^{j-1}(\beta)=0$ if $Y^\beta=\Delta$. Thus \(\nu^{j-1}(\beta)\) counts the distinct neighbouring sites of \(Y^\beta\) visited by \(Z^{j-1}\) through generation \(n\). Since $(W^{\beta\vee1},\ldots,W^{\beta\vee V(R)})$ is a permutation of $\mathcal N(0)$, we also have
\[
\sum_{i=1}^{V(R)}
\mathbf1_{\{Y^\beta+W^{\beta\vee i}\in S(R_n^{j-1})\}}
=\sum_{w\in\mathcal N(0)}
\mathbf1_{\{Y^\beta+w\in S(R_n^{j-1})\}}
=\nu^{j-1}(\beta).
\]
Therefore, we may rewrite $K_t^{j,0}(\phi)$ as follows
\begin{equation}
K_t^{j,0}(\phi)
=\frac1{NV(R)}
\sum_{n=0}^{[tN]-1}\sum_{|\beta|=n}
\mathbf1_{\{\zeta_\beta^j>n\}}
\phi\Big(\frac{Y^\beta}{\sqrt N}\Big)
\nu^{j-1}(\beta).
\label{e6.K1}
\end{equation}

\subsection{Restriction to close relatives}

For $|\beta|=n\ge\tau_N$ and $Y^\beta\ne\Delta$, set
\begin{equation}\label{e6.nu-close}
\begin{split}
\nu^{j-1,\tau}(\beta):=
\left|\left\{Y^\gamma: |\gamma|\le n, \gamma_0=\beta_0, \zeta_\gamma^{j-1}>|\gamma|,
Y^\beta-Y^\gamma\in\mathcal N(0), |\beta\wedge\gamma|>n-\tau_N
\right\}\right|,
\end{split}
\end{equation}
and \(\nu^{j-1,\tau}(\beta)=0\) if \(Y^\beta=\Delta\). Define
\begin{equation}
K_t^{j,1}(\phi)
:=\frac1{NV(R)}
\sum_{n=\tau_N}^{[tN]-1}\sum_{|\beta|=n}
\mathbf1_{\{\zeta_\beta^j>n\}}
\phi\Big(\frac{Y^\beta}{\sqrt N}\Big)
\nu^{j-1,\tau}(\beta).
\label{e6.Khat1}
\end{equation}
In particular, $K_t^{j,1}(\phi)=0$ if $[tN]\le\tau_N$.

\begin{lemma}\label{SIR-lemma6.2}
For \(j=1,2\) and every \(T>0\),
\begin{equation}
\lim_{R\to\infty}\mathbb E\Big[
\sup_{0\le t\le T}
\left|K_t^{j,0}(\phi)- K_t^{j,1}(\phi)\right|
\Big]=0.
\label{e6.close-relatives-approximation}
\end{equation}
\end{lemma}

\begin{proof}
Fix $T>0$. By \eqref{e6.K1} and \eqref{e6.Khat1}, for $0\le t\le T$,
\begin{equation}\label{e6.K1-Khat1}
\begin{aligned}
K_t^{j,0}(\phi)- K_t^{j,1}(\phi)
&=
\frac1{NV(R)}
\sum_{n=0}^{([tN]\wedge\tau_N)-1}
\sum_{|\beta|=n}
\mathbf1_{\{\zeta_\beta^j>n\}}
\phi\Big(\frac{Y^\beta}{\sqrt N}\Big)
\nu^{j-1}(\beta)\\
&~+
\frac1{NV(R)}
\sum_{n=\tau_N}^{[tN]-1}
\sum_{|\beta|=n}
\mathbf1_{\{\zeta_\beta^j>n\}}
\phi\Big(\frac{Y^\beta}{\sqrt N}\Big)
\bigl(\nu^{j-1}(\beta)-\nu^{j-1,\tau}(\beta)\bigr).
\end{aligned}
\end{equation}
For $|\beta|=n\ge\tau_N$, the definitions in \eqref{5e1.20} and \eqref{e6.nu-close}, together with $\zeta_\beta^j\le\zeta_\beta^0$ and $\zeta_\gamma^{j-1}\le\zeta_\gamma^0$, give
\begin{equation}\label{e6.v1}
\begin{aligned}
0
&\le
\mathbf1_{\{\zeta_\beta^j>n\}}
\bigl(\nu^{j-1}(\beta)-\nu^{j-1,\tau}(\beta)\bigr)\\
&\le
\sum_{\substack{|\gamma|\le n\\\gamma_0\ne\beta_0}}
\operatorname{nbr}_{\beta,\gamma}(n)
+
\sum_{\substack{|\gamma|\le n\\\gamma_0=\beta_0}}
\operatorname{nbr}_{\beta,\gamma}(n)
\mathbf1_{\{|\beta\wedge\gamma|\le n-\tau_N\}}.
\end{aligned}
\end{equation}
For every $n\ge0$ and $|\beta|=n$, we also have
\begin{equation}\label{e6.v2}
\mathbf1_{\{\zeta_\beta^j>n\}}\nu^{j-1}(\beta)
\le
\sum_{|\gamma|\le n}\operatorname{nbr}_{\beta,\gamma}(n),
\end{equation}
where $\operatorname{nbr}_{\beta,\gamma}(n)$ is defined in \eqref{e4.3}. Applying \eqref{e6.v2} to the first sum in \eqref{e6.K1-Khat1} and \eqref{e6.v1} to the second, and using $|\phi|\le\|\phi\|_\infty$, we obtain
\begin{align*}
&\sup_{0\le t\le T}
\left|K_t^{j,0}(\phi)- K_t^{j,1}(\phi)\right|\le
\|\phi\|_\infty
\bigg[
\frac1{NV(R)}
\sum_{n=0}^{\tau_N-1}
\sum_{|\beta|=n}\sum_{|\gamma|\le n}
\operatorname{nbr}_{\beta,\gamma}(n)
+J_0(T)+J(T,\tau_N)
\bigg],
\end{align*}
where $J_0(T)$ and $J(T,\tau_N)$ are defined in \eqref{e5.1} and \eqref{e5.8}, respectively. By taking expectations and combining  Lemma~\ref{SIR-lemma5.1}, \eqref{e5.11} and Corollary~\ref{SIR-corollary5.3}, the proof is completed.
\end{proof}

Combining Lemmas~\ref{SIR-lemma6.1} and \ref{SIR-lemma6.2}, we conclude that
\begin{equation}
\lim_{R\to\infty}\mathbb E\Big[
\sup_{0\le t\le T}
\left|K_t^j(\phi)- K_t^{j,1}(\phi)\right|
\Big]=0,
\qquad j=1,2.
\label{e6.initial-localization}
\end{equation}

\medskip
We next replace the number of sites in \eqref{e6.nu-close} by the number of labels and define
\begin{equation}\label{e6.K2}
\begin{aligned}
K_t^{j,2}(\phi)
:={}&
\frac1{NV(R)}
\sum_{n=\tau_N}^{[tN]-1}
\sum_{|\beta|=n}
\mathbf1_{\{\zeta_\beta^j>n\}}
\phi\Big(\frac{Y^\beta}{\sqrt N}\Big)\\
&\quad\times
\sum_{\substack{|\gamma|\le n\\\gamma_0=\beta_0}}
\mathbf1_{\{\zeta_\gamma^{j-1}>|\gamma|\}}
\mathbf1_{\{Y^\beta-Y^\gamma\in\mathcal N(0)\}}
\mathbf1_{\{|\beta\wedge\gamma|>n-\tau_N\}}.
\end{aligned}
\end{equation}

\begin{lemma}\label{SIR-lemma6.3}
For $j=1,2$ and every \(T>0\),
\begin{equation}
\lim_{R\to\infty}\mathbb E\Big[
\sup_{0\le t\le T}
\left|K_t^{j,2}(\phi)- K_t^{j,1}(\phi)\right|
\Big]=0.
\label{e6.site-to-particle-approximation}
\end{equation}
\end{lemma}

\begin{proof}
Fix $j\in\{1,2\}$ and $T>0$. We take \(R\) sufficiently large that \(1\le\tau_N<[TN]\). Recall from \eqref{e6.Khat1} and \eqref{e6.K2}, \(\nu^{j-1,\tau}(\beta)\) counts each visited site once, whereas the corresponding sum in \(K^{j,2}\) counts all visited particle labels. If \(k\ge1\) eligible labels occupy the same neighbouring site of \(Y^\beta\), their contribution to the excess label count is \(k-1\le k(k-1)\). Using this inequality, \(\zeta_\beta^j\le\zeta_\beta^0\), and \(\zeta_\gamma^{j-1}\le\zeta_\gamma^0\), we obtain
\begin{equation}\label{e6.multiplicity-reduction}
\E \Big[\sup_{0\le t\le T}
\left|K_t^{j,2}(\phi)- K_t^{j,1}(\phi)\right| \Big]
\le\frac{\|\phi\|_\infty}{NV(R)} \E [J_1(T)],
\end{equation}
where
\[
\begin{aligned}
J_1(T):={}&
\sum_{n=\tau_N}^{[TN]-1}\sum_{|\beta|=n}
\sum_{\substack{|\gamma|\le n\\\gamma_0=\beta_0}}
\operatorname{nbr}_{\beta,\gamma}(n)
\mathbf1_{\{|\gamma\wedge\beta|>n-\tau_N\}}
\sum_{\substack{|\alpha|\le n, \alpha\ne\gamma\\
\alpha_0=\beta_0}}
\mathbf1_{\{Y^\alpha=Y^\gamma\ne\Delta\}}
\mathbf1_{\{|\alpha\wedge\beta|>n-\tau_N\}}.
\end{aligned}
\]
Notice that nonzero terms in the sum require that \(Y^\alpha=Y^\gamma\ne Y^\beta\), so \(\beta\notin\{\alpha,\gamma\}\). Since $\alpha$ and $\gamma$ are symmetric, we may assume $\alpha\wedge\beta\le \gamma\wedge\beta$. There are two cases for $\alpha, \beta, \gamma$:
 \begin{align*} 
 &\text{ (i) } \alpha\wedge \beta < \gamma\wedge \beta; \qquad \text{(ii) } \alpha\wedge \beta = \gamma\wedge \beta.
\end{align*}
Denote by \(J_1^{(i)}(T)\) and \(J_1^{(ii)}(T)\) the contributions to $J_1(T)$ when $\alpha,\beta,\gamma$ satisfy case (i) and case (ii), respectively. Then we have
\[
J_1(T)=2J_1^{(i)}(T)+J_1^{(ii)}(T).
\]

\medskip
\no {\bf Case (i).}
Let $\sigma=\alpha\wedge \beta$ and $\delta=\gamma\wedge \beta$. In case (i) we have $\sigma < \delta$ and $\delta<\beta$ by $Y^\gamma  \neq Y^\beta$. For each $|\beta|=n$ with $\tau_N\leq n\leq [TN]-1$, we let $\sigma=\beta|k$ and $\delta=\beta|r$ for some $n-\tau_N\leq k<r\leq n-1$. Set $|\alpha|=k+m$ for some $0\leq m\leq n-k$ and $|\gamma|=r+l$ for some $0\leq l\leq n-r$. 
See Figure~\ref{fig:case-i} below for illustration.

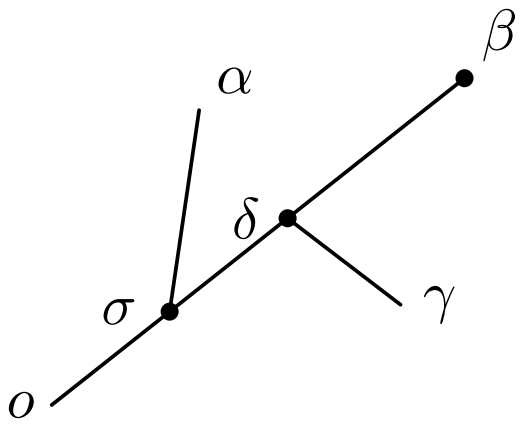
\begin{figure}[htbp]
\centering
\begin{tikzpicture}[
  scale=0.65,
  line cap=round,
  line join=round,
  every node/.style={font=\small, inner sep=1pt}
]
  \tikzstyle{gline}=[line width=0.7pt]
  \tikzstyle{gdot}=[circle, fill=black, inner sep=1.2pt]

  \coordinate (O) at (0,0);
  \coordinate (J) at (1.20,0.95);
  \coordinate (K) at (2.40,1.90);
  \coordinate (B) at (4.20,3.325);
  \coordinate (A) at (1.50,3.00);
  \coordinate (G) at (3.55,1.02);

  \draw[gline] (O)--(J)--(K)--(B);
  \draw[gline] (J)--(A);
  \draw[gline] (K)--(G);

  \node[gdot] at (J) {};
  \node[gdot] at (K) {};
  \node[gdot] at (B) {};

  \node[left=2pt] at (O) {$o$};
  \node[left=5pt] at (J) {$\sigma$};
  \node[left=4pt] at (K) {$\delta$};

  \node[above right=2pt] at (B) {$\beta$};
  \node[above right=2pt] at (A) {$\alpha$};
  \node[right=3pt] at (G) {$\gamma$};

\end{tikzpicture}
\caption{Case (i). \(\alpha\wedge\beta<\gamma\wedge\beta\).}
\label{fig:case-i}
\end{figure}

For fixed \(n,k,r,m,l\), let \(\mathcal T^{(i)}_{n,k,r,m,l}\) be the set of ordered triples \((\alpha,\beta,\gamma)\) with a common initial ancestor in \(Z_0^0\), depths \(k+m,n,r+l\), respectively, and
\[
\alpha\wedge\beta=\beta|k,\qquad \gamma\wedge\beta=\beta|r,\qquad k<r.
\]
Put \(A=\{Y^\alpha,Y^\beta,Y^\gamma\ne\Delta\}\) and write
\(\mathbb Q_{\alpha,\beta,\gamma}=\mathbb P(\,\cdot\,\mid A)\) for each such triple. Including \(k=n-\tau_N\) gives
\begin{equation}\label{J1i}
\begin{aligned}
\mathbb E[J_1^{(i)}(T)]
&\le\sum_{n=\tau_N}^{[TN]-1}\sum_{k=n-\tau_N}^{n-1}\sum_{r=k+1}^{n-1}
\sum_{m=0}^{n-k}\sum_{l=0}^{n-r}
\sum_{(\alpha,\beta,\gamma)\in\mathcal T^{(i)}_{n,k,r,m,l}}
\mathbb P(A)\\
&\qquad\qquad\times\mathbb Q_{\alpha,\beta,\gamma}
 \big(Y^\beta-Y^\gamma\in\mathcal N(0),\ Y^\alpha=Y^\gamma\big).
\end{aligned}
\end{equation}
The three paths use the \(n\) edges leading to \(\beta\), the \(m\) additional edges leading from \(\sigma\) to \(\alpha\), and the \(l\) additional edges from \(\delta\) to \(\gamma\). Their union thus has \(e=n+m+l\) distinct edges. Independence of the birth marks gives the first relation below. For the second, choose the initial ancestor, then choose a child label for each edge, allowing at most \(V(R)\) choices per edge. We obtain
\begin{equation}
\mathbb P(A)=p(R)^e,\qquad
\big|\mathcal T^{(i)}_{n,k,r,m,l}\big|\le NX_0^0(1)V(R)^e.
\end{equation}

Fix a triple in this set and abbreviate \(\mathbb Q_{\alpha,\beta,\gamma}\) to \(\mathbb Q\). Conditioning on \(A\) leaves the spatial marks with their original joint law. By \eqref{5e7.31}, after revealing \(\mathcal H_\alpha\vee\mathcal H_\gamma\) from \eqref{5e11.24} and the step \(W^{\beta|(r+1)}\), the remaining \(n-r-1\) steps on the \(\beta\)-branch are independent uniform steps. Their sum is independent of the revealed variables since \(\gamma\wedge\beta=\beta|r\) and \(\alpha\wedge\beta=\beta|k\) with \(k<r\). Applying \eqref{e4.8} and averaging over the revealed first step gives
\begin{equation}\label{4e1.22}
\begin{aligned}
\mathbb Q\big(Y^\beta-Y^\gamma\in\mathcal N(0)
\,\big|\,\mathcal H_\alpha\vee\mathcal H_\gamma\big)
&\le \sup_{x\in\mathbb R^d}
\mathbb P\big(x+S_{n-r-1}^R\in[-1,1]^d\big)\\
&\le C(n-r)^{-d/2}.
\end{aligned}
\end{equation}
The bound includes \(n=r+1\), with \(S_0^R=0\).

To estimate the point probability, consider two paths starting from their exact most recent common ancestor with \(a,b\) edges to their endpoints and \(h=a+b\ge1\). If both branches are nonempty, their first displacements have the law of two independent uniform steps conditioned to be distinct. The probability of this conditioning event is \(1-1/V(R)\), and all subsequent steps on the two branches are independent. By symmetry, for each \(z\in\mathbb Z_R^d\) the probability that the endpoint difference equals \(z\) is at most \((1-1/V(R))^{-1}\mathbb P(S_h^R=z)\). When one path ends at the common ancestor, its counterpart has \(h\) independent steps and the same bound applies. Conditioning on the last step of \(S_h^R\) and using \eqref{e4.8} gives
\[
\mathbb P(S_h^R=z)
 =\frac1{V(R)}\mathbb P(S_{h-1}^R\in z-\mathcal N(0))
 \le \frac{C}{V(R)h^{d/2}},\qquad h\ge1.
\]
Here \(\alpha\wedge\gamma=\sigma\), and the two lengths are \(m\) and \(r+l-k\). In particular \(h\ge1\), and
\begin{equation}\label{4e1.23}
\mathbb Q(Y^\alpha=Y^\gamma)
\le\frac{C}{V(R)(r+l-k+m)^{d/2}}.
\end{equation}
The equality event in \eqref{4e1.23} is \(\mathcal H_\alpha\vee\mathcal H_\gamma\)-measurable. Thus the tower property under \(\mathbb Q\) bounds the joint probability in \eqref{J1i} by the product of the bounds in \eqref{4e1.22} and \eqref{4e1.23}. Applying the count above inside \eqref{J1i} gives
\begin{align*}
\mathbb E[J_1^{(i)}(T)]
&\le \frac{CNX_0^0(1)}{V(R)}
\sum_{n=\tau_N}^{[TN]-1}\sum_{k=n-\tau_N}^{n-1}
\sum_{r=k+1}^{n-1}\sum_{m=0}^{n-k}\sum_{l=0}^{n-r}
\frac{(V(R)p(R))^{n+m+l}}
{(n-r)^{d/2}(r+l-k+m)^{d/2}}\\
&\le \frac{CNX_0^0(1)}{V(R)}
\sum_{n=\tau_N}^{[TN]-1}\sum_{k=n-\tau_N}^{n-1}
\sum_{r=k+1}^{n-1}\sum_{m=0}^{n-k}\sum_{l=0}^{n-r}
\frac1{(n-r)^{d/2}(r+l-k+m)^{d/2}},
\end{align*}
where \(n+m+l\le3[TN]\) gives \((V(R)p(R))^{n+m+l}\le e^{3T|\theta|}\). Since \(r-k\ge1\),  \(1-d/2<0\), we obtain
\begin{align*}
\sum_{m=0}^{n-k}\sum_{l=0}^{n-r}
\frac1{(r+l-k+m)^{d/2}}
&\le C\sum_{m=0}^{n-k}(1+r-k+m)^{1-d/2}\\
&\le C\sum_{m=0}^{n-k}(1+m)^{1-d/2}
\le CI([TN]),
\end{align*}
where the last inequality uses \(n-k+1\le[TN]\) and \eqref{e4.4}. Also, we have
\[
\sum_{r=k+1}^{n-1}(n-r)^{-d/2}
=\sum_{s=1}^{n-k-1}s^{-d/2}\le C.
\]
Combine the above to see
\begin{equation}
\begin{aligned}
\mathbb E[J_1^{(i)}(T)]
&\le\frac{CNX_0^0(1) I([TN])}{V(R)}
\sum_{n=\tau_N}^{[TN]-1}\sum_{k=n-\tau_N}^{n-1}1\\
&\le\frac{CNX_0^0(1) [TN] \tau_N I([TN])}{V(R)}
\le CNX_0^0(1)\tau_N,
\end{aligned}
\label{e6.triple-case-i}
\end{equation}
where the last inequality uses \eqref{e4.7}.

\medskip
\no {\bf Case (ii).}
In this case we have $\alpha\wedge \beta=\gamma \wedge \beta$. Let $\sigma=\alpha\wedge \beta$.
For each $|\beta|=n$ with $\tau_N\leq n\leq [TN]-1$, we let $\sigma=\beta|k$ for some $n-\tau_N\leq k\leq n-1$ as we assume $|\alpha\wedge \beta|\geq  |\beta|-\tau_N$. Let $\delta=\alpha \wedge \gamma$. Then $\delta\geq \sigma$ and we set $|\delta|=|\sigma|+r=k+r$ for some $0\leq r\leq n-k$. Let $|\alpha|=k+r+m$ and $|\gamma|=k+r+l$ for some $0\leq m,l\leq n-k-r$. Since \(\alpha\ne\gamma\), we have \(m+l\ge1\). See Figure~\ref{fig:case-ii} for the illustration.

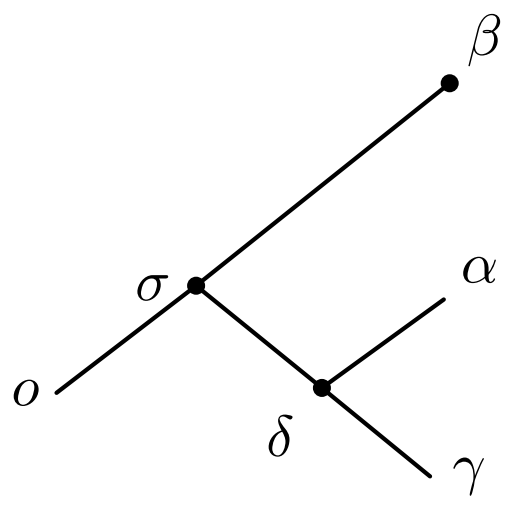
\begin{figure}[htbp]
\centering
\begin{tikzpicture}[
  scale=0.65,
  line cap=round,
  line join=round,
  every node/.style={font=\small, inner sep=1pt}
]
  \tikzstyle{gline}=[line width=0.8pt]
  \tikzstyle{gdot}=[circle, fill=black, inner sep=1.2pt]

  \coordinate (O) at (0,0);
  \coordinate (K) at (1.42,1.09);
  \coordinate (B) at (4.00,3.15);
  \coordinate (C) at (2.70,0.05);
  \coordinate (A) at (3.94,0.95);
  \coordinate (G) at (3.80,-0.85);

  \draw[gline] (O)--(K)--(B);
  \draw[gline] (K)--(C);
  \draw[gline] (C)--(A);
  \draw[gline] (C)--(G);

  \node[gdot] at (K) {};
  \node[gdot] at (C) {};
  \node[gdot] at (B) {};

  \node[left=2pt] at (O) {$o$};
  \node at ($(K)+(-0.44,-0.02)$) {$\sigma$};
  \node[below left=4pt] at (C) {$\delta$};

  \node[above right=2pt] at (B) {$\beta$};
  \node[above right=2pt] at (A) {$\alpha$};
  \node[right=3pt] at (G) {$\gamma$};

\end{tikzpicture}
\caption{Case (ii): \(\alpha\wedge\beta=\gamma\wedge\beta\).}
\label{fig:case-ii}
\end{figure}

For fixed \(n,k,r,m,l\), let \(\mathcal T^{(ii)}_{n,k,r,m,l}\) consist of the ordered triples with a common initial ancestor in \(Z_0^0\), depths \(k+r+m,n,k+r+l\), respectively, and
\[
\alpha\ne\gamma,\qquad
\alpha\wedge\beta=\gamma\wedge\beta=\beta|k,\qquad
|\alpha\wedge\gamma|=k+r .
\]
For \(r=0\) this includes a split into three separate branches when \(m,l>0\). For all \(r\), the set is empty if \(m=l=0\). With \(A\) and \(\mathbb Q_{\alpha,\beta,\gamma}\) as above, including \(k=n-\tau_N\) gives
\begin{equation}\label{J1ii}
\begin{aligned}
\mathbb E[J_1^{(ii)}(T)]
&\le\sum_{n=\tau_N}^{[TN]-1}\sum_{k=n-\tau_N}^{n-1}\sum_{r=0}^{n-k}
\sum_{\substack{0\le m,l\le n-k-r\\m+l\ge1}}
\sum_{(\alpha,\beta,\gamma)\in\mathcal T^{(ii)}_{n,k,r,m,l}}
\mathbb P(A)\\
&\qquad\qquad\times\mathbb Q_{\alpha,\beta,\gamma}
 \big(Y^\beta-Y^\gamma\in\mathcal N(0),\ Y^\alpha=Y^\gamma\big).
\end{aligned}
\end{equation}
The union of the paths contains the \(n\) edges to \(\beta\), the \(r\) additional edges from \(\sigma\) to \(\delta\), and the \(m+l\) edges from \(\delta\) to the two tips. Thus \(e=n+r+m+l\), \(\mathbb P(A)=p(R)^e\), and \(\big|\mathcal T^{(ii)}_{n,k,r,m,l}\big|\le NX_0^0(1)V(R)^e\).

Fix a triple and again write \(\mathbb Q=\mathbb Q_{\alpha,\beta,\gamma}\). Given \(\mathcal H_\alpha\vee\mathcal H_\gamma\) and \(W^{\beta|(k+1)}\), the remaining \(n-k-1\) steps on the \(\beta\)-branch are independent uniform steps. This also holds in the three-way split, since only the displacements at the first branching vertex are sampled from the same permutation. As in \eqref{4e1.22}, it follows that
\begin{equation}\label{4e1.22ii}
\mathbb Q\big(Y^\beta-Y^\gamma\in\mathcal N(0)
\,\big|\,\mathcal H_\alpha\vee\mathcal H_\gamma\big)
\le C(n-k)^{-d/2}.
\end{equation}
The two lengths from \(\alpha\wedge\gamma=\delta\) are \(m,l\), with \(m+l\ge1\). The point estimate used in \eqref{4e1.23} gives, after increasing \(C\),
\begin{equation}\label{4e1.23ii}
\mathbb Q(Y^\alpha=Y^\gamma)
\le\frac{C}{V(R)(1+l+m)^{d/2}}.
\end{equation}
Apply the tower property under \(\mathbb Q\) to \eqref{4e1.22ii} and \eqref{4e1.23ii}, then use the count in \eqref{J1ii}. Since \(e\le3[TN]\), \((V(R)p(R))^e\le e^{3T|\theta|}\), and enlarging the resulting numerical sum to include \(m=l=0\) gives
\begin{align*}
\mathbb E[J_1^{(ii)}(T)]
&\le\frac{CNX_0^0(1)}{V(R)}
\sum_{n=\tau_N}^{[TN]-1}\sum_{k=n-\tau_N}^{n-1}
\sum_{r=0}^{n-k}\sum_{m=0}^{n-k-r}\sum_{l=0}^{n-k-r}
\frac1{(n-k)^{d/2}(1+l+m)^{d/2}}.
\end{align*}
Using \(n-k\ge1\), \(1-d/2<0\) and \(n-k-r+1\le[TN]\), we see that 
\begin{align*}
&\frac1{(n-k)^{d/2}}
\sum_{r=0}^{n-k}\sum_{m=0}^{n-k-r}\sum_{l=0}^{n-k-r}
(1+l+m)^{-d/2}\\
&\quad\le\frac{C}{(n-k)^{d/2}}
\sum_{r=0}^{n-k}\sum_{m=0}^{n-k-r}(1+m)^{1-d/2}\\
&\quad\le\frac{CI([TN])(n-k+1)}{(n-k)^{d/2}}
\le CI([TN])(n-k)^{1-d/2}.
\end{align*}
Combining with \(\sum_{k=n-\tau_N}^{n-1}(n-k)^{1-d/2}
=\sum_{s=1}^{\tau_N}s^{1-d/2}\le I([TN])\), we obtain
\begin{equation}\label{e6.triple-case-ii}
\begin{aligned}
\mathbb E[J_1^{(ii)}(T)]
&\le
\frac{CNX_0^0(1)I([TN])}{V(R)}
\sum_{n=\tau_N}^{[TN]-1}\sum_{k=n-\tau_N}^{n-1}
(n-k)^{1-d/2}\\
&\le
\frac{CNX_0^0(1)[TN]I([TN])^2}{V(R)}
\le CNX_0^0(1)I([TN]),
\end{aligned}
\end{equation}
where the last inequality follows from \eqref{e4.7}.\\

Combining \eqref{e6.multiplicity-reduction}, \eqref{e6.triple-case-i}, and \eqref{e6.triple-case-ii}, we conclude that
\begin{equation}
\begin{aligned}
\mathbb E\Big[\sup_{0\le t\le T}
\left|K_t^{j,2}(\phi)- K_t^{j,1}(\phi)\right|\Big]
&\le\frac{\|\phi\|_\infty}{NV(R)}
\left(2\mathbb E[J_1^{(i)}(T)]+\mathbb E[J_1^{(ii)}(T)]\right)\\
&\le
C\|\phi\|_\infty X_0^0(1)
\frac{\tau_N+I([TN])}{V(R)}\longrightarrow0.
\end{aligned}
\label{e6.multiplicity-error-bound}
\end{equation}
Indeed, \eqref{e4.7} and \eqref{e5.10} imply \(\tau_N/V(R)=(\tau_N/N)(N/V(R))\to0\) and \(I([TN])/V(R)\le C/N\to0\). The uniform boundedness of \(X_0^0(1)\) completes the proof.
\end{proof}

\subsection{Replacing the stopping-time indicators}

In the following we assume that the restrictions \(Y^\beta,Y^\gamma\ne\Delta\) are included in \(\{Y^\beta-Y^\gamma\in\mathcal N(0)\}\). Namely, \(\mathbf1_{\{Y^\beta-Y^\gamma\in\mathcal N(0)\}}\) is defined to be zero whenever \(Y^\beta=\Delta\) or \(Y^\gamma=\Delta\).

In this section, we replace \(\mathbf1_{\{\zeta_\beta^j>n\}}
\mathbf1_{\{\zeta_\gamma^{j-1}>|\gamma|\}}\) in \eqref{e6.K2} by \(\mathbf1_{\{\zeta_\beta^j>n-\tau_N\}}
\mathbf1_{\{\zeta_\gamma^{j-1}>n-\tau_N\}}\) and define
\begin{equation}\label{e6.K3}
\begin{aligned}
K_t^{j,3}(\phi)
:={}&\frac1{NV(R)}
\sum_{n=\tau_N}^{[tN]-1}\sum_{|\beta|=n}
\mathbf1_{\{\zeta_\beta^j>n-\tau_N\}}
\phi\Big(\frac{Y^\beta}{\sqrt N}\Big)\\
&\quad\times
\sum_{\substack{|\gamma|\le n\\\gamma_0=\beta_0}}
\mathbf1_{\{\zeta_\gamma^{j-1}>n-\tau_N\}}
\mathbf1_{\{Y^\beta-Y^\gamma\in\mathcal N(0)\}}
\mathbf1_{\{|\beta\wedge\gamma|>n-\tau_N\}}.
\end{aligned}
\end{equation}

\begin{lemma}\label{5l6.3}
For \(j=1,2\) and every \(T>0\),
\begin{equation}\label{e6.K2-K3-approximation}
\lim_{R\to\infty}\mathbb E\Big[
\sup_{0\le t\le T}
\left|K_t^{j,2}(\phi)-K_t^{j,3}(\phi)\right|
\Big]=0.
\end{equation}
\end{lemma}

\begin{proof}[Proof assuming Lemma~\ref{5l10.1}]
Fix \(j\in\{1,2\}\) and \(T>0\). For the pairs in \eqref{e6.K2} and \eqref{e6.K3}, \(|\gamma|\ge|\beta\wedge\gamma|>n-\tau_N\). Therefore,
\begin{align}\label{e6.stopping-indicator-difference}
0\le{}&
\mathbf1_{\{\zeta_\beta^j>n-\tau_N\}}
\mathbf1_{\{\zeta_\gamma^{j-1}>n-\tau_N\}}
-
\mathbf1_{\{\zeta_\beta^j>n\}}
\mathbf1_{\{\zeta_\gamma^{j-1}>|\gamma|\}}\notag\\
={}&
\mathbf1_{\{n-\tau_N<\zeta_\beta^j\le n\}}
\mathbf1_{\{\zeta_\gamma^{j-1}>n-\tau_N\}}
+
\mathbf1_{\{\zeta_\beta^j>n\}}
\mathbf1_{\{n-\tau_N<\zeta_\gamma^{j-1}\le|\gamma|\}}\notag\\
\le{}&
\mathbf1_{\{n-\tau_N<\zeta_\beta^j\le n\}}
+
\mathbf1_{\{n-\tau_N<\zeta_\gamma^{j-1}\le|\gamma|\}}.
\end{align}
Subtracting \eqref{e6.K3} from \eqref{e6.K2}, then using \eqref{e6.stopping-indicator-difference} and \eqref{e4.3}, we obtain
\begin{equation}\label{6e1.31}
\begin{aligned}
&\mathbb E\left[
\sup_{0\le t\le T}
\left|K_t^{j,2}(\phi)-K_t^{j,3}(\phi)\right|\right]\\
&\quad\le\frac{\|\phi\|_\infty}{NV(R)}
\sum_{n=\tau_N}^{[TN]-1}\sum_{|\beta|=n}
\mathbb E\Bigg[
\sum_{\substack{|\gamma|\le n\\\gamma_0=\beta_0}}
\operatorname{nbr}_{\beta,\gamma}(n)
\mathbf1_{\{|\beta\wedge\gamma|>n-\tau_N\}}
\mathbf1_{\{n-\tau_N<\zeta_\beta^j\le n\}}
\Bigg]\\
&\qquad+\frac{\|\phi\|_\infty}{NV(R)}
\sum_{n=\tau_N}^{[TN]-1}\sum_{|\beta|=n}
\mathbb E\Bigg[
\sum_{\substack{|\gamma|\le n\\\gamma_0=\beta_0}}
\operatorname{nbr}_{\beta,\gamma}(n)
\mathbf1_{\{|\beta\wedge\gamma|>n-\tau_N\}}
\mathbf1_{\{n-\tau_N<\zeta_\gamma^{j-1}\le|\gamma|\}}
\Bigg].
\end{aligned}
\end{equation}
The first term tends to zero by Lemma~\ref{5l10.1}(i), using \(1/(NV(R))=N^{-2}(N/V(R))\). The second term tends to zero by Lemma~\ref{5l10.1}(ii), with index \(j-1\). 
\end{proof}

For the pairs in \eqref{e6.K3}, $\beta|(n-\tau_N)=\gamma|(n-\tau_N).$ Therefore, $\mathbf1_{\{\zeta_\gamma^{j-1}>n-\tau_N\}}=\mathbf1_{\{\zeta_\beta^{j-1}>n-\tau_N\}}.$ Since \(\zeta_\beta^1\le\zeta_\beta^2\le\zeta_\beta^0\), for \(j=1,2\), we have
\[
\mathbf1_{\{\zeta_\beta^j>n-\tau_N\}}
\mathbf1_{\{\zeta_\gamma^{j-1}>n-\tau_N\}}
=
\mathbf1_{\{\zeta_\beta^1>n-\tau_N\}}.
\]
Consequently, \eqref{e6.K3} becomes
\begin{equation}\label{e6.K3-common}
\begin{aligned}
K_t^{j,3}(\phi)
={}&\frac1{NV(R)}
\sum_{n=\tau_N}^{[tN]-1}\sum_{|\beta|=n}
\mathbf1_{\{\zeta_\beta^1>n-\tau_N\}}
\phi\Big(\frac{Y^\beta}{\sqrt N}\Big)\\
&\quad\times
\sum_{\substack{|\gamma|\le n\\\gamma_0=\beta_0}}
\mathbf1_{\{Y^\beta-Y^\gamma\in\mathcal N(0)\}}
\mathbf1_{\{|\beta\wedge\gamma|>n-\tau_N\}},
\qquad j=1,2.
\end{aligned}
\end{equation}
In particular, \(K_t^{1,3}(\phi)=K_t^{2,3}(\phi)\) for every \(t\ge0\).

\subsection{Replacing the position in the test function}

In \eqref{e6.K3-common}, we replace \(\phi(Y^\beta/\sqrt N)\) by \(\phi(Y_{n-\tau_N}^\beta/\sqrt N)\) and define
\begin{equation}\label{e6.K4}
\begin{aligned}
K_t^{j,4}(\phi)
:={}&\frac1{NV(R)}
\sum_{n=\tau_N}^{[tN]-1}\sum_{|\beta|=n}
\mathbf1_{\{\zeta_\beta^1>n-\tau_N\}}
\phi\bigg(\frac{Y_{n-\tau_N}^\beta}{\sqrt N}\bigg)\\
&\quad\times
\sum_{\substack{|\gamma|\le n\\\gamma_0=\beta_0}}
\mathbf1_{\{Y^\beta-Y^\gamma\in\mathcal N(0)\}}
\mathbf1_{\{|\beta\wedge\gamma|>n-\tau_N\}},
\qquad j=1,2.
\end{aligned}
\end{equation}

\begin{lemma}\label{SIR-lemma6.7}
For \(j=1,2\) and every \(T>0\),
\begin{equation}\label{e6.K3-K4-approximation}
\lim_{R\to\infty}\mathbb E\Big[
\sup_{0\le t\le T}
\left|K_t^{j,3}(\phi)-K_t^{j,4}(\phi)\right|
\Big]=0.
\end{equation}
\end{lemma}

\begin{proof}
Fix \(j\in\{1,2\}\). Take \(R\) sufficiently large that \(1\le\tau_N<[TN]\). By \eqref{e6.K3-common}, \eqref{e6.K4}, the boundedness of \(\nabla\phi\), and \eqref{e4.3}, we have
\begin{equation}\label{e6.position-error-reduction}
\begin{aligned}
I_0
&:=\mathbb E\Big[\sup_{0\le t\le T}
\left|K_t^{j,3}(\phi)-K_t^{j,4}(\phi)\right|\Big]\\
&\le\frac{C}{NV(R)\sqrt N}
\sum_{n=\tau_N}^{[TN]-1}\sum_{|\beta|=n}
\sum_{\substack{|\gamma|\le n\\\gamma_0=\beta_0}}
\mathbf1_{\{|\beta\wedge\gamma|>n-\tau_N\}}
\mathbb E\left[
\operatorname{nbr}_{\beta,\gamma}(n)
\|Y^\beta-Y_{n-\tau_N}^\beta\|_\infty\right].
\end{aligned}
\end{equation}
The terms with \(\gamma=\beta\) vanish. For every remaining pair, set \(r=|\beta\wedge\gamma|\) and \(|\gamma|=r+l\), where \(n-\tau_N<r\le n-1\) and \(0\le l\le n-r\). In this setting, \(\mathbb P(\zeta_\beta^0>n,\zeta_\gamma^0>|\gamma|)
=p(R)^{n+l}\) and \(Y_r^\beta=Y_r^\gamma\). Then, on the event \(\{Y^\beta-Y^\gamma\in\mathcal N(0)\}\), we have
\[
\|Y^\beta-Y_{n-\tau_N}^\beta\|_\infty
\le 1+\|Y^\gamma-Y_r^\beta\|_\infty
     +\|Y_r^\beta-Y_{n-\tau_N}^\beta\|_\infty.
\]
Consequently,
\[
\mathbb E\left[
\operatorname{nbr}_{\beta,\gamma}(n)
\|Y^\beta-Y_{n-\tau_N}^\beta\|_\infty\right]
\le p(R)^{n+l}(I_1+I_2),
\]
where
\begin{align*}
I_1&:=\mathbb E\Big[
\mathbf1_{\{Y^\beta-Y^\gamma\in\mathcal N(0)\}}
\bigl(1+\|Y^\gamma-Y_r^\beta\|_\infty\bigr)
\,\Big|\,
\zeta_\beta^0>n,\ \zeta_\gamma^0>|\gamma|\Big],\\
I_2&:=\mathbb E\Big[
\mathbf1_{\{Y^\beta-Y^\gamma\in\mathcal N(0)\}}
\|Y_r^\beta-Y_{n-\tau_N}^\beta\|_\infty
\,\Big|\,
\zeta_\beta^0>n,\ \zeta_\gamma^0>|\gamma|\Big].
\end{align*}
For each fixed pair, write \(\mathbb Q_{\beta,\gamma}=\mathbb P(\,\cdot\mid\zeta_\beta^0>n,\ \zeta_\gamma^0>|\gamma|)\). The conditioning fixes only birth marks. Under \(\mathbb Q_{\beta,\gamma}\), after revealing \(\mathcal H_\gamma\) and \(W^{\beta|(r+1)}\), the remaining \(n-r-1\) displacements of \(\beta\) have law \(S_{n-r-1}^R\) for their sum, independently of what was revealed. The shift \(Y_r^\beta+W^{\beta|(r+1)}-Y^\gamma\) is now known. Applying \eqref{e4.8} and averaging over the first step gives
\begin{equation}\label{e6.position-neighbour}
\begin{aligned}
\mathbb Q_{\beta,\gamma}\big(Y^\beta-Y^\gamma\in\mathcal N(0)\mid\mathcal H_\gamma\big)
&\le \sup_{x\in\mathbb R^d}\mathbb P\big(x+S_{n-r-1}^R\in[-1,1]^d\big)\\
&\le \frac{C}{(n-r)^{d/2}},
\end{aligned}
\end{equation}
including the case \(n=r+1\).

Let $x_q$ denote the $q$-th coordinate of $x\in\mathbb R^d$, $1\le q\le d$. Since $\|x\|_\infty\le\big(\sum_{q=1}^{d}x_q^2\big)^{1/2}$, then for every integer \(m\ge0\),
\begin{align}\label{e6.rw-first-moment}
\mathbb E\big[\|S_m^R\|_\infty\big]
&\le \mathbb E\Big[\Big(\sum_{q=1}^d(S_m^R)_q^2\Big)^{1/2}\Big]
\le \bigg(\sum_{q=1}^{d}\mathbb E[(S_m^R)_q^2]\bigg)^{1/2}  \notag\\
&= \bigg( \sum_{q=1}^{d}\sum_{i=1}^{m} \mathbb E[(S_i^R-S_{i-1}^R)_q^2] \bigg)^{1/2}
\le\sqrt{dm}.
\end{align}
The second line holds since the increments \(S_i^R-S_{i-1}^R\) are independent and uniform on \(\mathcal N(0)\). Symmetry of $\mathcal{N}(0)$ gives \(\mathbb E[(S_i^R-S_{i-1}^R)_q]=0\), and \(|(S_i^R-S_{i-1}^R)_q|\le1\). 

Under \(\mathbb Q_{\beta,\gamma}\), \(Y^\gamma-Y_r^\beta=Y^\gamma-Y_r^\gamma\) is \(\mathcal H_\gamma\)-measurable and has the law of \(S_l^R\). The tower property under this same law, \eqref{e6.position-neighbour}, and \eqref{e6.rw-first-moment} give
\begin{align*}
I_1
&=\mathbb E_{\mathbb Q_{\beta,\gamma}}\Big[
 \big(1+\|Y^\gamma-Y_r^\gamma\|_\infty\big)
 \mathbb Q_{\beta,\gamma}\big(Y^\beta-Y^\gamma\in\mathcal N(0)\mid\mathcal H_\gamma\big)\Big]\\
&\le \frac{C}{(n-r)^{d/2}}\big(1+\mathbb E\|S_l^R\|_\infty\big)
 \le\frac{C(1+\sqrt l)}{(n-r)^{d/2}}
 \le\frac{C}{(n-r)^{(d-1)/2}},
\end{align*}
where \(0\le l\le n-r\) and \(n-r\ge1\).

For \(I_2\), on the event \(\{\zeta_\beta^0>n,\ \zeta_\gamma^0>|\gamma|\}\),
\[
Y_r^\beta-Y_{n-\tau_N}^\beta = \sum_{s=n-\tau_N+1}^{r}W^{\beta|s}, \qquad Y^\beta-Y^\gamma = \sum_{s=r+1}^{n}W^{\beta|s} - \sum_{s=r+1}^{r+l}W^{\gamma|s},
\]
which are independent of each other. Therefore,
\begin{align*}
I_2
&=
\mathbb E\Big[
\mathbf1_{\{Y^\beta-Y^\gamma\in\mathcal N(0)\}}
\|Y_r^\beta-Y_{n-\tau_N}^\beta\|_\infty
\,\Big|\,
\zeta_\beta^0>n,\ \zeta_\gamma^0>|\gamma|
\Big]\\
&=
\mathbb P\left(
Y^\beta-Y^\gamma\in\mathcal N(0)
\,\middle|\,
\zeta_\beta^0>n,\ \zeta_\gamma^0>|\gamma|
\right)
\mathbb E\|S_{r-(n-\tau_N)}^R\|_\infty\\
&\le
\frac{C\sqrt{\tau_N}}{(1+n-r+l)^{d/2}},
\end{align*}
where the last inequality uses \eqref{e4.10}, \eqref{e6.rw-first-moment}, and \(0\le r-(n-\tau_N)\le\tau_N\).

Using $\mathbb P(\zeta_\beta^0>n,\ \zeta_\gamma^0>|\gamma|) = p(R)^{\,n+l}$ and the two estimates for $I_1$ and $I_2$, we obtain
\begin{equation}\label{e6.position-weighted-pair}
\begin{aligned}
\mathbb E\left[
\operatorname{nbr}_{\beta,\gamma}(n)
\|Y^\beta-Y_{n-\tau_N}^\beta\|_\infty\right]\le Cp(R)^{n+l}
\left\{\frac1{(n-r)^{(d-1)/2}}
+\frac{\sqrt{\tau_N}}{(1+n-r+l)^{d/2}}\right\}.
\end{aligned}
\end{equation}
For fixed \(n,r,l\), there are at most \(NX_0^0(1)V(R)^{n+l}\) ordered label pairs satisfying \(|\beta|=n\), \(|\gamma|=r+l\), and \(\beta\wedge\gamma=\beta|r\). Substituting \eqref{e6.position-weighted-pair} into \eqref{e6.position-error-reduction}, and using \eqref{e4.9} with \(n+l\le2[TN]\), gives
\begin{align*}
I_0
&\le\frac{C X_0^0(1)}{V(R)\sqrt N}
\sum_{n=\tau_N}^{[TN]-1}
\sum_{r=n-\tau_N+1}^{n-1}\sum_{l=0}^{n-r}
\left\{\frac1{(n-r)^{(d-1)/2}}
+\frac{\sqrt{\tau_N}}{(1+n-r+l)^{d/2}}\right\}\\
&\le\frac{C X_0^0(1)}{V(R)\sqrt N}
\sum_{n=\tau_N}^{[TN]-1}\sum_{r=n-\tau_N+1}^{n-1}
\left\{(n-r)^{(3-d)/2}
+\sqrt{\tau_N}(n-r)^{1-d/2}\right\}\\
&\le\frac{C X_0^0(1)[TN]\sqrt{\tau_N}I(\tau_N)}
{V(R)\sqrt N}.
\end{align*}
In the second inequality, we used \(n-r+1\le2(n-r)\). For the last inequality, we used \eqref{e4.4} and
\[
\sum_{s=1}^{\tau_N}s^{(3-d)/2}
\le\sqrt{\tau_N}\sum_{s=1}^{\tau_N}s^{1-d/2}
\le\sqrt{\tau_N}I(\tau_N).
\]
Finally, \eqref{e4.7}, \eqref{e5.10} and \(I(\tau_N)\le I([TN])\) imply
\[
I_0\le
C X_0^0(1)\frac{NI([TN])}{V(R)}
\sqrt{\frac{\tau_N}{N}}
\longrightarrow0.
\]
\end{proof}

\subsection{Averaging over independent families}

\medskip
For \(|\beta|=n\ge\tau_N\), define
\[
F(\beta,n)
:=
\frac{N}{V(R)}
\sum_{\substack{|\gamma|\le n\\\gamma_0=\beta_0}}
\mathbf1_{\{Y^\beta-Y^\gamma\in\mathcal N(0)\}}
\mathbf1_{\{|\beta\wedge\gamma|>n-\tau_N\}}.
\]
Let
\[
\mathcal A(k)
:=
\{\alpha:|\alpha|=k,\ \zeta_\alpha^1>k\}
\]
be the set of particle labels alive in \(Z_k^1\). For \(|\alpha|\le n\), define
\[
\{\alpha\}_n
:=
\{\beta:\beta\ge\alpha,\ |\beta|=n,\ \zeta_\beta^0>n\}.
\]
For \(|\beta|=n\ge\tau_N\), set \(\alpha=\beta|(n-\tau_N)\). By \eqref{5e1.4}, \(\zeta_\beta^1>n-\tau_N\) if and only if \(\alpha\in\mathcal A(n-\tau_N)\); on \(\{Y^\beta\ne\Delta\}\), \eqref{5e6.51} also gives \(Y_{n-\tau_N}^\beta=Y^\alpha\). Since \(F(\beta,n)=0\) when \(Y^\beta=\Delta\), we may rewrite $K_t^{j,4}(\phi)$ as 
\begin{align}\label{e6.K4-families}
K_t^{j,4}(\phi)
&=
\frac1{N^2}
\sum_{n=\tau_N}^{[tN]-1}\sum_{|\beta|=n}
\mathbf1_{\{\zeta_\beta^1>n-\tau_N\}}
\phi\bigg(\frac{Y_{n-\tau_N}^\beta}{\sqrt N}\bigg)
F(\beta,n)\notag\\
&=
\frac1{N^2}
\sum_{n=\tau_N}^{[tN]-1}
\sum_{\alpha\in\mathcal A(n-\tau_N)}
\phi\Big(\frac{Y^\alpha}{\sqrt N}\Big)
\sum_{\beta\in\{\alpha\}_n}F(\beta,n).
\end{align}
By replacing $F(\beta,n)$ by $1$ in the second line of \eqref{e6.K4-families}, we further define
\begin{align}\label{e6.K5}
K_t^{j,5}(\phi)
&:=\frac1{N^2}
\sum_{n=\tau_N}^{[tN]-1}\sum_{|\beta|=n}
1_{\{\zeta_\beta^1>n-\tau_N\}}
1_{\{\zeta_\beta^0>n\}}
\phi\bigg(\frac{Y_{n-\tau_N}^\beta}{\sqrt N}\bigg)\notag\\
&=\frac1{N^2}
\sum_{n=\tau_N}^{[tN]-1}
\sum_{\alpha\in \cA(n-\tau_N)}
\phi\Big(\frac{Y^\alpha}{\sqrt N}\Big)
|\{\alpha\}_n|.
\end{align}
Set
\begin{align}\label{e6.Zalpha-constant}
Z_\alpha(n):=\sum_{\beta\in\{\alpha\}_n}F(\beta,n),
\qquad
b_d^\tau:=
\frac{\mathbb E[Z_1(\tau_N)]}
{\mathbb E|\{1\}_{\tau_N}|}.
\end{align}
In the definition of \(b_d^\tau\), we take the branching random walk to start from one particle at the origin, labelled \(1\). Applying \eqref{eq:four-easy-GW-moments} with \(Z_0^0(1)=1\), and using \eqref{e4.9} and \eqref{e5.10}, we obtain, for all sufficiently large \(R\),
\begin{align}\label{eq:GW}
\mathbb E|\{1\}_{\tau_N}|
=\Big(1+\frac{\theta}{N}\Big)^{\tau_N},
\qquad
\mathbb E|\{1\}_{\tau_N}|^2\le C\tau_N.
\end{align}

\medskip
The next lemma establishes the convergence of \(b_d^\tau\) and provides the second-moment estimate needed below. Its proof is given in Section~\ref{sec7}.\\

\begin{lemma}\label{5l7.3}
With \(Z_1(\tau_N)\) and \(b_d^\tau\) as defined in \eqref{e6.Zalpha-constant},
\[
b_d^\tau
=
\frac{\mathbb E[Z_1(\tau_N)]}
{\mathbb E|\{1\}_{\tau_N}|}
\longrightarrow b_d
\qquad\text{as }R\to\infty,
\]
and there exists \(C=C(d,\theta)<\infty\) such that
\[
\mathbb E[Z_1(\tau_N)^2]\le C\tau_N
\qquad\text{for all sufficiently large }R.
\]
\end{lemma}

\medskip
Assuming Lemma~\ref{5l7.3}, we obtain the following approximation.

\begin{lemma}\label{SIR-lemma6.8}
For \(j=1,2\) and every \(T>0\),
\[
\lim_{R\to\infty}\mathbb E\Big[
\sup_{0\le t\le T}
\left|K_t^{j,4}(\phi)-b_dK_t^{j,5}(\phi)\right|
\Big]=0.
\]
\end{lemma}

\begin{proof}[Proof assuming Lemma~\ref{5l7.3}]
Fix \(j\in\{1,2\}\) and \(T>0\). By \eqref{e6.K4-families}, \eqref{e6.K5}, and \eqref{e6.Zalpha-constant}, we obtain
\begin{equation}\label{e6.family-centered-sum}
K_t^{j,4}(\phi)-b_d^\tau K_t^{j,5}(\phi)
=\frac1{N^2}
\sum_{n=\tau_N}^{[tN]-1}
\sum_{\alpha\in\mathcal A(n-\tau_N)}
\phi\Big(\frac{Y^\alpha}{\sqrt N}\Big)
\bigl(Z_\alpha(n)-b_d^\tau|\{\alpha\}_n|\bigr).
\end{equation}
For each fixed \(n\ge\tau_N\), the $\sigma$-fields \(\sigma(B^\eta,W^\eta:
\eta>\alpha)\), \(|\alpha|=n-\tau_N\) are mutually independent and jointly independent of \(\mathcal G_{n-\tau_N}\). For \(\beta\in\{\alpha\}_n\), we have $|\beta|=n>|\alpha|=n-\tau_N$, so $\beta>\alpha$. The restriction \(|\beta\wedge\gamma|>n-\tau_N\) in \(F(\beta,n)\) also implies $\gamma>\alpha$. Hence, conditional on \(\mathcal G_{n-\tau_N}\), the pairs \((Z_\alpha(n),|\{\alpha\}_n|)\), \(\alpha\in\mathcal A(n-\tau_N)\) are mutually independent, and each has the distribution of \((Z_1(\tau_N),|\{1\}_{\tau_N}|)\) by translation invariance. In particular, on \(\{\alpha\in\mathcal A(n-\tau_N)\}\),
\begin{align}\label{eq:zero condition mean}
\mathbb E\left[
Z_\alpha(n)-b_d^\tau|\{\alpha\}_n|
\,\middle|\,\mathcal G_{n-\tau_N}
\right]
=
\mathbb E\left[
Z_1(\tau_N)-b_d^\tau|\{1\}_{\tau_N}|
\right]=0,
\end{align}
where the last equality holds by the definition of $b_d^\tau$. By Lemma~\ref{5l7.3} and \eqref{eq:GW}, we get
\begin{align}\label{e6:second moment}
\mathbb E\left[
\bigl(Z_1(\tau_N)-b_d^\tau|\{1\}_{\tau_N}|\bigr)^2
\right]
\le
2\mathbb E[Z_1(\tau_N)^2]
+2(b_d^\tau)^2\mathbb E[|\{1\}_{\tau_N}|^2]
\le C\tau_N.
\end{align}
Since \(\mathcal A(n-\tau_N)\) and \(\phi\big(\frac{Y^\alpha}{\sqrt N}\big)\) are \(\mathcal G_{n-\tau_N}\)-measurable, using the preceding conditional independence of \((Z_\alpha(n),|\{\alpha\}_n|)\), \eqref{eq:zero condition mean} and  \eqref{e6:second moment}, we obtain
\begin{align}\label{eq:conditional second-moment}
&\mathbb E\bigg[
\bigg(
\sum_{\alpha\in\mathcal A(n-\tau_N)}
\phi\Big(\frac{Y^\alpha}{\sqrt N}\Big)
\bigl(Z_\alpha(n)-b_d^\tau|\{\alpha\}_n|\bigr)
\bigg)^2
\,\bigg|\,\mathcal G_{n-\tau_N}
\bigg] \notag\\
&\quad=
\sum_{\alpha\in\mathcal A(n-\tau_N)}
\phi\Big(\frac{Y^\alpha}{\sqrt N}\Big)^2
\mathbb E\big[
\bigl(Z_1(\tau_N)-b_d^\tau|\{1\}_{\tau_N}|\bigr)^2
\big] \notag\\
&\quad\le C\tau_N|\mathcal A(n-\tau_N)|.
\end{align}
For \(\tau_N\le n\le[TN]-1\),
\[
\mathbb E[|\mathcal A(n-\tau_N)|]
\le
\mathbb E[Z_{n-\tau_N}^0(1)]
=
NX_0^0(1)\Big(1+\frac{\theta}{N}\Big)^{n-\tau_N}
\le C_TNX_0^0(1).
\]
Taking expectations in \eqref{eq:conditional second-moment} and using the tower property we get
\begin{align}\label{eq:second-moment}
&\mathbb E\bigg[
\bigg(
\sum_{\alpha\in\mathcal A(n-\tau_N)}
\phi\Big(\frac{Y^\alpha}{\sqrt N}\Big)
\bigl(Z_\alpha(n)-b_d^\tau|\{\alpha\}_n|\bigr)
\bigg)^2
\bigg] \le CNX_0^0(1)\tau_N.
\end{align}
Taking expectations and applying the triangle inequality and Cauchy--Schwarz inequality to \eqref{e6.family-centered-sum}, we obtain
\begin{align}\label{e6.family-fluctuation-bound}
&\mathbb E\Big[
\sup_{0\le t\le T}
\left|K_t^{j,4}(\phi)-b_d^\tau K_t^{j,5}(\phi)\right|
\Big]\notag\\
&\quad\le
\frac1{N^2} \sum_{n=\tau_N}^{[TN]-1}\Bigg(\mathbb E\bigg[ \bigg( \sum_{\alpha\in\mathcal A(n-\tau_N)} \phi\Big(\frac{Y^\alpha}{\sqrt N}\Big) \bigl(Z_\alpha(n)-b_d^\tau|\{\alpha\}_n|\bigr) \bigg)^2\bigg]\Bigg)^{1/2}\notag\\
&\quad\le
\frac{C_T[TN]}{N^2}\sqrt{NX_0^0(1)\tau_N}
\le
C_T\sqrt{X_0^0(1)}\sqrt{\frac{\tau_N}{N}}.
\end{align}
It remains to replace \(b_d^\tau\) by \(b_d\). By the conditional family law established just before \eqref{eq:zero condition mean}, on \(\{\alpha\in\mathcal A(n-\tau_N)\}\) the conditional distribution of \(|\{\alpha\}_n|\) given \(\mathcal G_{n-\tau_N}\) is the law of \(|\{1\}_{\tau_N}|\). Its mean is given by \eqref{eq:GW}, so
\[
\mathbb E\big[
|\{\alpha\}_n|
\,\big|\,\mathcal G_{n-\tau_N}
\big]
=
\Big(1+\frac{\theta}{N}\Big)^{\tau_N}
\quad\text{on }\{\alpha\in\mathcal A(n-\tau_N)\}.
\]
Hence
\begin{align}\label{e6.K5-mass-bound}
\mathbb E\Big[ \sup_{0\le t\le T}|K_t^{j,5}(\phi)| \Big]
&\le
\frac{\|\phi\|_\infty}{N^2} \sum_{n=\tau_N}^{[TN]-1} \mathbb E\Big[ \sum_{\alpha\in\mathcal A(n-\tau_N)} |\{\alpha\}_n| \Big]\notag\\
&=
\frac{\|\phi\|_\infty(1+\theta/N)^{\tau_N}}{N^2} \sum_{n=\tau_N}^{[TN]-1} \mathbb E[|\mathcal A(n-\tau_N)|]\notag\\
&\le C_TX_0^0(1).
\end{align}
Combining \eqref{e6.family-fluctuation-bound} and \eqref{e6.K5-mass-bound}, we conclude that
\begin{align*}
&\mathbb E\Big[
\sup_{0\le t\le T}
\left|K_t^{j,4}(\phi)-b_dK_t^{j,5}(\phi)\right|
\Big]\\
&\le
C_T\sqrt{X_0^0(1)}\sqrt{\frac{\tau_N}{N}}
+C_TX_0^0(1)|b_d^\tau-b_d|
\longrightarrow0,
\end{align*}
by Lemma~\ref{5l7.3}, \(\tau_N/N\to0\), and \(\sup_R X_0^0(1)<\infty\).
\end{proof}

\medskip

The proof of the following lemma is deferred to Section~\ref{sec8}.

\begin{lemma}\label{5l6.7}
For \(j=1,2\) and every \(T>0\),
\[
\lim_{R\to\infty}\mathbb E\Big[\sup_{0\le t\le T}
\Big|K_t^{j,5}(\phi)-\int_0^t X_s^1(\phi)\,ds \Big| \Big]=0.
\]
\end{lemma}

\begin{proof}[Proof of Theorem~\ref{SIR-theorem6.1}]
For \(j=1,2\), the triangle inequality gives
\begin{align*}
&\mathbb E\left[
\sup_{0\le t\le T}
\left|K_t^j(\phi)-b_d\int_0^t X_s^1(\phi)\,ds\right|
\right]\\
&\le
\mathbb E\left[\sup_{0\le t\le T}|K_t^j(\phi)-K_t^{j,1}(\phi)|\right]
+\sum_{i=1}^{3}\mathbb E\left[
\sup_{0\le t\le T}|K_t^{j,i}(\phi)-K_t^{j,i+1}(\phi)|
\right]\\
&~\quad+
\mathbb E\left[
\sup_{0\le t\le T}|K_t^{j,4}(\phi)-b_dK_t^{j,5}(\phi)|
\right]
+|b_d|\mathbb E\left[
\sup_{0\le t\le T}
\left|K_t^{j,5}(\phi)-\int_0^t X_s^1(\phi)\,ds\right|
\right]
\longrightarrow0,
\end{align*}
by Lemmas~\ref{SIR-lemma6.1}--\ref{SIR-lemma6.7}, \ref{SIR-lemma6.8}, and~\ref{5l6.7}.
\end{proof}

\clearpage

\section{First and second moments of the interference term}
\label{sec7}

We prove Lemma~\ref{5l7.3} in this section. Throughout the section, the branching random walk starts from a single particle at the origin, labelled \(1\). For all sufficiently large \(R\), \(1+\theta/N>0\).
Since \(a^{\tau_N}-1=(a-1)\sum_{i=0}^{\tau_N-1}a^i\),
\begin{align}\label{e7.basic-bounds}
\sup_{0\le s\le\tau_N}
\left|\Big(1+\frac\theta N\Big)^s-1\right|
&=\left|\Big(1+\frac\theta N\Big)^{\tau_N}-1\right|\notag
=\frac{|\theta|}{N}\sum_{i=0}^{\tau_N-1}\Big(1+\frac\theta N\Big)^i\\
&\le\frac{|\theta|}{N}\sum_{i=0}^{\tau_N-1}
\exp\Big(\frac{|\theta|i}{N}\Big)
\le C\frac{\tau_N}{N}.
\end{align}

\subsection{First moment of the interference term}

\begin{proof}[Proof of the first assertion of Lemma~\ref{5l7.3}]
Recall that
\begin{equation}\label{e7.Z1-pairs}
\begin{aligned}
Z_1(\tau_N)
=\sum_{\beta\in\{1\}_{\tau_N}}F(\beta,\tau_N)
=\frac{N}{V(R)} \sum_{|\beta|=\tau_N}\sum_{|\gamma|\le\tau_N} \operatorname{nbr}_{\beta,\gamma}(\tau_N) \mathbf1_{\{|\beta\wedge\gamma|>0\}}.
\end{aligned}
\end{equation}
The terms with \(\beta=\gamma\) vanish since \(0\notin\mathcal N(0)\). For each remaining nonzero summand, let \(\alpha=\beta\wedge\gamma\), \(r=|\alpha|\), and \(|\gamma|=r+m\). Then \(1\le r\le\tau_N-1\) and \(0\le m\le\tau_N-r\). Thus
\begin{equation}\label{e7.first-ancestor-sum}
\begin{aligned}
\mathbb E[Z_1(\tau_N)]
={}&\frac{N}{V(R)}
\sum_{r=1}^{\tau_N-1}
\sum_{|\alpha|=r}
\sum_{\substack{\beta\ge\alpha\\|\beta|=\tau_N}}
\sum_{m=0}^{\tau_N-r}
\sum_{\substack{\gamma\ge\alpha, |\gamma|=r+m\\
\beta\wedge\gamma=\alpha}}
\mathbb E[\operatorname{nbr}_{\beta,\gamma}(\tau_N)].
\end{aligned}
\end{equation}
For fixed \(r\), if \(m=0\), then \(\gamma=\alpha=\beta|r\). There are \(V(R)^{\tau_N}\) such ordered label pairs, and
\begin{align}\label{e7.m=0}
\mathbb P\left(
Y^\beta-Y^\gamma\in\mathcal N(0)
\,\middle|\,Y^\beta,Y^\gamma\ne\Delta
\right)
=
\mathbb P\left(S_{\tau_N-r}^R\in\mathcal N(0)\right).
\end{align}
For fixed \(r\) and \(m\ge1\), the conditions \(\beta\wedge\gamma=\alpha\) and $|\alpha|=r$ imply \(\beta|(r+1)\ne\gamma|(r+1)\). The number of ordered label pairs is therefore
\[
V(R)^rV(R)^{\tau_N-r}(V(R)-1)V(R)^{m-1}
=
V(R)^{\tau_N+m}(1-V(R)^{-1}).
\]
Moreover, we have
\begin{align*}
&\mathbb P\left(
Y^\beta-Y^\gamma\in\mathcal N(0)
\,\middle|\,Y^\beta,Y^\gamma\ne\Delta
\right)\\
&=\mathbb P\Big(\big(W^{\beta|(r+1)}-W^{\gamma|(r+1)}\big)+\sum_{i=r+2}^{\tau_N}W^{\beta|i}-\sum_{s=r+2}^{r+m}W^{\gamma|s}\in\mathcal N(0)\Big) \\
&=
\frac1{V(R)(V(R)-1)}
\sum_{\substack{u,v\in\mathcal N(0)\\u\ne v}}
\mathbb P\left(
u-v+S_{\tau_N-r+m-2}^R\in\mathcal N(0)
\right).
\end{align*}
Rewriting the sum over \(u\neq v\) above and using the symmetry of \(\mathcal N(0)\), we obtain
\begin{equation}\label{e7.m=1}
\begin{aligned}
&(1-V(R)^{-1})
\mathbb P\left(
Y^\beta-Y^\gamma\in\mathcal N(0)
\,\middle|\,Y^\beta,Y^\gamma\ne\Delta
\right)\\
&=
\frac1{V(R)^2}
\sum_{u,v\in\mathcal N(0)}
\mathbb P\left(
u-v+S_{\tau_N-r+m-2}^R\in\mathcal N(0)
\right)-
\frac1{V(R)}
\mathbb P\left(
S_{\tau_N-r+m-2}^R\in\mathcal N(0)
\right)\\
&=
\mathbb P\left(
S_{\tau_N-r+m}^R\in\mathcal N(0)
\right)
-\frac1{V(R)}
\mathbb P\left(
S_{\tau_N-r+m-2}^R\in\mathcal N(0)
\right).
\end{aligned}
\end{equation}
Since \(\mathbb P(Y^\beta\neq\Delta,Y^\gamma\neq\Delta)=p(R)^{\tau_N+m}\) for all \(0\le m\le\tau_N-r\), by \eqref{e4.3}, \eqref{e7.m=0} and \eqref{e7.m=1}, we obtain
\begin{equation}\label{e7.nbr-expectation}
\begin{aligned}
&\mathbb E[\operatorname{nbr}_{\beta,\gamma}(\tau_N)]=
\begin{cases}
p(R)^{\tau_N}\mathbb P\left(S_{\tau_N-r}^R\in\mathcal N(0)\right),
& m=0,\\[2mm]
\displaystyle
\frac{p(R)^{\tau_N+m}}{1-V(R)^{-1}}
\left[
\begin{aligned}
&\mathbb P\left(S_{\tau_N-r+m}^R\in\mathcal N(0)\right)\\
&\quad-\frac1{V(R)}
\mathbb P\left(S_{\tau_N-r+m-2}^R\in\mathcal N(0)\right)
\end{aligned}
\right],
& m\ge1.
\end{cases}
\end{aligned}
\end{equation}
Substituting \eqref{e7.nbr-expectation} and the preceding pair counts into \eqref{e7.first-ancestor-sum}, and using \(\mathbb E[|\{1\}_{\tau_N}|]=(1+\theta/N)^{\tau_N}\), we get
\begin{equation}\label{e7.first-moment-exact}
\begin{aligned}
b_d^\tau
=\frac{\mathbb E[Z_1(\tau_N)]}{\mathbb E[|\{1\}_{\tau_N}|]}
=&\frac{N}{V(R)}\sum_{r=1}^{\tau_N-1}\sum_{m=0}^{\tau_N-r}\Big(1+\frac{\theta}{N}\Big)^m\mathbb P\left(S_{\tau_N-r+m}^R\in\mathcal N(0)\right)\\
&-\frac{N}{V(R)^2}\sum_{r=1}^{\tau_N-1}\sum_{m=1}^{\tau_N-r}\Big(1+\frac{\theta}{N}\Big)^m\mathbb P\left(S_{\tau_N-r+m-2}^R\in\mathcal N(0)\right).
\end{aligned}
\end{equation}
By \eqref{e4.8} and \eqref{e4.4},
\begin{align*}
\sum_{r=1}^{\tau_N-1}\sum_{m=0}^{\tau_N-r}
\mathbb P\left(S_{\tau_N-r+m}^R\in\mathcal N(0)\right)
&\le
\sum_{r=1}^{\tau_N-1}\frac{C(\tau_N-r+1)}{(1+\tau_N-r)^{d/2}}
\le CI(\tau_N),\\
\sum_{r=1}^{\tau_N-1}\sum_{m=1}^{\tau_N-r}
\mathbb P\left(S_{\tau_N-r+m-2}^R\in\mathcal N(0)\right)
&\le
\sum_{r=1}^{\tau_N-1}\frac{C(\tau_N-r)}{(\tau_N-r)^{d/2}}
\le CI(\tau_N).
\end{align*}
Applying these two bounds and \eqref{e7.basic-bounds} to \eqref{e7.first-moment-exact}, we obtain
\begin{equation}\label{e7.first-moment-error}
\begin{aligned}
&\Big|
b_d^\tau-\frac{N}{V(R)}
\sum_{r=1}^{\tau_N-1}\sum_{m=0}^{\tau_N-r}
\mathbb P\left(
S_{\tau_N-r+m}^R\in\mathcal N(0)
\right)
\Big|
\le
C\frac{NI(\tau_N)}{V(R)}
\Big(\frac{\tau_N}{N}+\frac1{V(R)}\Big)
\longrightarrow0,
\end{aligned}
\end{equation}
where the limit follows from \eqref{e4.7}, \eqref{e5.10}, and \(V(R)\to\infty\).

\medskip
Setting \(n=\tau_N-r\) and \(k=n+m\), we have \(1\le n\le\tau_N-1\) and \(n\le k\le2n\), so
\begin{align}\label{e7.change-sum}
&\sum_{r=1}^{\tau_N-1}\sum_{m=0}^{\tau_N-r}
\mathbb P(S_{\tau_N-r+m}^R\in\mathcal N(0))
=
\sum_{n=1}^{\tau_N-1}\sum_{k=n}^{2n}
\mathbb P(S_k^R\in\mathcal N(0)).
\end{align}
Next, since \(\mathcal N(0)=([-1,1]^d\cap\mathbb Z_R^d)\setminus\{0\}\) and \(S_k^R\in\mathbb Z_R^d\), 
\[
\mathbb P(S_k^R\in[-1,1]^d)
-\mathbb P(S_k^R\in\mathcal N(0))
=\mathbb P(S_k^R=0).
\]
For \(k\ge1\), using the total probability formula and applying \eqref{e4.8},  we obtain
\[
\mathbb P(S_k^R=0)
=
\frac1{V(R)}
\mathbb P(S_{k-1}^R\in\mathcal N(0))
\le\frac{C}{V(R)k^{d/2}}.
\]
Thus
\begin{equation}\label{e7.origin-error}
\begin{aligned}
\frac{N}{V(R)}
\sum_{n=1}^{\tau_N-1}\sum_{k=n}^{2n}
\mathbb P(S_k^R=0)
&\le
\frac{CN}{V(R)^2}
\sum_{n=1}^{\tau_N-1}n^{1-d/2}
\le
\frac{CNI(\tau_N)}{V(R)^2}
\longrightarrow0,
\end{aligned}
\end{equation}
where the limit follows from \eqref{e4.7} and \(V(R)\to\infty\).

\medskip
Finally, extending the outer sum of \eqref{e7.first-moment-error} to \(n=\tau_N\) adds only
\begin{equation}\label{e7.endpoint-error}
\begin{aligned}
\frac{N}{V(R)}
\sum_{k=\tau_N}^{2\tau_N}
\mathbb P(S_k^R\in[-1,1]^d)
&\le
C\frac{N}{V(R)}
\frac{\tau_N+1}{(1+\tau_N)^{d/2}}
\le
C\frac{N}{V(R)}\tau_N^{1-d/2}
\longrightarrow0,
\end{aligned}
\end{equation}
where the inequalities follow from \eqref{e4.8}, and the limit uses \(N/V(R)\le C\) from \eqref{e4.7} and \(\tau_N\to\infty\) from \eqref{e5.10}.

\medskip
Combining \eqref{e7.first-moment-error}, \eqref{e7.change-sum}, \eqref{e7.origin-error}, and \eqref{e7.endpoint-error}, we conclude that
\begin{equation}\label{e7.constant-reduction}
b_d^\tau-
\frac{N}{V(R)}
\sum_{n=1}^{\tau_N}\sum_{k=n}^{2n}
\mathbb P(S_k^R\in[-1,1]^d)
\longrightarrow0.
\end{equation}

Suppose first that \(d\ge5\). For every fixed \(k\ge1\), \(S_k^R\) converges in distribution to \(U_k\). Since \(\mathbb P(U_k\in\partial[-1,1]^d)=0\), the Portmanteau theorem gives \(\mathbb P(S_k^R\in[-1,1]^d)
\to\mathbb P(U_k\in[-1,1]^d)\) as \(R\to\infty\). Moreover,
\[
\sum_{n=1}^{\infty}\sum_{k=n}^{2n}(1+k)^{-d/2}
\le
C\sum_{n=1}^{\infty}n^{1-d/2}
<\infty.
\]
Since \(N/V(R)\to2^{-d}\) and \(\tau_N\to\infty\), \eqref{e4.8} and the dominated convergence theorem applied to \eqref{e7.constant-reduction} give
\[
\lim_{R\to\infty}b_d^\tau
=
2^{-d}\sum_{n=1}^{\infty}\sum_{k=n}^{2n}
\mathbb P(U_k\in[-1,1]^d)
=b_d.
\]

Now suppose that \(d=4\). By \eqref{e4.8}, the contribution of \(n<[\log\log N]\) in \eqref{e7.constant-reduction} is
\begin{align}\label{e7.small-n-error}
\frac{N}{V(R)}
\sum_{n=1}^{[\log\log N]-1}\sum_{k=n}^{2n}
\mathbb P(S_k^R\in[-1,1]^4)
&\le
C\frac{N}{V(R)}
\sum_{n=1}^{[\log\log N]-1}\frac{n+1}{(1+n)^2}\notag\\
&\le
C\frac{N}{V(R)}I([\log\log N])\notag\\
&\le
C\frac{1+\log\log N}{\log N}
\longrightarrow0.
\end{align}
Applying \cite[Lemma~5.2(i)]{Hong25} to \(B=[-1,1]^4\) and $x_n=0$ for $n\ge1$, we get
\begin{equation}\label{e7.uniform-local-limit}
\sup_{[\log\log N]\le k\le2\tau_N}
\left|
\frac{k^2\mathbb P(S_k^R\in[-1,1]^4)}
{16(2\pi/3)^{-2}}-1
\right|
\longrightarrow0.
\end{equation}
Indeed, the cited limit holds along every sequence with both \(R\) and \(k\) tending to infinity. If the supremum in \eqref{e7.uniform-local-limit} failed to tend to zero, a subsequence and a maximizing \(k_R\ge[\log\log N]\) on that subsequence would contradict the joint limit.
Using \(\sum_{k=n}^{2n}k^{-2}=1/(2n)+O(n^{-2}),n\ge1\) and \eqref{e4.4}, we obtain
\begin{equation}\label{e7.local-limit-error}
\begin{aligned}
&\frac{N}{V(R)}
\sum_{n=[\log\log N]}^{\tau_N}\sum_{k=n}^{2n}
\left|
\mathbb P(S_k^R\in[-1,1]^4)
-16(2\pi/3)^{-2}k^{-2}
\right|\\
&\le
C\frac{NI(\tau_N)}{V(R)}
\sup_{[\log\log N]\le k\le2\tau_N}
\left|
\frac{k^2\mathbb P(S_k^R\in[-1,1]^4)}
{16(2\pi/3)^{-2}}-1
\right|
\longrightarrow0.
\end{aligned}
\end{equation}
Combining \eqref{e7.constant-reduction},
\eqref{e7.small-n-error}, and \eqref{e7.local-limit-error},
and then applying \(N/V(R)\sim(16\log R)^{-1}\), we obtain
\begin{align*}
b_4^\tau
&=
\frac{N}{V(R)}
\sum_{n=[\log\log N]}^{\tau_N}\sum_{k=n}^{2n}
\mathbb P(S_k^R\in[-1,1]^4)+o(1)\\
&=
16(2\pi/3)^{-2}\frac{N}{V(R)}
\sum_{n=[\log\log N]}^{\tau_N}\sum_{k=n}^{2n}
k^{-2}+o(1)\\
&=
(1+o(1))\frac{9}{4\pi^2\log R}
\sum_{n=[\log\log N]}^{\tau_N}
\Big(\frac1{2n}+O(n^{-2})\Big)+o(1)\\
&=
\frac{9}{8\pi^2}
\frac{\log\tau_N-\log[\log\log N]}{\log R}
+o(1)\\
&\longrightarrow\frac{9}{2\pi^2}=b_4.
\end{align*}
The last limit uses \(\log\tau_N\sim\log N\sim4\log R\) which follows from \(\tau_N=[N/\log N]\), and \(\log[\log\log N]=o(\log R)\). This proves the first assertion.
\end{proof}

\subsection{Second moment of the interference term}

\begin{proof}[Proof of the second assertion of Lemma~\ref{5l7.3}]
By \eqref{e7.Z1-pairs} and nonnegativity,
\begin{equation}\label{e7.four-labels}
\mathbb E[Z_1(\tau_N)^2]
\le\Big(\frac{N}{V(R)}\Big)^2
\mathbb E\bigg[
\sum_{|\beta_1|=\tau_N} \sum_{|\gamma_1|\le\tau_N} \sum_{|\beta_2|=\tau_N} \sum_{|\gamma_2|\le\tau_N}
\operatorname{nbr}_{\beta_1,\gamma_1}(\tau_N)
\operatorname{nbr}_{\beta_2,\gamma_2}(\tau_N)
\bigg].
\end{equation}
All labels descend from the initial ancestor \(1\). The terms with \(\beta_i=\gamma_i\) vanish, $i=1,2$. By symmetry, we may restrict the sum to $|\beta_1\wedge \gamma_1|\leq |\beta_2\wedge \gamma_2|$. Let $r=|\beta_1\wedge \gamma_1|$ for some $0\leq r< \tau_N$ so that we will only consider $|\beta_2\wedge \gamma_2|\geq r$. Let $|\gamma_1|=r+q$ for some $0\leq q\leq \tau_N-r$. Next, there are three cases for $\beta_2$: (1) $|\beta_1\wedge \beta_2|< r$; (2) $|\beta_1\wedge \beta_2|>r$; (3) $|\beta_1\wedge \beta_2|= r$. Let \(R_1,R_2,R_3\) denote the corresponding contributions to the restricted sum, respectively. Thus
\[
\mathbb E[Z_1(\tau_N)^2]
\le
2\Big(\frac{N}{V(R)}\Big)^2
\sum_{i=1}^{3}\mathbb E[R_i].
\]
In view of \eqref{e4.7}, it suffices to prove
\begin{equation}\label{e7.R-target}
\mathbb E[R_i]\le C\tau_N I(\tau_N)^2,
\qquad i=1,2,3.
\end{equation}
For fixed \(r,q\), there are at most \(V(R)^{\tau_N+q}\) choices of \((\beta_1,\gamma_1)\), and \(\mathbb P(Y^{\beta_1}\neq\Delta,Y^{\gamma_1}\neq\Delta)=p(R)^{\tau_N+q}\). Thus \eqref{6e1.4}, \eqref{e4.9} and \eqref{e4.10} imply
\begin{equation}\label{e7.fixed-pair-bound}
\begin{aligned}
\sum_{|\beta_1|=\tau_N}
\sum_{\substack{|\gamma_1|=r+q\\
|\beta_1\wedge\gamma_1|=r}}
\mathbb E[\operatorname{nbr}_{\beta_1,\gamma_1}(\tau_N)]
&\le
\frac{CV(R)^{\tau_N+q}p(R)^{\tau_N+q}}
{(1+\tau_N-r+q)^{d/2}}
\le
\frac{C}{(1+\tau_N-r+q)^{d/2}}.
\end{aligned}
\end{equation}
Since \(\operatorname{nbr}_{\beta_1,\gamma_1}(\tau_N)\) is \(\mathcal H_{\beta_1}\vee\mathcal H_{\gamma_1}\)-measurable, the tower property therefore gives
\begin{equation}\label{e7.pair-conditioning}
\begin{aligned}
&\mathbb E\left[
\operatorname{nbr}_{\beta_1,\gamma_1}(\tau_N)
\operatorname{nbr}_{\beta_2,\gamma_2}(\tau_N)
\right]
=
\mathbb E\left[
\operatorname{nbr}_{\beta_1,\gamma_1}(\tau_N)
\mathbb E\left[
\operatorname{nbr}_{\beta_2,\gamma_2}(\tau_N)
\,\middle|\,
\mathcal H_{\beta_1}\vee\mathcal H_{\gamma_1}
\right]
\right].
\end{aligned}
\end{equation}
We use \eqref{e7.pair-conditioning} on the event \(\{Y^{\beta_1},Y^{\gamma_1}\ne\Delta\}\). Fix the four labels and write \(e\) for the number of distinct edges in the paths to \(\beta_2,\gamma_2\) outside the paths to \(\beta_1,\gamma_1\). Given \(\mathcal H_{\beta_1}\vee\mathcal H_{\gamma_1}\), the new Bernoulli marks are independent of all displacements, so the conditional probability that both new labels survive is \(p(R)^e\). For fixed attachment vertices or their generations along specified paths, each new edge has at most \(V(R)\) choices for its child label. Thus there are at most \(V(R)^e\) choices for the new labels. A shared new edge enters \(e\) once.

In the difference \(Y^{\beta_2}-Y^{\gamma_2}\), the common part of the two paths cancels. The old displacements contribute a known shift. Let \(a,b\) be the lengths of the two remaining new tails, allowing either to be zero. Reveal the first displacement of each nonempty tail. At a multiple fork these directions are sampled without replacement from those still available at that parent, even when other children of the same parent already lie on the old paths. Beyond these first edges the tails visit distinct parent labels outside the old paths. Their remaining displacements are independent uniform steps, also independent of the revealed information. By symmetry their signed sum has the law of \(S_h^R\), where \(h=(a-1)^++(b-1)^+\) and \(x^+=\max(x,0)\). For every choice of the revealed directions, \eqref{e4.8} gives the conditional upper bound
\[
 p(R)^e\sup_{x\in\mathbb R^d}\mathbb P\big(x+S_h^R\in[-1,1]^d\big)
 \le C p(R)^e(1+a+b)^{-d/2}
\]
for the conditional expectation of the second neighbour indicator in \eqref{e7.pair-conditioning}, since \(1+a+b\le3(1+h)\). When both tails are empty the spatial probability is bounded by one. This also covers a marked label on an existing path. We use this estimate together with \eqref{e7.fixed-pair-bound} in each case below.

By integral comparison and \eqref{e4.4}, for integers \(m,l\ge0\),
\begin{equation}\label{e7.summation-bounds}
\begin{aligned}
&\sum_{n=0}^{\infty}(1+m+n)^{-d/2}
\le
(1+m)^{-d/2}
+\frac{(1+m)^{1-d/2}}{d/2-1}
\le C(1+m)^{1-d/2}, ~m\ge0,\\
&\sum_{s=1}^{l}\sum_{n=0}^{s}(1+s+n)^{-d/2}
\le
C\sum_{s=1}^{l}s^{1-d/2}
\le CI(l), ~l\ge0.
\end{aligned}
\end{equation}

\medskip
\noindent\textbf{Case (1).}
Let $|\beta_1\wedge \beta_2|=m$ for some $0\leq m\leq r-1$. Since $|\beta_2\wedge \gamma_2|\geq r$, either $\gamma_2$ branches off from $\beta_2$, or $\gamma_2=\beta_2\wedge\gamma_2$ (see Figure~\ref{fig.e7.R1}). Let $|\beta_2\wedge \gamma_2|=m+l$ with $r-m\leq l\leq \tau_N-m-1$ and $|\gamma_2|=m+l+n$ with $0\leq n\leq \tau_N-m-l$. 

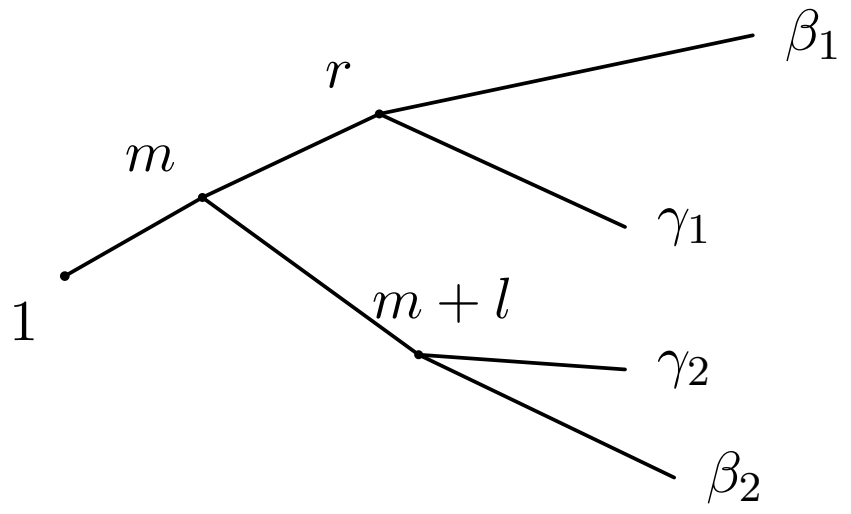
\begin{figure}[H]
\centering
\begin{tikzpicture}[
  x=1cm,
  y=1cm,
  scale=.65,
  every node/.style={sir text}
]

\draw[sir branch]
  (0,0) -- (1.4,.8) -- (3.2,1.65) -- (7,2.45);
\draw[sir branch]
  (3.2,1.65) -- (5.7,.5);
\draw[sir branch]
  (1.4,.8) -- (3.6,-.8) -- (5.7,-.95);
\draw[sir branch]
  (3.6,-.8) -- (6.2,-2.05);

\fill (0,0) circle (1.4pt);
\fill (1.4,.8) circle (1.3pt);
\fill (3.2,1.65) circle (1.3pt);
\fill (3.6,-.8) circle (1.3pt);

\node[below left=2pt] at (0,0) {$1$};
\node[above left=2pt] at (1.4,.8) {$m$};
\node[above left=2pt] at (3.2,1.65) {$r$};
\node[above right=3pt] at (2.8,-.8) {$m+l$};

\node[right=3pt] at (7,2.45) {$\beta_1$};
\node[right=3pt] at (5.7,.5) {$\gamma_1$};
\node[right=3pt] at (5.7,-.95) {$\gamma_2$};
\node[right=3pt] at (6.2,-2.05) {$\beta_2$};

\end{tikzpicture}
\caption{Case (1). \(\lvert\beta_1\wedge\beta_2\rvert<r\).}
\label{fig.e7.R1}
\end{figure}

For fixed \(\beta_1,\gamma_1,m,l,n\), there are at most \(V(R)^{\tau_N-m+n}\) choices of \((\beta_2,\gamma_2)\). On the event \(\{Y^{\beta_1},Y^{\gamma_1}\ne\Delta\}\), we have $\mathbb P\left( Y^{\beta_2},Y^{\gamma_2}\ne\Delta \,\middle|\, \mathcal H_{\beta_1}\vee\mathcal H_{\gamma_1} \right) =p(R)^{\tau_N-m+n}$. As in the proof of \eqref{e4.10}, conditioning on the first
displacements and applying \eqref{e4.8} give, for \(n\ge1\), on the same event \(\{Y^{\beta_1},Y^{\gamma_1}\ne\Delta\}\),
\begin{align}\label{e7.R1-conditional}
&\mathbb E\left[\operatorname{nbr}_{\beta_2,\gamma_2}(\tau_N)
\,\middle|\,\mathcal H_{\beta_1}\vee\mathcal H_{\gamma_1}\right]\notag\\
&=p(R)^{\tau_N-m+n}
\mathbb P\left(Y^{\beta_2}-Y^{\gamma_2}\in\mathcal N(0)
\,\middle|\,Y^{\beta_2},Y^{\gamma_2}\ne\Delta,\
\mathcal H_{\beta_1}\vee\mathcal H_{\gamma_1}\right)\notag\\
&=p(R)^{\tau_N-m+n}\mathbb P\Big(
\sum_{s=m+l+1}^{\tau_N}W^{\beta_2|s}
-\sum_{s=m+l+1}^{m+l+n}W^{\gamma_2|s}\in\mathcal N(0)
\,\Big|\,\mathcal H_{\beta_1}\vee\mathcal H_{\gamma_1}\Big)\notag\\
&\le p(R)^{\tau_N-m+n}\sup_{x\in\mathbb R^d}
\mathbb P\left(x+S_{\tau_N-m-l+n-2}^R\in[-1,1]^d\right)\notag\\
&\le\frac{Cp(R)^{\tau_N-m+n}} {(\tau_N-m-l+n-1)^{d/2}}
\le\frac{Cp(R)^{\tau_N-m+n}} {(1+\tau_N-m-l+n)^{d/2}},
\end{align}
where the last inequality holds since $(\tau_N-m-l+n-1)^{-d/2}\le 3^{d/2}(1+\tau_N-m-l+n)^{-d/2}$ when $\tau_N-m-l\ge n\ge1$. The final bound also holds when $n=0$. For fixed \(m\), setting \(s=\tau_N-m-l\) and using \eqref{e7.summation-bounds}, we have
\[
\sum_{l=r-m}^{\tau_N-m-1}
\sum_{n=0}^{\tau_N-m-l}
(1+\tau_N-m-l+n)^{-d/2}
=
\sum_{s=1}^{\tau_N-r}\sum_{n=0}^{s}
(1+s+n)^{-d/2}
\le CI(\tau_N-r).
\]
Consequently, \eqref{e7.pair-conditioning}, \eqref{e7.fixed-pair-bound}, \eqref{e7.R1-conditional}, and \eqref{e4.9} imply
\begin{align}\label{e7.R1-bound}
\mathbb E[R_1]
&\le C\sum_{r=0}^{\tau_N-1}\sum_{q=0}^{\tau_N-r}
\frac1{(1+\tau_N-r+q)^{d/2}}
\sum_{m=0}^{r-1}\sum_{l=r-m}^{\tau_N-m-1}
\sum_{n=0}^{\tau_N-m-l}
\frac{[V(R)p(R)]^{\tau_N-m+n}}
{(1+\tau_N-m-l+n)^{d/2}}\notag\\
&\le C\sum_{r=0}^{\tau_N-1}
rI(\tau_N-r)(1+\tau_N-r)^{1-d/2}\notag\\
&\le C\tau_N I(\tau_N)^2,
\end{align}
where we used \eqref{e7.summation-bounds}, \(r\le\tau_N\), and the monotonicity of \(I\).\\

In the following Cases (2)-(3), set
\begin{equation}\label{e7.last-common-generation}
n:=
|\gamma_2|-
\max\left\{
|\gamma_2\wedge\beta_1|,
|\gamma_2\wedge\gamma_1|,
|\gamma_2\wedge\beta_2|
\right\}.
\end{equation}
Let \(v\) be the last vertex on the path to \(\gamma_2\) that belongs to the union of the paths to \(\beta_1,\gamma_1,\beta_2\). Its generation is the maximum in \eqref{e7.last-common-generation}. Thus \(n=|\gamma_2|-|v|\), with \(n=0\) precisely when \(\gamma_2=v\). Since \(|\beta_2\wedge\gamma_2|\ge r\), \(v\) belongs to the part of this tree at or above generation \(r\). In Figures~\ref{fig.e7.R2} and~\ref{fig.e7.R3}, the subcases specify the segment containing \(v\). A vertex shared by several segments may occur in more than one upper bound, since all contributions are nonnegative. The endpoint \(v=\beta_2\) gives only \(\gamma_2=\beta_2\) and has zero neighbour indicator.

\medskip
\noindent\textbf{Case (2).}
Let \(|\beta_1\wedge\beta_2|=r+l\), where \(1\le l\le\tau_N-r\). Put \(u=\beta_1\wedge\gamma_1\) and \(w=\beta_1\wedge\beta_2\). In Figure~\ref{fig.e7.R2}, the four possible segments containing \(v\) run from \(w\) to \(\beta_2\), from \(u\) to \(w\), from \(w\) to \(\beta_1\), and from \(u\) to \(\gamma_1\), respectively. Write \(R_2^{(i)}(q,r,l),\ldots,R_2^{(iv)}(q,r,l)\) for the corresponding nonnegative sums. If \(l=\tau_N-r\), then \(w=\beta_1=\beta_2\), and the first segment contributes zero.

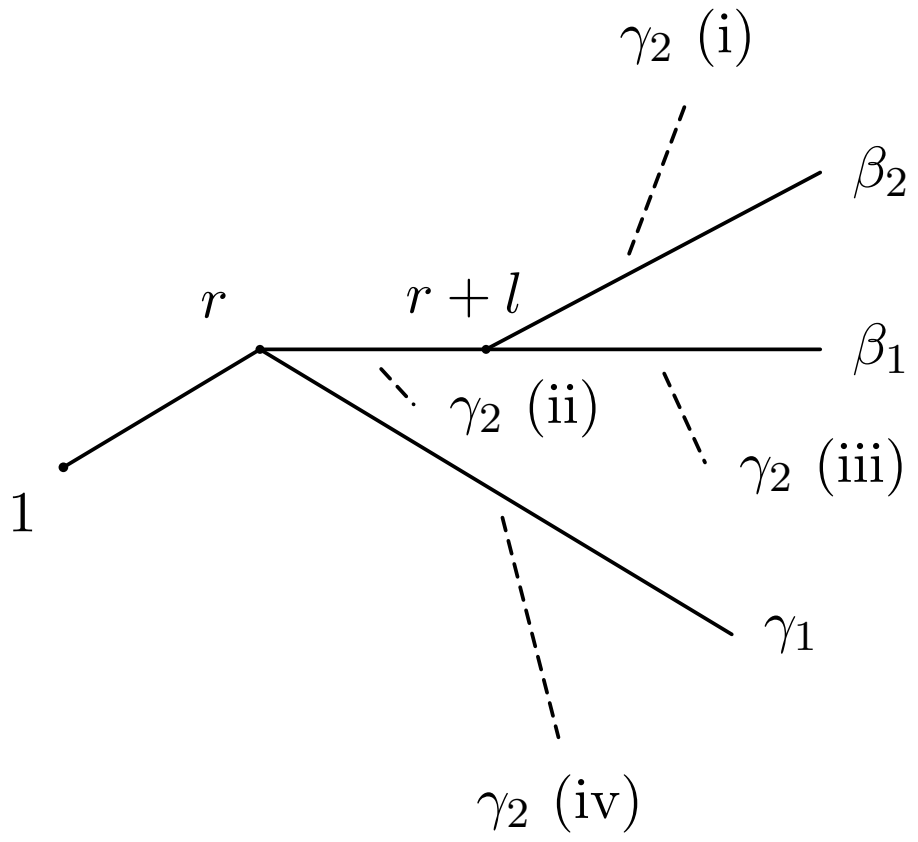
\begin{figure}[H]
\centering
\begin{tikzpicture}[
  x=1cm,
  y=1cm,
  scale=.65,
  every node/.style={sir text}
]

\draw[sir branch]
  (0,0) -- (2,1.2) -- (4.3,1.2) -- (7.7,1.2);
\draw[sir branch]
  (4.3,1.2) -- (7.7,3);
\draw[sir branch]
  (2,1.2) -- (6.8,-1.7);

\fill (0,0) circle (1.4pt);
\fill (2,1.2) circle (1.3pt);
\fill (4.3,1.2) circle (1.3pt);

\node[below left=2pt] at (0,0) {$1$};
\node[above left=3pt] at (2,1.2) {$r$};
\node[above left=3pt] at (5,1.2) {$r+l$};

\node[right=3pt] at (7.7,1.2) {$\beta_1$};
\node[right=3pt] at (7.7,3) {$\beta_2$};
\node[right=3pt] at (6.8,-1.7) {$\gamma_1$};

\draw[sir case]
  (5.66,1.92) -- (6.35,3.75);
\node[above=3pt] at (6.35,3.75)
  {$\gamma_2\ \mathrm{(i)}$};

\draw[sir case]
  (3.05,1.2) -- (3.6,.6);
\node[right=3pt] at (3.6,.6)
  {$\gamma_2\ \mathrm{(ii)}$};

\draw[sir case]
  (6,1.2) -- (6.55,0);
\node[right=3pt] at (6.55,0)
  {$\gamma_2\ \mathrm{(iii)}$};

\draw[sir case]
  (4.4,-.25) -- (5.05,-2.8);
\node[below=3pt] at (5.05,-2.8)
  {$\gamma_2\ \mathrm{(iv)}$};

\end{tikzpicture}
\caption{Case (2), \(\lvert\beta_1\wedge\beta_2\rvert>r\). The solid lines are the paths to \(\beta_1,\gamma_1,\beta_2\). Each dashed line shows a possible path from the attachment vertex \(v\) to \(\gamma_2\). If \(n=0\), then \(\gamma_2=v\). A shared endpoint may be included in the bounds for each adjoining segment.}
\label{fig.e7.R2}
\end{figure}

\medskip
\noindent\textbf{Case (2.i).}
Let \(|\beta_2\wedge\gamma_2|=r+l+m\) and \(|\gamma_2|=r+l+m+n\), where \(0\le m\le\tau_N-r-l-1\) and \(0\le n\le\tau_N-r-l-m\). As in Case~(1), conditioning on the first displacements and applying \eqref{e4.8} give, for \(n\ge1\), on \(\{Y^{\beta_1},Y^{\gamma_1}\ne\Delta\}\),
\begin{align}\label{e7.R2i-neighbour}
&\mathbb E\left[\operatorname{nbr}_{\beta_2,\gamma_2}(\tau_N)
\,\middle|\,\mathcal H_{\beta_1}\vee\mathcal H_{\gamma_1}\right]\notag\\
&=p(R)^{\tau_N-r-l+n}
\mathbb P\left(Y^{\beta_2}-Y^{\gamma_2}\in\mathcal N(0)
\,\middle|\,Y^{\beta_2},Y^{\gamma_2}\ne\Delta,\
\mathcal H_{\beta_1}\vee\mathcal H_{\gamma_1}\right)\notag\\
&=p(R)^{\tau_N-r-l+n}\mathbb P\Big(
\sum_{s=r+l+m+1}^{\tau_N}W^{\beta_2|s}
-\sum_{s=r+l+m+1}^{r+l+m+n}W^{\gamma_2|s}\in\mathcal N(0)
\,\Big|\,\mathcal H_{\beta_1}\vee\mathcal H_{\gamma_1}\Big)\notag\\
&\le p(R)^{\tau_N-r-l+n}\sup_{x\in\mathbb R^d}
\mathbb P\left(x+S_{\tau_N-r-l-m+n-2}^R\in[-1,1]^d\right)\notag\\
&\le\frac{Cp(R)^{\tau_N-r-l+n}}
{(1+\tau_N-r-l-m+n)^{d/2}}.
\end{align}
The final bound also holds when \(n=0\). Using the same label-counting argument as in Case~(1), together with \eqref{e7.pair-conditioning}, \eqref{e7.fixed-pair-bound}, and \eqref{e4.9}, we obtain
\begin{align}\label{e7.R2i}
\mathbb E[R_2^{(i)}(q,r,l)]
&\le\sum_{|\beta_1|=\tau_N}
\sum_{\substack{|\gamma_1|=r+q\\|\beta_1\wedge\gamma_1|=r}}
\mathbb E[\operatorname{nbr}_{\beta_1,\gamma_1}(\tau_N)]\notag\\
&\qquad\times\sum_{m=0}^{\tau_N-r-l-1}\sum_{n=0}^{\tau_N-r-l-m}
\frac{C[V(R)p(R)]^{\tau_N-r-l+n}}
{(1+\tau_N-r-l-m+n)^{d/2}}\notag\\
&\le\frac{C}{(1+\tau_N-r+q)^{d/2}}
\sum_{m=0}^{\tau_N-r-l-1}\sum_{n=0}^{\tau_N-r-l-m}
\frac1{(1+\tau_N-r-l-m+n)^{d/2}}\notag\\
&\le\frac{CI(\tau_N-r-l)}{(1+\tau_N-r+q)^{d/2}}.
\end{align}
The last inequality follows from \eqref{e7.summation-bounds}
with \(s=\tau_N-r-l-m\). If \(l=\tau_N-r\), the sum is empty
and \(R_2^{(i)}(q,r,l)=0\).

\medskip
\noindent\textbf{Case (2.ii).}
Let \(|\beta_1\wedge\gamma_2|=r+m\) and \(|\gamma_2|=r+m+n\), where \(0\le m\le l\) and \(0\le n\le\tau_N-r-m\). By \eqref{e7.last-common-generation}, the additional paths have no edge in common. For \(l<\tau_N-r\) and \(n\ge1\), the same argument gives, on \(\{Y^{\beta_1},Y^{\gamma_1}\ne\Delta\}\),
\begin{align}\label{e7.R2ii-neighbour}
&\mathbb E\left[\operatorname{nbr}_{\beta_2,\gamma_2}(\tau_N)
\,\middle|\,\mathcal H_{\beta_1}\vee\mathcal H_{\gamma_1}\right]\notag\\
&=p(R)^{\tau_N-r-l+n}
\mathbb P\Big(
Y_{r+l}^{\beta_1}-Y_{r+m}^{\beta_1}
+\sum_{s=r+l+1}^{\tau_N}W^{\beta_2|s}
-\sum_{s=r+m+1}^{r+m+n}W^{\gamma_2|s}\in\mathcal N(0)
\,\Big|\,\mathcal H_{\beta_1}\vee\mathcal H_{\gamma_1}
\Big)\notag\\
&\le p(R)^{\tau_N-r-l+n}\sup_{x\in\mathbb R^d}
\mathbb P\left(x+S_{\tau_N-r-l+n-2}^R\in[-1,1]^d\right)\notag\\
&\le\frac{Cp(R)^{\tau_N-r-l+n}}
{(1+\tau_N-r-l+n)^{d/2}}.
\end{align}
Here \(Y_{r+l}^{\beta_1}-Y_{r+m}^{\beta_1}\) is \(\mathcal H_{\beta_1}\)-measurable. The final bound also holds when \(l=\tau_N-r\) or \(n=0\), by conditioning on the first displacement of each nonempty path; if both paths are empty, use the bound \(1\). Consequently,
\begin{align}\label{e7.R2ii}
\mathbb E[R_2^{(ii)}(q,r,l)]
&\le\frac{C}{(1+\tau_N-r+q)^{d/2}}
\sum_{m=0}^{l}\sum_{n=0}^{\tau_N-r-m}
\frac{[V(R)p(R)]^{\tau_N-r-l+n}}
{(1+\tau_N-r-l+n)^{d/2}}\notag\\
&\le\frac{C(l+1)(1+\tau_N-r-l)^{1-d/2}}
{(1+\tau_N-r+q)^{d/2}},
\end{align}
where we used \eqref{e4.9} and \eqref{e7.summation-bounds}.

\medskip
\noindent\textbf{Case (2.iii).}
Let \(|\beta_1\wedge\gamma_2|=r+l+m\) and \(|\gamma_2|=r+l+m+n\), where \(0\le m\le\tau_N-r-l\) and \(0\le n\le\tau_N-r-l-m\). The additional paths start at \(\beta_1|(r+l)\) and \(\beta_1|(r+l+m)\) and have lengths \(\tau_N-r-l\) and \(n\), respectively. The proof of \eqref{e7.R2ii-neighbour} applies with \(Y_{r+m}^{\beta_1}\) replaced by \(Y_{r+l+m}^{\beta_1}\). 
The same conditional calculation in \eqref{e7.R2ii} gives
\begin{align}\label{e7.R2iii}
\mathbb E[R_2^{(iii)}(q,r,l)]
&\le
\sum_{|\beta_1|=\tau_N}
\sum_{\substack{|\gamma_1|=r+q\\
|\beta_1\wedge\gamma_1|=r}}
\mathbb E[
\operatorname{nbr}_{\beta_1,\gamma_1}(\tau_N)
]
\sum_{m=0}^{\tau_N-r-l}
\sum_{n=0}^{\tau_N-r-l-m}
\frac{C[V(R)p(R)]^{\tau_N-r-l+n}}
{(1+\tau_N-r-l+n)^{d/2}}\notag\\
&\le
\frac{C}{(1+\tau_N-r+q)^{d/2}}
\sum_{m=0}^{\tau_N-r-l}
\sum_{n=0}^{\tau_N-r-l-m}
\frac1{(1+\tau_N-r-l+n)^{d/2}}\notag\\
&\le
\frac{C(1+\tau_N-r-l)^{2-d/2}}
{(1+\tau_N-r+q)^{d/2}}.
\end{align}

\medskip
\noindent\textbf{Case (2.iv).}
Let \(|\gamma_1\wedge\gamma_2|=r+m\) and \(|\gamma_2|=r+m+n\), where \(0\le m\le q\) and \(0\le n\le\tau_N-r-m\). The additional paths start at \(\beta_1|(r+l)\) and \(\gamma_1|(r+m)\). Replacing \(Y_{r+m}^{\beta_1}\) by \(Y_{r+m}^{\gamma_1}\) in the proof of \eqref{e7.R2ii-neighbour} gives the same bound. Repeating the calculation in \eqref{e7.R2ii}, we obtain
\begin{align}\label{e7.R2iv}
\mathbb E[R_2^{(iv)}(q,r,l)]
&\le
\sum_{|\beta_1|=\tau_N}
\sum_{\substack{|\gamma_1|=r+q\\
|\beta_1\wedge\gamma_1|=r}}
\mathbb E[
\operatorname{nbr}_{\beta_1,\gamma_1}(\tau_N)
]
\sum_{m=0}^{q}
\sum_{n=0}^{\tau_N-r-m}
\frac{C[V(R)p(R)]^{\tau_N-r-l+n}}
{(1+\tau_N-r-l+n)^{d/2}}\notag\\
&\le
\frac{C}{(1+\tau_N-r+q)^{d/2}}
\sum_{m=0}^{q}
\sum_{n=0}^{\tau_N-r-m}
\frac1{(1+\tau_N-r-l+n)^{d/2}}\notag\\
&\le
\frac{C(q+1)(1+\tau_N-r-l)^{1-d/2}}
{(1+\tau_N-r+q)^{d/2}}.
\end{align}

\medskip
Summing \eqref{e7.R2i}--\eqref{e7.R2iv} and using \(l+1,q+1,1+\tau_N-r-l\le2\tau_N\), we obtain
\begin{equation}\label{e7.R2-bound}
\begin{aligned}
\mathbb E[R_2]
&\le\sum_{r=0}^{\tau_N-1}\sum_{q=0}^{\tau_N-r}
\sum_{l=1}^{\tau_N-r}
\Bigl[\mathbb E R_2^{(i)}(q,r,l)
+\mathbb E R_2^{(ii)}(q,r,l)
+\mathbb E R_2^{(iii)}(q,r,l)
+\mathbb E R_2^{(iv)}(q,r,l)\Bigr]\\
&\le
C\sum_{r=0}^{\tau_N-1}\sum_{q=0}^{\tau_N-r}
\frac1{(1+\tau_N-r+q)^{d/2}}
\sum_{l=1}^{\tau_N-r}
\left\{
I(\tau_N-r-l)
+\tau_N(1+\tau_N-r-l)^{1-d/2}
\right\}\\
&\le
C\tau_N I(\tau_N)
\sum_{r=0}^{\tau_N-1}\sum_{q=0}^{\tau_N-r}
(1+\tau_N-r+q)^{-d/2}\\
&\le C\tau_N I(\tau_N)^2.
\end{aligned}
\end{equation}
The third inequality  follows from \eqref{e4.4} and the monotonicity of \(I\); the last follows from \eqref{e7.summation-bounds} with \(s=\tau_N-r\) and \(n=q\).

\medskip
\noindent\textbf{Case (3).}
Here \(|\beta_1\wedge\beta_2|=r\). Let \(|\beta_2\wedge\gamma_1|=r+l\), where \(0\le l\le q\), and retain the definition of \(n\) in \eqref{e7.last-common-generation}. Put \(u=\beta_1\wedge\gamma_1\) and \(w=\beta_2\wedge\gamma_1\). The four segments in Figure~\ref{fig.e7.R3} run from \(u\) to \(\beta_1\), from \(u\) to \(w\), from \(w\) to \(\gamma_1\), and from \(w\) to \(\beta_2\), respectively. Write \(R_3^{(i)}(q,r,l),\ldots,R_3^{(iv)}(q,r,l)\) for the corresponding sums. When \(l=0\), the two fork vertices coincide, and the same segments cover a simultaneous split into three or more children. If \(l=\tau_N-r\), then \(q=\tau_N-r\) and \(\beta_2=\gamma_1\).

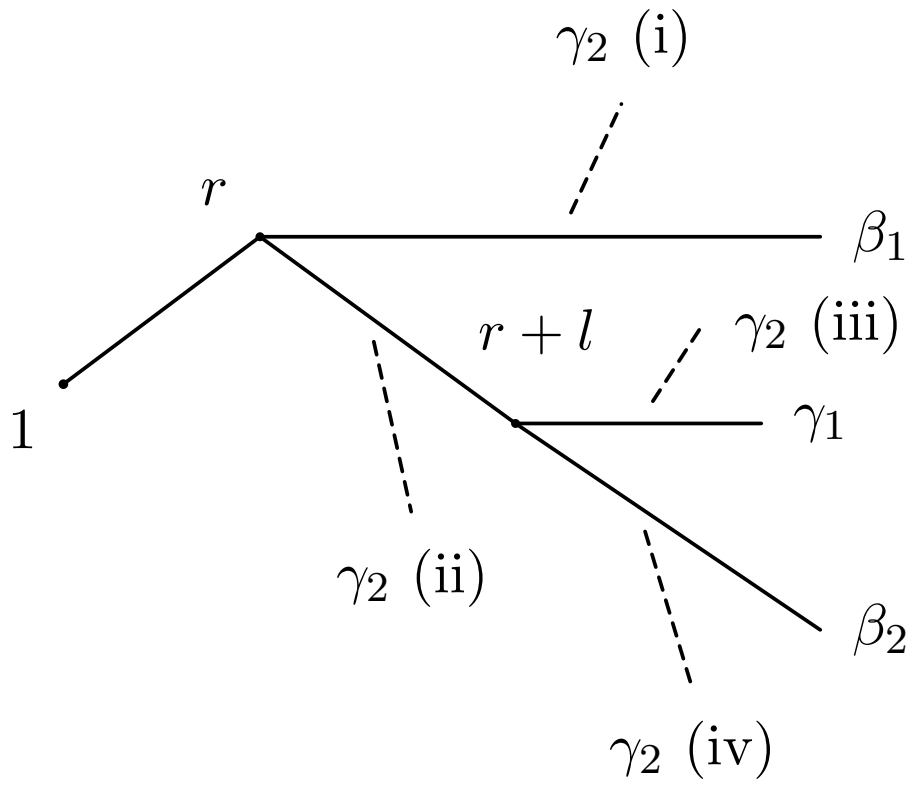
\begin{figure}[H]
\centering
\begin{tikzpicture}[
  x=1cm,
  y=1cm,
  scale=.65,
  every node/.style={sir text}
]

\draw[sir branch]
  (0,0) -- (2,1.5) -- (7.7,1.5);
\draw[sir branch]
  (2,1.5) -- (4.6,-.4) -- (7.1,-.4);
\draw[sir branch]
  (4.6,-.4) -- (7.7,-2.5);

\fill (0,0) circle (1.4pt);
\fill (2,1.5) circle (1.3pt);
\fill (4.6,-.4) circle (1.3pt);

\node[below left=2pt] at (0,0) {$1$};
\node[above left=3pt] at (2,1.5) {$r$};
\node[above=10pt,xshift=4pt] at (4.6,-.4) {$r+l$};

\node[right=3pt] at (7.7,1.5) {$\beta_1$};
\node[right=3pt] at (7.1,-.4) {$\gamma_1$};
\node[right=3pt] at (7.7,-2.5) {$\beta_2$};

\draw[sir case]
  (5.05,1.5) -- (5.7,2.9);
\node[above=3pt] at (5.7,2.9)
  {$\gamma_2\ \mathrm{(i)}$};

\draw[sir case]
  (3.1,.696154) -- (3.55,-1.35);
\node[below=3pt] at (3.55,-1.35)
  {$\gamma_2\ \mathrm{(ii)}$};

\draw[sir case]
  (5.85,-.4) -- (6.5,.6);
\node[right=3pt] at (6.5,.6)
  {$\gamma_2\ \mathrm{(iii)}$};

\draw[sir case]
  (5.84,-1.24) -- (6.4,-3.1);
\node[below=3pt] at (6.4,-3.1)
  {$\gamma_2\ \mathrm{(iv)}$};

\end{tikzpicture}
\caption{Case (3), \(\lvert\beta_1\wedge\beta_2\rvert=r\). The solid lines are the paths to \(\beta_1,\gamma_1,\beta_2\). Each dashed line joins a possible attachment vertex \(v\) to \(\gamma_2\). The two forks coincide when \(l=0\), and \(\gamma_2=v\) when \(n=0\).}
\label{fig.e7.R3}
\end{figure}

\medskip
\noindent\textbf{Case (3.i).}
Let \(|\gamma_2\wedge\beta_1|=r+m\) and \(|\gamma_2|=r+m+n\), where \(0\le m\le\tau_N-r\) and \(0\le n\le\tau_N-r-m\). As in \eqref{e7.R2ii},
\begin{align}\label{e7.R3i}
\mathbb E[R_3^{(i)}(q,r,l)]
&\le
\frac{C}{(1+\tau_N-r+q)^{d/2}}
\sum_{m=0}^{\tau_N-r}
\sum_{n=0}^{\tau_N-r-m}
\frac{[V(R)p(R)]^{\tau_N-r-l+n}}
{(1+\tau_N-r-l+n)^{d/2}}\notag\\
&\le
\frac{C(1+\tau_N-r)(1+\tau_N-r-l)^{1-d/2}}
{(1+\tau_N-r+q)^{d/2}}.
\end{align}

\medskip
\noindent\textbf{Case (3.ii).}
Let \(|\gamma_2\wedge\gamma_1|=r+m\) and \(|\gamma_2|=r+m+n\), where \(0\le m\le l\) and \(0\le n\le\tau_N-r-m\). Similarly,
\begin{align}\label{e7.R3ii}
\mathbb E[R_3^{(ii)}(q,r,l)]
&\le
\frac{C}{(1+\tau_N-r+q)^{d/2}}
\sum_{m=0}^{l}
\sum_{n=0}^{\tau_N-r-m}
\frac{[V(R)p(R)]^{\tau_N-r-l+n}}
{(1+\tau_N-r-l+n)^{d/2}}\notag\\
&\le
\frac{C(l+1)(1+\tau_N-r-l)^{1-d/2}}
{(1+\tau_N-r+q)^{d/2}}.
\end{align}

\medskip
\noindent\textbf{Case (3.iii).}
Let \(|\gamma_2\wedge\gamma_1|=r+l+m\) and \(|\gamma_2|=r+l+m+n\), where \(0\le m\le q-l\) and \(0\le n\le\tau_N-r-l-m\). The same calculation gives
\begin{align}\label{e7.R3iii}
\mathbb E[R_3^{(iii)}(q,r,l)]
&\le
\frac{C}{(1+\tau_N-r+q)^{d/2}}
\sum_{m=0}^{q-l}
\sum_{n=0}^{\tau_N-r-l-m}
\frac{[V(R)p(R)]^{\tau_N-r-l+n}}
{(1+\tau_N-r-l+n)^{d/2}}\notag\\
&\le
\frac{C(q-l+1)(1+\tau_N-r-l)^{1-d/2}}
{(1+\tau_N-r+q)^{d/2}}\notag\\
&\le
\frac{C(1+\tau_N-r-l)^{2-d/2}}
{(1+\tau_N-r+q)^{d/2}},
\end{align}
where the last inequality uses \(q\le\tau_N-r\).

\medskip
\noindent\textbf{Case (3.iv).}
Let \(|\gamma_2\wedge\beta_2|=r+l+m\) and \(|\gamma_2|=r+l+m+n\), where \(0\le m\le\tau_N-r-l-1\) and \(0\le n\le\tau_N-r-l-m\). As in \eqref{e7.R2i},
\begin{align}\label{e7.R3iv}
\mathbb E[R_3^{(iv)}(q,r,l)]
&\le
\frac{C}{(1+\tau_N-r+q)^{d/2}}
\sum_{m=0}^{\tau_N-r-l-1}
\sum_{n=0}^{\tau_N-r-l-m}
\frac{[V(R)p(R)]^{\tau_N-r-l+n}}
{(1+\tau_N-r-l-m+n)^{d/2}}\notag\\
&\le
\frac{CI(\tau_N-r-l)}
{(1+\tau_N-r+q)^{d/2}}.
\end{align}
If \(l=\tau_N-r\), then the sum is empty and \(R_3^{(iv)}(q,r,l)=0\).

\medskip
Summing \eqref{e7.R3i}--\eqref{e7.R3iv} over \(l,r,q\), and using \(0\le l\le q\le\tau_N-r\), we obtain
\begin{equation}\label{e7.R3-bound}
\begin{aligned}
\mathbb E[R_3]
&\le\sum_{r=0}^{\tau_N-1}\sum_{q=0}^{\tau_N-r}
\sum_{l=0}^{q}
\Bigl[\mathbb E R_3^{(i)}(q,r,l)
+\mathbb E R_3^{(ii)}(q,r,l)
+\mathbb E R_3^{(iii)}(q,r,l)
+\mathbb E R_3^{(iv)}(q,r,l)\Bigr]\\
&\le
C\sum_{r=0}^{\tau_N-1}\sum_{q=0}^{\tau_N-r}
\frac1{(1+\tau_N-r+q)^{d/2}}
\sum_{l=0}^{q}
\left\{
I(\tau_N-r-l)
+\tau_N(1+\tau_N-r-l)^{1-d/2}
\right\}\\
&\le
C\tau_N I(\tau_N)
\sum_{r=0}^{\tau_N-1}\sum_{q=0}^{\tau_N-r}
(1+\tau_N-r+q)^{-d/2}\\
&\le C\tau_N I(\tau_N)^2.
\end{aligned}
\end{equation}
The third inequality uses \eqref{e4.4} and the monotonicity of \(I\); the last follows from \eqref{e7.summation-bounds} with \(s=\tau_N-r\) and \(n=q\).\\

Finally, \eqref{e7.R-target}, \eqref{e7.R1-bound}, \eqref{e7.R2-bound} and \eqref{e7.R3-bound} give
\begin{equation}\label{e7.second-moment-bound}
\begin{aligned}
\mathbb E[Z_1(\tau_N)^2]
&\le
2\Big(\frac{N}{V(R)}\Big)^2
\sum_{i=1}^{3}\mathbb E[R_i]
\le
C\tau_N\bigg(\frac{NI(\tau_N)}{V(R)}\bigg)^2
\le C\tau_N.
\end{aligned}
\end{equation}
The last inequality follows from \eqref{e4.7} with \(T=1\), since \(\tau_N\le[N]\) for sufficiently large \(R\) by \eqref{e5.10}. This proves the second assertion.
\end{proof}


\clearpage

\section{Survival during the last \texorpdfstring{$\tau_N$}{tau-N} generations}\label{sec8}

The proof of Lemma~\ref{5l6.3} in Section~\ref{SIR-section6} was reduced to the estimates below. We also use these estimates in the proof of Lemma~\ref{5l6.7}.

\medskip
For \(|\beta|=n\ge\tau_N\), we introduce
\begin{equation}\label{e8.Ibeta}
I_\beta(n):=\frac{N}{V(R)}
\sum_{\substack{|\gamma|\le n\\\gamma_0=\beta_0}}
\operatorname{nbr}_{\beta,\gamma}(n)
\mathbf1_{\{|\beta\wedge\gamma|>n-\tau_N\}}.
\end{equation}
Here \(\operatorname{nbr}_{\beta,\gamma}(n)\) is defined in \eqref{e4.3}. In particular, \(I_\beta(n)=0\) if \(Y^\beta=\Delta\).

\begin{lemma}\label{5l10.1}
Under the initial conditions of Lemma~\ref{SIR-lemma5.1}, for all \(j=0,1,2\) and \(T>0\),
\begin{align}
(i)\quad&
\lim_{R\to\infty}\frac1{N^2}
\sum_{n=\tau_N}^{[TN]-1}\sum_{|\beta|=n}
\mathbb E\Bigl[
\mathbf1_{\{Y^\beta\ne\Delta\}}
\mathbf1_{\{n-\tau_N<\zeta_\beta^j\le n\}}
\bigl(I_\beta(n)+1\bigr)
\Bigr]=0,
\label{e8.recent-beta}\\[1.2ex]
(ii)\quad&
\lim_{R\to\infty}\frac1{NV(R)}
\sum_{n=\tau_N}^{[TN]-1}\sum_{|\beta|=n}
\mathbb E\Biggl[
\sum_{\substack{|\gamma|\le n\\\gamma_0=\beta_0}}
\operatorname{nbr}_{\beta,\gamma}(n)
\mathbf1_{\{|\beta\wedge\gamma|>n-\tau_N\}}
\mathbf1_{\{n-\tau_N<\zeta_\gamma^j\le|\gamma|\}}
\Biggr]=0.
\label{e8.recent-gamma}
\end{align}
\end{lemma}
The proof of Lemma \ref{5l10.1} is given at the end of this section.

\medskip
\begin{proof}[Proof of Lemma~\ref{5l6.7} assuming Lemma~\ref{5l10.1}]
Fix \(j\in\{1,2\}\) and \(T>0\), and take \(R\) sufficiently large that \(1\le\tau_N<[TN]\). By definition,
\[
K_t^{j,5}(\phi)
=\frac1{N^2}
\sum_{n=\tau_N}^{[tN]-1}\sum_{|\beta|=n}
\mathbf1_{\{\zeta_\beta^1>n-\tau_N\}}
\mathbf1_{\{\zeta_\beta^0>n\}}
\phi\Big(\frac{Y^\beta_{n-\tau_N}}{\sqrt N}\Big).
\]
Since \(X_s^1=X_{n/N}^1\) for \(n/N\le s<(n+1)/N\),  \eqref{5e1.7} and \eqref{5e1.4} give
\begin{align*}
\int_0^t X_s^1(\phi)\,ds
&=\frac1{N^2}
\sum_{n=0}^{[tN]-1}\sum_{|\beta|=n}
\mathbf1_{\{\zeta_\beta^1>n\}}
\phi\Big(\frac{Y^\beta}{\sqrt N}\Big)
+\Big(t-\frac{[tN]}N\Big)X_{[tN]/N}^1(\phi).
\end{align*}
Thus, for \(0\le t\le T\),
\begin{align*}
&\left|K_t^{j,5}(\phi)-\int_0^t X_s^1(\phi)\,ds\right|\\
&\le\frac1{N^2}
\sum_{n=\tau_N}^{[tN]-1}\sum_{|\beta|=n}
\Biggl|
\mathbf1_{\{\zeta_\beta^1>n-\tau_N\}}
\mathbf1_{\{\zeta_\beta^0>n\}}
\phi\Big(\frac{Y^\beta_{n-\tau_N}}{\sqrt N}\Big)
-\mathbf1_{\{\zeta_\beta^1>n\}}
\phi\Big(\frac{Y^\beta}{\sqrt N}\Big)
\Biggr|\\
&~\quad+
\frac{\|\phi\|_\infty}{N^2}
\sum_{n=0}^{([tN]\wedge\tau_N)-1}Z_n^1(1)
+\frac{\|\phi\|_\infty}{N^2}Z_{[tN]}^1(1)\\
&=:I_4(t)+I_5(t)+I_6(t).
\end{align*}
We first estimate \(I_5(t)\) and \(I_6(t)\). By \eqref{5e1.2} and \eqref{eq:four-easy-GW-moments}
\begin{align}\label{lem6.9-I5}
\mathbb E\Big[\sup_{0\le t\le T}I_5(t)\Big]
&\le\frac{\|\phi\|_\infty}{N^2}
\sum_{n=0}^{\tau_N-1}\mathbb E[Z_n^0(1)]\notag\\
&=\frac{\|\phi\|_\infty X_0^0(1)}{N}
\sum_{n=0}^{\tau_N-1}\Big(1+\frac\theta N\Big)^n\notag\\
&\le C_T X_0^0(1)\frac{\tau_N}{N}\longrightarrow0.
\end{align}
Also, \eqref{5e1.9} and \eqref{eq:four-easy-mass-bound} give
\begin{align}\label{lem6.9-I6}
\mathbb E\Big[\sup_{0\le t\le T}I_6(t)\Big]
&\le\frac{\|\phi\|_\infty}{N}
\mathbb E\Big[\sup_{0\le t\le T}X_t^0(1)\Big]\notag\\
&\le\frac{C_T}{N}
\bigl(X_0^0(1)+\sqrt{X_0^0(1)}\bigr)\longrightarrow0.
\end{align}
It remains to show that \(\mathbb E[I_4(T)]\to0\) since \(I_4(t)\) is nondecreasing in \(t\). For \(|\beta|=n\ge\tau_N\), put \(D_\beta=\sum_{s=n-\tau_N+1}^{n}W^{\beta|s}\). These marks are defined for every label, and on \(\{\zeta_\beta^0>n\}\) their sum equals \(Y^\beta-Y^\beta_{n-\tau_N}\). Using \(\zeta_\beta^1\le\zeta_\beta^0\), \(\{\zeta_\beta^0>n\}=\{Y^\beta\ne\Delta\}\), and the boundedness of \(\phi\) and \(\nabla\phi\), we obtain
\begin{align*}
&\bigg|
\mathbf1_{\{\zeta_\beta^1>n-\tau_N\}}
\mathbf1_{\{\zeta_\beta^0>n\}}
\phi\Big(\frac{Y^\beta_{n-\tau_N}}{\sqrt N}\Big)
-\mathbf1_{\{\zeta_\beta^1>n\}}
\phi\Big(\frac{Y^\beta}{\sqrt N}\Big)
\bigg|\\
&\le
\|\phi\|_\infty
\mathbf1_{\{Y^\beta\ne\Delta\}}
\mathbf1_{\{n-\tau_N<\zeta_\beta^1\le n\}}
+\frac{C}{\sqrt N}\mathbf1_{\{\zeta_\beta^0>n\}}
\|D_\beta\|_\infty.
\end{align*}
Consequently,
\begin{align*}
\E[I_4(T)]
&\le\frac{\|\phi\|_\infty}{N^2}
\sum_{n=\tau_N}^{[TN]-1}\sum_{|\beta|=n}
\mathbb E\left[
\mathbf1_{\{Y^\beta\ne\Delta\}}
\mathbf1_{\{n-\tau_N<\zeta_\beta^1\le n\}}
\right]\\
&\quad+
\frac{C}{N^2\sqrt N}
\sum_{n=\tau_N}^{[TN]-1}\sum_{|\beta|=n}
\mathbb E\left[
\mathbf1_{\{\zeta_\beta^0>n\}}
\|D_\beta\|_\infty
\right].
\end{align*}
The first term tends to zero by Lemma~\ref{5l10.1}(i), with $j=1$, since \(I_\beta(n)+1\ge1\). For the second term, \(D_\beta\) has the law of \(S_{\tau_N}^R\) and is independent of \(\{\zeta_\beta^0>n\}\), since this event depends only on the Bernoulli marks along \(\beta\). Thus 
\[
\mathbb E\left[
\mathbf1_{\{\zeta_\beta^0>n\}}
\|D_\beta\|_\infty
\right]
=p(R)^n\mathbb E[\|S_{\tau_N}^R\|_\infty]
\le Cp(R)^n\sqrt{\tau_N},
\]
where the last inequality follows from \eqref{e6.rw-first-moment}. There are \(NX_0^0(1)V(R)^n\) labels in generation \(n\), thus
\begin{align*}
&\frac{C}{N^2\sqrt N}
\sum_{n=\tau_N}^{[TN]-1}\sum_{|\beta|=n}
\mathbb E\left[
\mathbf1_{\{\zeta_\beta^0>n\}}
\|D_\beta\|_\infty
\right]\\
&\le
\frac{CNX_0^0(1)\sqrt{\tau_N}}{N^2\sqrt N}
\sum_{n=\tau_N}^{[TN]-1}\Big(1+\frac{\theta}{N}\Big)^n
\le C_T X_0^0(1)\sqrt{\frac{\tau_N}{N}}
\longrightarrow0.
\end{align*}
Thus \(\mathbb E[I_4(T)]\to0\). This, together with \eqref{lem6.9-I5} and \eqref{lem6.9-I6}, proves Lemma~\ref{5l6.7}.
\end{proof}

It remains to prove Lemma~\ref{5l10.1}.

\subsection{Proof of Lemma~\ref{5l10.1}(i)}

\begin{proof}
Fix \(T>0\). Throughout this proof, \(i\) denotes a birth generation. By \eqref{e5.10}, we may take \(R\) sufficiently large that \(1\le\tau_N<[TN]\). Applying \eqref{e4.7} with \(2T\) and \eqref{e4.9} with \(3T\), we obtain
\begin{equation}\label{e8.proof-basic}
\sup_{0\le n\le6[TN]}\Big(1+\frac{\theta}{N}\Big)^n\le C_T,
\qquad
\frac{NI(2[TN])}{V(R)}\le C_T.
\end{equation}
We will repeatedly use the elementary bounds
\begin{equation}\label{e8.proof-sums}
\sum_{q=0}^{\infty}(1+b+q)^{-d/2}
\le C(1+b)^{1-d/2},\qquad b\ge0,
\qquad
\sum_{q=0}^{L}(1+q)^{1-d/2}\le CI(L),\quad L\ge0.
\end{equation}

If \(j=0\), then \(Y^\beta\ne\Delta\) implies \(\zeta_\beta^0>n\), so the assertion is immediate. Fix \(j\in\{1,2\}\). On \(\{Y^\beta\ne\Delta\}\), all birth marks along \(\beta\) equal one by \eqref{5e1.24}. If \(n-\tau_N<\zeta_\beta^j\le n\), the birth at generation \(i=\zeta_\beta^j\) must therefore have been suppressed by the history in \eqref{5e1.4}. Since \(Z^{j-1}_k\le Z^0_k\) for every \(k\) by \eqref{5e1.2}, its destination satisfies
\[
Y^{\beta|i}\in S(R_{i-1}^{j-1})\subseteq S(R_{i-1}^0)=\{Y^\delta:|\delta|\le i-1,\ Y^\delta\ne\Delta\}.
\]
Consequently, on \(\{Y^\beta\ne\Delta\}\),
\begin{equation}\label{e8.proof-collision-union}
\mathbf1_{\{n-\tau_N<\zeta_\beta^j\le n\}}
\le
\sum_{i=n-\tau_N+1}^{n}\sum_{|\delta|\le i-1}
\mathbf1_{\{Y^{\beta|i}=Y^\delta\ne\Delta\}}.
\end{equation}
By \eqref{e8.Ibeta} and \eqref{e8.proof-collision-union},
\begin{equation}\label{e8.proof-I7-I8}
\frac1{N^2}\sum_{n=\tau_N}^{[TN]-1}\sum_{|\beta|=n}
\mathbb E\left[
\mathbf1_{\{Y^\beta\ne\Delta\}}
\mathbf1_{\{n-\tau_N<\zeta_\beta^j\le n\}}
\bigl(I_\beta(n)+1\bigr)\right]
\le I_7+I_8,
\end{equation}
where
\begin{align*}
I_7:={}&\frac1{N^2}\sum_{n=0}^{[TN]-1}\sum_{|\beta|=n}
\mathbb E\bigg[
\mathbf1_{\{Y^\beta\ne\Delta\}}
\sum_{i=(n-\tau_N)^++1}^{n}\sum_{|\delta|\le i-1}
\mathbf1_{\{Y^{\beta|i}=Y^\delta\ne\Delta\}}\bigg],\\
I_8:={}&\frac1{NV(R)}\sum_{n=\tau_N}^{[TN]-1}\sum_{|\beta|=n}
\sum_{\substack{|\gamma|\le n, \gamma_0=\beta_0\\
                |\beta\wedge\gamma|>n-\tau_N}}
\mathbb E\bigg[
\operatorname{nbr}_{\beta,\gamma}(n)
\sum_{i=n-\tau_N+1}^{n}\sum_{|\delta|\le i-1}
\mathbf1_{\{Y^{\beta|i}=Y^\delta\ne\Delta\}}\bigg].
\end{align*}
Here \(x^+=\max\{x,0\}\). The definition of \(I_7\) also includes the nonnegative terms with \(n<\tau_N\).

For \(1\le i\le|\beta|\) and \(|\delta|\le i-1\), summing over \(W^{\beta|i}\) and using \eqref{5e1.24} and symmetry give
\begin{align*}
&\mathbb P\left(Y^{\beta|i}=Y^\delta
\,\middle|\,Y^\beta,Y^\delta\ne\Delta\right)
=\frac1{V(R)}
\mathbb P\left(Y^{\beta|(i-1)}-Y^\delta\in\mathcal N(0)
\,\middle|\,Y^\beta,Y^\delta\ne\Delta\right).
\end{align*}
When \(\beta_0=\delta_0\), put \(k=|\beta\wedge\delta|\) and \(q=|\delta|-k\), so that \(k\le i-1\). Applying \eqref{e4.8} when \(\beta_0\ne\delta_0\), and \eqref{e4.10} otherwise, yields
\begin{equation}\label{e8.proof-point}
\mathbb P\left(Y^{\beta|i}=Y^\delta
\,\middle|\,Y^\beta,Y^\delta\ne\Delta\right)
\le
\begin{cases}
\displaystyle\frac{C}{V(R)(1+i+|\delta|)^{d/2}},
&\beta_0\ne\delta_0,\\[2mm]
\displaystyle\frac{C}{V(R)(1+i-k+q)^{d/2}},
&\beta_0=\delta_0.
\end{cases}
\end{equation}
If \(\delta=\beta|(i-1)\), the probability is zero since \(0\notin\mathcal N(0)\). The bounds in \eqref{e8.proof-point} still hold if we additionally condition on \(Y^\gamma\ne\Delta\).

\medskip
\noindent\textbf{Convergence of \(I_7\).}
Split \(I_7=I_7^{(a)}+I_7^{(b)}\) according to \(\delta_0\ne\beta_0\) and \(\delta_0=\beta_0\), respectively.

\medskip
\noindent\textit{Case (a): \(\delta_0\ne\beta_0\).}
Fix \(n,i,q\) with \(|\delta|=q\le i-1\). There are at most \([NX_0^0(1)]^2V(R)^{n+q}\) ordered pairs. The probability that both labels survive is \(p(R)^{n+q}\). By \eqref{e8.proof-point}, \eqref{e8.proof-basic}, and \eqref{e8.proof-sums},
\begin{align*}
I_7^{(a)}
&\le\frac{C[NX_0^0(1)]^2}{N^2V(R)}
\sum_{n=0}^{[TN]-1}\sum_{i=(n-\tau_N)^++1}^{n}
\sum_{q=0}^{i-1}(1+i+q)^{-d/2}\\
&\le\frac{CX_0^0(1)^2}{V(R)}
\sum_{n=0}^{[TN]-1}\sum_{i=(n-\tau_N)^++1}^{n}
(1+i)^{1-d/2}\\
&\le\frac{CX_0^0(1)^2\tau_N I([TN])}{V(R)}.
\end{align*}
For the last inequality, we interchange the sums of \(n,i\) and use \(i\le n\le\min\{[TN]-1,i+\tau_N-1\}\), which allows at most \(\tau_N\) values of \(n\) for each \(i\).

\medskip
\noindent\textit{Case (b): \(\delta_0=\beta_0\).}
Set \(k=|\beta\wedge\delta|\) and \(|\delta|=k+q\), where \(0\le k\le i-1\) and \(0\le q\le i-1-k\). For fixed \(n,i,k,q\), there are at most \(NX_0^0(1)V(R)^{n+q}\) pairs, and their ancestral lines contain \(n+q\) distinct Bernoulli variables. Thus \eqref{e8.proof-point}, \eqref{e8.proof-basic}, and \eqref{e8.proof-sums} give
\begin{align*}
I_7^{(b)}
&\le\frac{CNX_0^0(1)}{N^2V(R)}
\sum_{n=0}^{[TN]-1}\sum_{i=(n-\tau_N)^++1}^{n}
\sum_{k=0}^{i-1}\sum_{q=0}^{i-1-k}
(1+i-k+q)^{-d/2}\\
&\le\frac{CX_0^0(1)}{NV(R)}
\sum_{n=0}^{[TN]-1}\sum_{i=(n-\tau_N)^++1}^{n}
\sum_{k=0}^{i-1}(1+i-k)^{1-d/2}\\
&\le\frac{CX_0^0(1)[TN]\tau_N I([TN])}{NV(R)}
\le\frac{C_TX_0^0(1)\tau_N I([TN])}{V(R)}.
\end{align*}
Combining the two cases and applying \eqref{e8.proof-basic}, we obtain
\begin{equation}\label{e8.proof-I7-bound}
I_7\le
C_T\bigl(X_0^0(1)+X_0^0(1)^2\bigr)
\frac{\tau_N I([TN])}{V(R)}
\le
C_T\bigl(X_0^0(1)+X_0^0(1)^2\bigr)\frac{\tau_N}{N}
\longrightarrow0.
\end{equation}

\medskip
\noindent\textbf{Convergence of \(I_8\).}
For each nonzero summand, set \(\alpha=\beta\wedge\gamma\), \(r=|\alpha|\), \(|\beta|=r+\ell\), and \(|\gamma|=r+m\). Then \(1\le\ell<\tau_N\), \(0\le m\le\ell\), and \(r>n-\tau_N\). Split \(I_8=I_9+\widehat I_9\) according to \(i\le r\) and \(i>r\), respectively. We first estimate \(I_9\) and then bound $\hat{I_9}$ by \(I_{10}\).\\

\noindent\textit{Estimate of  \(I_{9}\).}
Here \(\beta|i=\alpha|i\) and \(|\delta|\le i-1\le r-1\). By \eqref{e4.10}, \eqref{e8.proof-basic}, and \eqref{e8.proof-sums},
\begin{align}\label{e8.I91}
&\mathbb E\Big[
\sum_{\ell=1}^{\tau_N}\sum_{m=0}^{\ell}
\sum_{\substack{\beta\ge\alpha\\|\beta|=r+\ell}}
\sum_{\substack{\gamma\ge\alpha,\ |\gamma|=r+m\\
\beta\wedge\gamma=\alpha}}
\mathbf1_{\{Y^\beta-Y^\gamma\in\mathcal N(0)\}}
\,|\,\mathcal H_\alpha\vee\mathcal H_\delta
\Big]\\
&\quad\le
\mathbf1_{\{Y^\alpha\ne\Delta\}}
\sum_{\ell=1}^{\tau_N}\sum_{m=0}^{\ell}
\frac{C[V(R)p(R)]^{\ell+m}}{(1+\ell+m)^{d/2}}
\le CI(\tau_N)\mathbf1_{\{Y^\alpha\ne\Delta\}}.\label{e8.I91-bound}
\end{align}
Since \(i>r+\ell-\tau_N\) implies \(i>r-\tau_N\), the tower property and \eqref{e8.I91}--\eqref{e8.I91-bound} yield
\begin{align*}
I_{9}
&\le\frac{CI(\tau_N)}{NV(R)}
\sum_{r=0}^{[TN]-1}\sum_{|\alpha|=r}
\mathbb E\bigg[
\mathbf1_{\{Y^\alpha\ne\Delta\}}
\sum_{i=(r-\tau_N)^++1}^{r}\sum_{|\delta|\le i-1}
\mathbf1_{\{Y^{\alpha|i}=Y^\delta\ne\Delta\}}\bigg]\\
&=C\frac{NI(\tau_N)}{V(R)}I_7.
\end{align*}
Thus \eqref{e8.proof-basic} and \eqref{e8.proof-I7-bound} give
\begin{equation}\label{e8.proof-I9-bound}
I_{9}\le
C_T\bigl(X_0^0(1)+X_0^0(1)^2\bigr)\frac{\tau_N}{N}
\longrightarrow0.
\end{equation}

\medskip
\noindent\textit{Estimate of  \(\hat{I}_{9}\).}
Here \(i>r>n-\tau_N\). Including all \(0\le r<[TN]\), \(1\le\ell\le\tau_N\), and \(0\le m\le\tau_N\), we obtain
\begin{equation}\label{e8.proof-I4}
\begin{aligned}
\hat{I}_{9}\le&\frac1{NV(R)}
\sum_{r=0}^{[TN]-1}\sum_{|\alpha|=r}
\sum_{\ell=1}^{\tau_N}\sum_{m=0}^{\tau_N}
\sum_{\substack{\beta\ge\alpha\\|\beta|=r+\ell}}
\sum_{\substack{\gamma\ge\alpha, |\gamma|=r+m\\
                \beta\wedge\gamma=\alpha}}\\
&~\times\mathbb E\bigg[
\mathbf1_{\{Y^\beta-Y^\gamma\in\mathcal N(0)\}}
\sum_{i=r+1}^{r+\ell}\sum_{|\delta|\le i-1}
\mathbf1_{\{Y^{\beta|i}=Y^\delta\ne\Delta\}}\bigg]=: I_{10}.
\end{aligned}
\end{equation}
Thus \(I_8\le I_9+I_{10}\).
The symmetric bounds \(|\beta|,|\gamma|\le r+\tau_N\) in \eqref{e8.proof-I4} will also be used in the proof of Lemma \ref{5l10.1}~(ii).\\

Next we estimate $I_{10}$ by splitting \(I_{10}=I_{10}^{(a)}+I_{10}^{(b)}\) according to \(\delta_0\ne\alpha_0\) and \(\delta_0=\alpha_0\).

\medskip
\noindent\textit{Case (a): \(\delta_0\ne\alpha_0\).}
Fix $\beta,\gamma,\delta$ satisfying the restrictions in \eqref{e8.proof-I4} and set \(|\delta|=q\le i-1\). On \(\{Y^\beta,Y^\gamma,Y^\delta\ne\Delta\}\),
\[
Y^\beta-Y^\gamma
=Y^{\beta|i}-Y^\alpha
+\sum_{s=i+1}^{r+\ell}W^{\beta|s}
-\sum_{s=r+1}^{r+m}W^{\gamma|s}.
\]
For \(m\ge1\), conditioning further on \(W^{\gamma|(r+1)}\) and applying \eqref{e4.8} give
\begin{equation}\label{e8.proof-neighbour-a}
\begin{aligned}
&\mathbb P\left(Y^\beta-Y^\gamma\in\mathcal N(0)
\,\middle|\,
\mathcal H_{\beta|i}\vee\mathcal H_\delta,
Y^\beta,Y^\gamma,Y^\delta\ne\Delta\right)\\
&\le \sup_{x\in\R^d}\P(x+S_{r+\ell-i+m-1}^R\in[-1,1]^d)
\le\frac{C}{(1+r+\ell-i+m)^{d/2}}.
\end{aligned}
\end{equation}
When \(m=0\), \(\gamma=\alpha\) and only the \(r+\ell-i\) independent steps along \(\beta\) remain. Applying \eqref{e4.8} to \(S_{r+\ell-i}^R\) gives the final bound in \eqref{e8.proof-neighbour-a}, including \(i=r+\ell\), when \(S_0^R=0\). Since \(\{Y^{\beta|i}=Y^\delta\ne\Delta\}\) is \(\mathcal H_{\beta|i}\vee\mathcal H_\delta\)-measurable, the tower property, \eqref{e8.proof-point}, and \eqref{e8.proof-neighbour-a} imply
\begin{align}\label{e8.proof-joint-a}
&\mathbb P\left(Y^\beta-Y^\gamma\in\mathcal N(0),
Y^{\beta|i}=Y^\delta
\,\middle|\,Y^\beta,Y^\gamma,Y^\delta\ne\Delta\right)\\
&\le
\frac{C}{V(R)}
\frac1{(1+r+\ell-i+m)^{d/2}}
\frac1{(1+r+q)^{d/2}},\label{e8.proof-joint-a-bound}
\end{align}
where we used \(i\ge r+1\).

\medskip
For fixed \(r,\ell,m,i,q\), there are at most \([NX_0^0(1)]^2V(R)^{r+\ell+m+q}\) triples \((\beta,\gamma,\delta)\), and each satisfies \(\mathbb P(Y^\beta,Y^\gamma,Y^\delta\ne\Delta)
=p(R)^{r+\ell+m+q}\). On the enlarged index set, \(r<[TN]\), \(\ell,m\le\tau_N<[TN]\), and \(q\le i-1<r+\ell\), so \(r+\ell+m+q<5[TN]\). Thus the first bound in \eqref{e8.proof-basic} applies here and in the two cases below. By \eqref{e8.proof-I4}, \eqref{e8.proof-joint-a}--\eqref{e8.proof-joint-a-bound}, and \eqref{e8.proof-basic},
\begin{align*}
I_{10}^{(a)}
&\le\frac{C[NX_0^0(1)]^2}{NV(R)^2}
\sum_{r=0}^{[TN]-1}\sum_{\ell=1}^{\tau_N}\sum_{m=0}^{\tau_N}
\sum_{i=r+1}^{r+\ell}\sum_{q=0}^{i-1}
\frac1{(1+r+\ell-i+m)^{d/2}(1+r+q)^{d/2}}\\
&\le\frac{CNX_0^0(1)^2}{V(R)^2}
\sum_{r=0}^{[TN]-1}(1+r)^{1-d/2}
\sum_{\ell=1}^{\tau_N}\sum_{i=r+1}^{r+\ell}
(1+r+\ell-i)^{1-d/2}\\
&\le\frac{CNX_0^0(1)^2\tau_N I([TN])I(\tau_N)}{V(R)^2}
\le C_TX_0^0(1)^2\frac{\tau_N}{N}.
\end{align*}
The second inequality follows by summing over \(q,m\) using \eqref{e8.proof-sums}; the third uses \eqref{e4.4}, and the last uses \eqref{e8.proof-basic}.

\medskip
\noindent\textit{Case (b): \(\delta_0=\alpha_0\).}
Write \(I_{10}^{(b)}=I_{10}^{(b,1)}+I_{10}^{(b,2)}\) by restricting the sum to \(|\gamma\wedge\delta|\le|\beta\wedge\delta|\) and \(|\gamma\wedge\delta|>|\beta\wedge\delta|\), respectively; see Figure~\ref{fig.e8.I4b}.

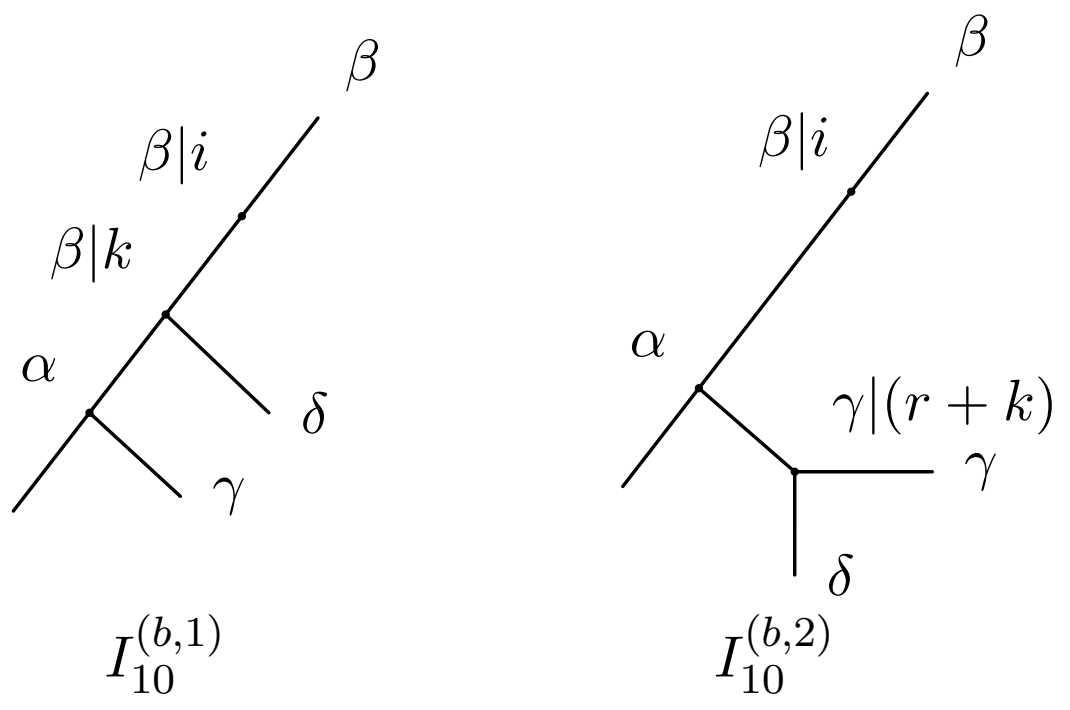
\begin{figure}[!htbp]
\centering
\begin{tikzpicture}[
  x=1cm,
  y=1cm,
  scale=.65,
  every node/.style={
    font=\small,
    inner sep=2pt,
    outer sep=1pt
  },
  every path/.style={
    line width=.65pt,
    line cap=round,
    line join=round
  }
]

\begin{scope}
  \coordinate (La) at (.775,1);
  \coordinate (Lk) at (1.55,2);
  \coordinate (Li) at (2.325,3);

  \draw (0,0) -- (3.1,4);
  \draw (La) -- (1.7,.15);
  \draw (Lk) -- (2.6,1);

  \fill (La) circle (1.2pt);
  \fill (Lk) circle (1.2pt);
  \fill (Li) circle (1.2pt);

  \node[above left=3pt] at (La) {$\alpha$};
  \node[above left=3pt] at (Lk) {$\beta|k$};
  \node[above left=3pt] at (Li) {$\beta|i$};

  \node[above right=2pt] at (3.1,4) {$\beta$};
  \node[right=3pt] at (1.7,.15) {$\gamma$};
  \node[right=3pt] at (2.6,1) {$\delta$};

  \node at (1.55,-1.45) {$I_{10}^{(b,1)}$};
\end{scope}

\begin{scope}[xshift=6.2cm]
  \coordinate (Ra) at (.775,1.25);
  \coordinate (Rk) at (1.75,.40);
  \coordinate (Ri) at (2.325,3.25);

  \draw (0,.25) -- (3.1,4.25);
  \draw (Ra) -- (Rk) -- (3.15,.40);
  \draw (Rk) -- (1.75,-.65);

  \fill (Ra) circle (1.2pt);
  \fill (Rk) circle (1.2pt);
  \fill (Ri) circle (1.2pt);

  \node[above left=3pt] at (Ra) {$\alpha$};
  \node[above left=1pt] at (Ri) {$\beta|i$};
  \node[above right=4pt] at (Rk) {$\gamma|(r+k)$};

  \node[above right=2pt] at (3.1,4.25) {$\beta$};
  \node[right=3pt] at (3.15,.40) {$\gamma$};
  \node[right=3pt] at (1.75,-.65) {$\delta$};

  \node at (1.55,-1.45) {$I_{10}^{(b,2)}$};
\end{scope}

\end{tikzpicture}
\caption{Cases (b,1) and (b,2) for \(I_{10}^{(b)}\).}
\label{fig.e8.I4b}
\end{figure}

\medskip
\noindent\textit{Case (b,1).}
Let \(k=|\beta\wedge\delta|\) and \(|\delta|=k+q\), where \(0\le k\le i-1\) and \(0\le q\le i-1-k\). Here \(|\gamma\wedge\delta|\le r\), since otherwise \(\beta\wedge\delta=\alpha\) and \(|\beta\wedge\delta|<|\gamma\wedge\delta|\). Condition on \(\mathcal H_{\beta|i}\vee\mathcal H_\delta\) and on \(Y^\beta,Y^\gamma,Y^\delta\ne\Delta\). The latter event involves only the Bernoulli marks. Write \(h=r+\ell-i\). If \(m\ge1\), condition also on \(W^{\gamma|(r+1)}\). In particular, when all three paths take distinct children of \(\alpha\), this direction is sampled from those left after the directions of the other two children have been revealed. For each value of this direction, the \(h\) remaining steps along \(\beta\) and the \(m-1\) remaining steps along \(\gamma\) use independent permutations at distinct parents whose displacements have not been revealed. By symmetry, \(Y^\beta-Y^\gamma\) then has the law of a known shift of \(S_{h+m-1}^R\). By \eqref{e4.8} the conditional neighbour probability is at most \(C(1+h+m)^{-d/2}\), uniformly in the revealed direction. If \(m=0\), only the \(h\) steps along \(\beta\) remain, giving the same bound with \(m=0\). These bounds include an empty sum of steps because \(S_0^R=0\).

Using the second bound in \eqref{e8.proof-point} and the tower property as in \eqref{e8.proof-joint-a}--\eqref{e8.proof-joint-a-bound}, we obtain
\begin{align*}
&\mathbb P\left(Y^\beta-Y^\gamma\in\mathcal N(0),
Y^{\beta|i}=Y^\delta
\,\middle|\,Y^\beta,Y^\gamma,Y^\delta\ne\Delta\right)\\
&\le
\frac{C}{V(R)}
\frac1{(1+r+\ell-i+m)^{d/2}}
\frac1{(1+i-k+q)^{d/2}}.
\end{align*}
For fixed \(r,\ell,m,i,k,q\), there are at most \(NX_0^0(1)V(R)^{r+\ell+m+q}\) triples. Their ancestral lines contain \(r+\ell+m+q\) distinct Bernoulli variables. Combining these counts with \eqref{e8.proof-basic} gives
\begin{align*}
I_{10}^{(b,1)}
&\le\frac{CX_0^0(1)}{V(R)^2}
\sum_{r=0}^{[TN]-1}\sum_{\ell=1}^{\tau_N}\sum_{m=0}^{\tau_N}
\sum_{i=r+1}^{r+\ell}\sum_{k=0}^{i-1}\sum_{q=0}^{i-1-k}
\frac1{(1+r+\ell-i+m)^{d/2}(1+i-k+q)^{d/2}}\\
&\le\frac{CX_0^0(1)I(2[TN])}{V(R)^2}
\sum_{r=0}^{[TN]-1}\sum_{\ell=1}^{\tau_N}\sum_{i=r+1}^{r+\ell}
(1+r+\ell-i)^{1-d/2}\\
&\le\frac{CX_0^0(1)[TN]\tau_N I(2[TN])I(\tau_N)}{V(R)^2}
\le C_TX_0^0(1)\frac{\tau_N}{N}.
\end{align*}
Here \eqref{e8.proof-sums} and \eqref{e4.4} give
\[
\sum_{k=0}^{i-1}\sum_{q=0}^{i-1-k}(1+i-k+q)^{-d/2}
\le CI(i)\le CI(2[TN]),
\]
since \(i\le r+\ell<2[TN]\). The remaining sums are bounded as in Case~(a), and the last inequality uses \eqref{e8.proof-basic}.

\medskip
\noindent\textit{Case (b,2).}
Here \(\beta\wedge\delta=\alpha\).
Let \(\gamma\wedge\delta=\gamma|(r+k)\) and \(|\delta|=r+k+q\), where \(1\le k\le m\wedge(i-1-r)\) and \(0\le q\le i-1-r-k\). As in \eqref{e8.proof-neighbour-a}, conditioning also on $W^{\gamma|(r+k+1)}$ when $m>k$, we obtain
\[
\begin{aligned}
&\mathbb P\left(Y^\beta-Y^\gamma\in\mathcal N(0)
\,\middle|\,
\mathcal H_{\beta|i}\vee\mathcal H_\delta,
\ Y^\beta,Y^\gamma,Y^\delta\ne\Delta\right)\\
&\le\frac{C}{(1+r+\ell-i+m-k)^{d/2}}.
\end{aligned}
\]
When \(m=k\), \(\gamma\) lies on the revealed path to \(\delta\), so only the \(r+\ell-i\) remaining steps along \(\beta\) enter the bound, with \(S_0^R=0\) if \(i=r+\ell\). Since \(|\delta|-|\beta\wedge\delta|=k+q\), \eqref{e8.proof-point} gives
\[
\mathbb P\left(Y^{\beta|i}=Y^\delta
\,\middle|\,Y^\beta,Y^\gamma,Y^\delta\ne\Delta\right)
\le\frac{C}{V(R)(1+i-r+k+q)^{d/2}}
\le\frac{C}{V(R)(1+k+q)^{d/2}}.
\]
The tower property therefore yields
\[
\begin{aligned}
&\mathbb P\left(Y^\beta-Y^\gamma\in\mathcal N(0),
\ Y^{\beta|i}=Y^\delta
\,\middle|\,Y^\beta,Y^\gamma,Y^\delta\ne\Delta\right)\\
&\le
\frac{C}{V(R)(1+r+\ell-i+m-k)^{d/2}(1+k+q)^{d/2}}.
\end{aligned}
\]
For fixed $r,\ell,m,i,k,q$, the number of triples $(\beta,\gamma,\delta)$ is at most $NX_0^0(1)V(R)^{r+\ell+m+q}$, and $\P(Y^{\beta},Y^\gamma,Y^\delta\neq\Delta) = p(R)^{r+\ell+m+q}$. Thus \eqref{e8.proof-basic} and \eqref{e8.proof-sums} imply
\begin{align*}
I_{10}^{(b,2)}
&\le\frac{CX_0^0(1)}{V(R)^2}
\sum_{r=0}^{[TN]-1}\sum_{\ell=1}^{\tau_N}\sum_{m=0}^{\tau_N}
\sum_{i=r+1}^{r+\ell}\\
&\qquad{}\times
\sum_{k=1}^{m\wedge(i-1-r)}\sum_{q=0}^{i-1-r-k}
\frac1{(1+r+\ell-i+m-k)^{d/2}(1+k+q)^{d/2}}\\
&\le\frac{CX_0^0(1)}{V(R)^2}
\sum_{r=0}^{[TN]-1}\sum_{\ell=1}^{\tau_N}\sum_{m=0}^{\tau_N}
\sum_{k=1}^{m}(1+k)^{1-d/2}
\sum_{i=r+1}^{r+\ell}(1+r+\ell-i+m-k)^{-d/2}\\
&\le\frac{CX_0^0(1)}{V(R)^2}
\sum_{r=0}^{[TN]-1}\sum_{\ell=1}^{\tau_N}\sum_{m=0}^{\tau_N}
\sum_{k=1}^{m}(1+k)^{1-d/2}(1+m-k)^{1-d/2}\\
&\le\frac{CX_0^0(1)[TN]\tau_N I(\tau_N)^2}{V(R)^2}
\le C_TX_0^0(1)\frac{\tau_N}{N}.
\end{align*}
The second inequality follows by summing over \(q\) and extending the range of \(k\) to \(1\le k\le m\).  For the third, sum over $i$ using \eqref{e8.proof-sums}. For the fourth, interchange the sums over \(m,k\) and use \eqref{e4.4}:
\[
\begin{aligned}
\sum_{m=0}^{\tau_N}\sum_{k=1}^{m}
(1+k)^{1-d/2}(1+m-k)^{1-d/2}
=
\sum_{k=1}^{\tau_N}(1+k)^{1-d/2}
\sum_{m=k}^{\tau_N}(1+m-k)^{1-d/2}
\le CI(\tau_N)^2.
\end{aligned}
\]
The last inequality follows from \eqref{e8.proof-basic}. These estimates include \(q=0\) and \(m=k\), and hence also \(\delta=\gamma\).

\medskip
Combining the estimates for \(I_{10}^{(a)}\), \(I_{10}^{(b,1)}\), and \(I_{10}^{(b,2)}\), and applying \eqref{e8.proof-basic}, we obtain
\begin{equation}\label{e8.proof-I4-bound}
\begin{aligned}
I_{10}
&\le C_T\bigl(X_0^0(1)+X_0^0(1)^2\bigr)
\frac{N\tau_N I(2[TN])^2}{V(R)^2}\\
&\le C_T\bigl(X_0^0(1)+X_0^0(1)^2\bigr)
\frac{\tau_N}{N}.
\end{aligned}
\end{equation}
Since \(I_8\le I_9+I_{10}\), \eqref{e8.proof-I7-I8}, \eqref{e8.proof-I7-bound}, \eqref{e8.proof-I9-bound}, and \eqref{e8.proof-I4-bound} give
\begin{equation}\label{e8.proof-part-i-bound}
\begin{aligned}
&\frac1{N^2}\sum_{n=\tau_N}^{[TN]-1}\sum_{|\beta|=n}
\mathbb E\left[
\mathbf1_{\{Y^\beta\ne\Delta\}}
\mathbf1_{\{n-\tau_N<\zeta_\beta^j\le n\}}
\bigl(I_\beta(n)+1\bigr)\right]\\
&\le
C_T\bigl(X_0^0(1)+X_0^0(1)^2\bigr)\frac{\tau_N}{N}
\longrightarrow0.
\end{aligned}
\end{equation}
The convergence follows from \eqref{e5.10} and \(\sup_R X_0^0(1)<\infty\). This proves part~(i).
\end{proof}

\subsection{Proof of Lemma~\ref{5l10.1}(ii)}

\begin{proof}
Retain \(I_9,I_{10}\) from the proof of part~(i). The case \(j=0\) is immediate, since \(\operatorname{nbr}_{\beta,\gamma}(n)\ne0\) implies \(\zeta_\gamma^0>|\gamma|\).
Fix \(j\in\{1,2\}\). The argument for \eqref{e8.proof-collision-union}, applied
to \(\gamma\) with lower bound \(n-\tau_N\), gives, on \(\{Y^\gamma\ne\Delta\}\) 
\[
\mathbf1_{\{n-\tau_N<\zeta_\gamma^j\le|\gamma|\}}
\le
\sum_{i=n-\tau_N+1}^{|\gamma|}\sum_{|\delta|\le i-1}
\mathbf1_{\{Y^{\gamma|i}=Y^\delta\ne\Delta\}}.
\]
Hence the expression in \eqref{e8.recent-gamma} before taking the limit is bounded by
\begin{align}\label{e8.proof-gamma-reduction}
\frac1{NV(R)}\sum_{n=\tau_N}^{[TN]-1}\sum_{|\beta|=n}
\sum_{\substack{|\gamma|\le n,\ \gamma_0=\beta_0\\
                |\beta\wedge\gamma|>n-\tau_N}}
\mathbb E\bigg[
\operatorname{nbr}_{\beta,\gamma}(n)
\sum_{i=n-\tau_N+1}^{|\gamma|}\sum_{|\delta|\le i-1}
\mathbf1_{\{Y^{\gamma|i}=Y^\delta\ne\Delta\}}\bigg].
\end{align}
The terms with \(\beta=\gamma\) vanish because \(0\notin\mathcal N(0)\). For the remaining pairs put \(\alpha=\beta\wedge\gamma\) and \(r=|\alpha|\), so that \(n-\tau_N<r\le n-1\) and \(r\le|\gamma|\). Since \(\gamma|i=\beta|i\) for \(i\le r\), the sum over \(i\le r\) on the right-hand side of \eqref{e8.proof-gamma-reduction} equals \(I_9\).

For \(i>r\), write \(|\beta|=r+\ell\) and \(|\gamma|=r+m\). Then \(1\le m\le\ell<\tau_N\), and \(i>n-\tau_N\) follows from \(r>n-\tau_N\). Enlarging the ranges to \(0\le r<[TN]\),
\(0\le\ell\le\tau_N\), and \(1\le m\le\tau_N\), and using \eqref{e4.3}, we bound the sum over \(i>r\) by
\begin{align*}
&\frac1{NV(R)}
\sum_{r=0}^{[TN]-1}\sum_{|\alpha|=r}
\sum_{\ell=0}^{\tau_N}\sum_{m=1}^{\tau_N}
\sum_{\substack{\beta\ge\alpha\\|\beta|=r+\ell}}
\sum_{\substack{\gamma\ge\alpha,\ |\gamma|=r+m\\
                \beta\wedge\gamma=\alpha}}\\
&\qquad{}\times\mathbb E\bigg[
\mathbf1_{\{Y^\beta-Y^\gamma\in\mathcal N(0)\}}
\sum_{i=r+1}^{r+m}\sum_{|\delta|\le i-1}
\mathbf1_{\{Y^{\gamma|i}=Y^\delta\ne\Delta\}}\bigg]=I_{10}.
\end{align*}
On the enlarged rectangle \(0\le\ell\le\tau_N\), \(1\le m\le\tau_N\), exchanging \((\beta,\ell)\) with \((\gamma,m)\) gives a bijection onto the index set defining \(I_{10}\) in \eqref{e8.proof-I4}. It carries the sum along \(\gamma\) to the sum along \(\beta\), leaves \(\alpha\) and the restriction \(|\delta|\le i-1\) unchanged, and preserves the neighbour indicator because \(-\mathcal N(0)=\mathcal N(0)\). By \eqref{e8.proof-I9-bound} and \eqref{e8.proof-I4-bound}, the expression in \eqref{e8.proof-gamma-reduction} is at most
\[
I_9+I_{10}
\le C_T\bigl(X_0^0(1)+X_0^0(1)^2\bigr)
\frac{\tau_N}{N}\longrightarrow0.
\]
This proves part~(ii) and completes the proof of Lemma~\ref{5l10.1}.
\end{proof}

\clearpage

\def\cprime{$'$}

\appendix

\section{Proofs of Lemmas~\ref{l2.1}--\ref{l2.4}}
\label{app:four-easy}

Fix \(T>0\), \(\theta\in\mathbb R\), and \(\phi\in C_b^3(\mathbb R^d)\). We use \(\mathcal H_\beta\), \(\mathcal G_n\), and \(\mathcal F_t^N\) from \eqref{5e11.24} and \eqref{e2.filtrations}. Constants \(C\) may depend on \(d,T,\theta,\phi\), but not on \(R\) or \(X_0^0(1)\). All limits below are as \(R\to\infty\), and we use \(\sup_R X_0^0(1)<\infty\).

By \eqref{5e1.32}, \((Z_n^0(1))_{n\ge0}\) is a Galton--Watson process with deterministic initial size \(Z_0^0(1)=NX_0^0(1)\) and offspring distribution \(\operatorname{Bin}(V(R),p(R))\). By \eqref{6e1.4},
\[
\mathbb E[Z_{n+1}^0(1)\mid\mathcal G_n]
=\Big(1+\frac\theta N\Big)Z_n^0(1),
\qquad
\operatorname{Var}(Z_{n+1}^0(1)\mid\mathcal G_n)
=\Big(1+\frac\theta N\Big)(1-p(R))Z_n^0(1).
\]
Taking expectations and iterating gives, for every integer \(n\ge0\),
\begin{equation}\label{eq:four-easy-GW-moments}
\begin{aligned}
\mathbb E[Z_n^0(1)]
&=Z_0^0(1)\Big(1+\frac\theta N\Big)^n,\\
\mathbb E[Z_n^0(1)^2]
&=Z_0^0(1)^2\Big(1+\frac\theta N\Big)^{2n}
+Z_0^0(1)(1-p(R))
\sum_{k=0}^{n-1}\Big(1+\frac\theta N\Big)^{2n-k-1}.
\end{aligned}
\end{equation}
These identities also apply when \(Z_0^0(1)=1\). By \eqref{e4.9},
\begin{equation}\label{eq:four-easy-mass-second-moment}
\sup_{0\le n\le[TN]}\mathbb E[Z_n^0(1)^2]
\le C N^2\bigl(X_0^0(1)+X_0^0(1)^2\bigr).
\end{equation}
Put \(m_R=1+\theta/N\). The process \((m_R^{-n}Z_n^0(1))_{n\ge0}\) is a square-integrable \((\mathcal G_n)\)-martingale. For sufficiently large \(R\), \(|\log m_R|\le 2|\theta|/N\), so \(m_R^{\pm n}\le C\) for \(0\le n\le[TN]\). Doob's \(L^2\) inequality and \eqref{eq:four-easy-mass-second-moment} give the first bound below. The second follows by Cauchy--Schwarz.
\begin{equation}\label{eq:four-easy-mass-bound}
\begin{aligned}
\mathbb E\Big[\sup_{0\le t\le T}X_t^0(1)^2\Big]
&=N^{-2}\mathbb E\Big[\max_{0\le n\le[TN]}Z_n^0(1)^2\Big]\\
&\le C N^{-2}\mathbb E[Z_{[TN]}^0(1)^2]
\le C\bigl(X_0^0(1)+X_0^0(1)^2\bigr),\\
\mathbb E\Big[\sup_{0\le t\le T}X_t^0(1)\Big]
&\le C\bigl(X_0^0(1)+\sqrt{X_0^0(1)}\bigr).
\end{aligned}
\end{equation}
Both bounds are uniform in \(R\) whenever \(\sup_R X_0^0(1)<\infty\), as holds under weak convergence of the initial measures.

\begin{proof}[Proof of Lemma~\ref{l2.1}]
By \eqref{5e1.9}--\eqref{5e1.10},
\[
    D_t^{1,j}(\phi)
    =\frac{\theta}{N}\sum_{n=0}^{[tN]-1}X_{n/N}^j(\phi).
\]
Since \(X_s^j=X_{n/N}^j\) for \(n/N\le s<(n+1)/N\),
\[
    \theta\int_0^tX_s^j(\phi)\,ds
    =D_t^{1,j}(\phi)
     +\theta\Big(t-\frac{[tN]}{N}\Big)
      X_{[tN]/N}^j(\phi).
\]
It follows from \(X^j\le X^0\) and \eqref{eq:four-easy-mass-bound} that
\[
    \mathbb E\Big[
      \sup_{0\le t\le T}
      \Big|D_t^{1,j}(\phi)
      -\theta\int_0^tX_s^j(\phi)\,ds\Big|
    \Big]
    \le\frac{C}{N}
      \mathbb E\Big[\sup_{0\le t\le T}X_t^0(1)\Big]
    \longrightarrow0.
\]
\end{proof}

\begin{proof}[Proof of Lemma~\ref{l2.2}]
By \eqref{5e1.11} and \eqref{5e1.10}, \(M_0^j(\phi)=0\) and
\[
 M_t^j(\phi)
 =\frac1N\sum_{m=0}^{[tN]-1}\sum_{|\beta|=m}
 1_{\{\zeta_\beta^j>m\}}
 \phi\left(\frac{Y^\beta}{\sqrt N}\right)
 \sum_{i=1}^{V(R)}
 \bigl(B^{\beta\vee i}-p(R)\bigr).
\]
Moreover,
\begin{align*}
M_{(n+1)/N}^j(\phi)-M_{n/N}^j(\phi)
=\frac1N\sum_{|\beta|=n}
 1_{\{\zeta_\beta^j>n\}}
 \phi\left(\frac{Y^\beta}{\sqrt N}\right)
 \sum_{i=1}^{V(R)}
 \bigl(B^{\beta\vee i}-p(R)\bigr).
\end{align*}
For \(|\beta|=n\), \(Y^\beta\) and \(\mathbf1_{\{\zeta_\beta^j>n\}}\) are \(\mathcal G_n\)-measurable by \eqref{5e1.4} and \eqref{e2.filtrations}. The variables \(B^{\beta\vee i}\), \(|\beta|=n\), \(1\le i\le V(R)\), are mutually independent, independent of \(\mathcal G_n\), and have mean \(p(R)\). Hence
\[
\mathbb E\left[M_{(n+1)/N}^j(\phi)-M_{n/N}^j(\phi)
\,\middle|\,\mathcal G_n\right]=0,
\]
and, for \(|\beta|=|\gamma|=n\) and \(1\le i,k\le V(R)\),
\begin{equation}\label{eq:four-easy-bernoulli-orthogonality}
\mathbb E\left[
(B^{\beta\vee i}-p(R))(B^{\gamma\vee k}-p(R))
\,\middle|\,\mathcal G_n\right]
=p(R)(1-p(R))\mathbf1_{\{(\beta,i)=(\gamma,k)\}}.
\end{equation}
Expanding the square and using \eqref{eq:four-easy-bernoulli-orthogonality}, \eqref{6e1.4}, and \eqref{5e1.9}, we obtain
\begin{equation}\label{eq:four-easy-M-increment}
\begin{aligned}
&\mathbb E\left[
\bigl(M_{(n+1)/N}^j(\phi)-M_{n/N}^j(\phi)\bigr)^2
\,\middle|\,\mathcal G_n\right]\\
&=\frac{V(R)p(R)(1-p(R))}{N^2}
\sum_{|\beta|=n}\mathbf1_{\{\zeta_\beta^j>n\}}
\phi^2\Big(\frac{Y^\beta}{\sqrt N}\Big)\\
&=\frac{(1+\theta/N)(1-p(R))}{N}X_{n/N}^j(\phi^2).
\end{aligned}
\end{equation}
By \eqref{5e1.4}, \eqref{5e1.24} and \eqref{eq:four-easy-GW-moments},
\[
\mathbb E[X_{n/N}^j(\phi^2)]
\le\|\phi\|_\infty^2
\Big(1+\frac\theta N\Big)^n X_0^0(1)<\infty.
\]
Together with \eqref{eq:four-easy-M-increment}, this shows that \((M_{n/N}^j(\phi))_{n\ge0}\) is a square-integrable \((\mathcal G_n)\)-martingale. Equivalently, \((M^j(\phi))_{t\ge0}\) is an \((\mathcal F_t^N)\)-martingale. Summing \eqref{eq:four-easy-M-increment} gives
\begin{align}\label{eq:four-easy-bracket}
\langle M^j(\phi)\rangle_t
&=\frac{V(R)p(R)(1-p(R))}{N^2}
\sum_{n=0}^{[tN]-1}\sum_{|\beta|=n}
\mathbf1_{\{\zeta_\beta^j>n\}}
\phi^2\Big(\frac{Y^\beta}{\sqrt N}\Big)\notag\\
&=\Big(1+\frac\theta N\Big)(1-p(R))
\int_0^{[tN]/N}X_s^j(\phi^2)\,ds.
\end{align}
By the inclusion of surviving labels in Lemma~\ref{l1.3} and their representation in \eqref{5e1.4}, \(\mathbf1_{\{\zeta_\beta^1>n\}}\le
\mathbf1_{\{\zeta_\beta^2>n\}}\), so
\[
\big(\mathbf1_{\{\zeta_\beta^2>n\}}
-\mathbf1_{\{\zeta_\beta^1>n\}}\big)^2
=\mathbf1_{\{\zeta_\beta^2>n\}}
-\mathbf1_{\{\zeta_\beta^1>n\}}.
\]
Replacing \(\mathbf1_{\{\zeta_\beta^j>n\}}\) by $\mathbf1_{\{\zeta_\beta^2>n\}}
-\mathbf1_{\{\zeta_\beta^1>n\}}$ in \eqref{eq:four-easy-M-increment}, using the preceding identity and summing \(n\) from $0$ to $[tN]-1$, we obtain
\begin{equation}\label{eq:four-easy-difference-bracket}
\langle M^2(\phi)-M^1(\phi)\rangle_t
=\left(1+\frac{\theta}{N}\right)(1-p(R))\int_0^{[tN]/N}\left(X_s^2(\phi^2)-X_s^1(\phi^2)\right)\,ds.
\end{equation}
Finally, \eqref{eq:four-easy-bracket} implies
\begin{align*}
&\mathbb E\Big[\sup_{0\le t\le T}
\Big|\langle M^j(\phi)\rangle_t
-\int_0^tX_s^j(\phi^2)\,ds\Big|\Big]\\
&\le
\left|\Big(1+\frac\theta N\Big)(1-p(R))-1\right|
\mathbb E\left[\int_0^TX_s^0(\phi^2)\,ds\right]
+\frac{\|\phi\|_\infty^2}{N}
\mathbb E\Big[\sup_{0\le s\le T}X_s^0(1)\Big]
\longrightarrow0,
\end{align*}
by \eqref{6e1.4}, \(V(R)\to\infty\), and \eqref{eq:four-easy-mass-bound}. Since \(0\le X_s^2(\phi^2)-X_s^1(\phi^2)\le X_s^0(\phi^2)\), the same estimate applied to \eqref{eq:four-easy-difference-bracket} gives
\[
\mathbb E\left[\sup_{0\le t\le T}
\Big|\langle M^2(\phi)-M^1(\phi)\rangle_t
-\int_0^t\bigl(X_s^2(\phi^2)-X_s^1(\phi^2)\bigr)\,ds\Big|
\right]\longrightarrow0.
\]
\end{proof}

\begin{proof}[Proof of Lemma~\ref{l2.3}]
Recall that
\begin{align*}
D_t^{2,j}(\phi) = \frac{1}{N} \sum_{n=0}^{[tN]-1} \sum_{|\beta|=n} 1_{\{\zeta_\beta^j > n\}} \sum_{i=1}^{V(R)} B^{\beta \vee i} \left[ \phi\left(\frac{Y^\beta + W^{\beta \vee i}}{\sqrt{N}}\right) - \phi\left(\frac{Y^\beta}{\sqrt{N}}\right) \right]. 
\end{align*}
For \(|\beta|=n\) and \(1\le i\le V(R)\), define
\begin{equation}\label{l2.4_e6}
\delta_{\phi,N}(\beta,i):=
\begin{cases}
\displaystyle
\phi\Big(\frac{Y^\beta+W^{\beta\vee i}}{\sqrt N}\Big)
-\phi\Big(\frac{Y^\beta}{\sqrt N}\Big),&Y^\beta\ne\Delta,\\[2mm]
0,&Y^\beta=\Delta.
\end{cases}
\end{equation}
Then 
\[
        D_t^{2,j}(\phi)
        =
        \frac1N
        \sum_{n=0}^{[tN]-1}
        \sum_{|\beta|=n}
        1_{\{\zeta_\beta^j>n\}}
        \sum_{i=1}^{V(R)}
        B^{\beta\vee i}\delta_{\phi,N}(\beta,i).
\]
We decompose $D_t^{2,j}(\phi)$ as follows
\begin{align}
    D_t^{2,j}(\phi) = A_t^j(\phi) + \cM_t^j(\phi),\label{l2.3_e1}
\end{align}
where
\begin{align}
A_t^j(\phi) &:= \frac{1}{N} \sum_{n=0}^{[tN]-1} \sum_{|\beta|=n} 1_{\{\zeta_\beta^j > n\}} \sum_{i=1}^{V(R)} \mathbb{E}\left[ B^{\beta \vee i} \delta_{\phi,N}(\beta,i) \mid \mathcal{G}_n \right], \label{l2.3_e2}\\
\cM_t^j(\phi) &:= \frac{1}{N} \sum_{n=0}^{[tN]-1} \sum_{|\beta|=n} 1_{\{\zeta_\beta^j > n\}} \sum_{i=1}^{V(R)} \left( B^{\beta \vee i} \delta_{\phi,N}(\beta,i) - \mathbb{E}\left[ B^{\beta \vee i} \delta_{\phi,N}(\beta,i) \mid \mathcal{G}_n \right] \right). \label{l2.3_e3}
\end{align}
Since \(B^{\beta\vee i}\) and \(\delta_{\phi,N}(\beta,i)\) are conditionally independent given \(\mathcal G_n\), and \(\mathbb E[B^{\beta\vee i}\mid\mathcal G_n]=p(R)\), we have
\begin{align}\label{l2.3_e4}
\mathbb E[B^{\beta\vee i}\delta_{\phi,N}(\beta,i)\mid\mathcal G_n]
=p(R)\mathbb E[\delta_{\phi,N}(\beta,i)\mid\mathcal G_n].
\end{align}
Set \(C_R:=R(R+1)(2R+1)^d/(V(R)R^2)\), so that \(C_R\to1\).
For \(w\in\mathbb R^d\), write \(w_m\) for its \(m\)-th coordinate. By the symmetry of \(\mathcal N(0)\), for \(1\le m,\ell\le d\),
\begin{equation}\label{eq:four-easy-step-moments}
\frac1{V(R)}\sum_{w\in\mathcal N(0)}w_m=0,
\qquad
\frac1{V(R)}\sum_{w\in\mathcal N(0)}w_mw_\ell
=\frac{C_R}{3}\mathbf1_{\{m=\ell\}},
\end{equation}
where the second identity follows from
$$
\frac{1}{V(R)} \sum_{w \in \mathcal{N}(0)} w_m^2=\frac{(2 R+1)^{d-1}}{V(R) R^2} \sum_{a=-R}^R a^2=\frac{R(R+1)(2 R+1)^d}{3 V(R) R^2}=\frac{C_R}{3} .
$$
For \(Y^\beta\ne\Delta\), Taylor's formula and \eqref{eq:four-easy-step-moments} give
\begin{align}\label{l2.3_e5}
\mathbb E[\delta_{\phi,N}(\beta,i)\mid\mathcal G_n]\notag
&=\frac1{V(R)}\sum_{w\in\mathcal N(0)}
\left[\phi\left(\frac{Y^\beta+w}{\sqrt N}\right)
-\phi\left(\frac{Y^\beta}{\sqrt N}\right)\right]\notag\\
&=\frac1{\sqrt N V(R)}\sum_{m=1}^{d}
\partial_m\phi\left(\frac{Y^\beta}{\sqrt N}\right)
\sum_{w\in\mathcal N(0)}w_m\notag\\
&\qquad+\frac1{2NV(R)}\sum_{m,\ell=1}^{d}
\partial_{m\ell}\phi\left(\frac{Y^\beta}{\sqrt N}\right)
\sum_{w\in\mathcal N(0)}w_mw_\ell+R_N^\beta\notag\\
&=\frac{C_R}{6N}\Delta\phi\left(\frac{Y^\beta}{\sqrt N}\right)
+R_N^\beta,
\end{align}
where \(R_N^\beta\) denotes the remainder.  Set \(R_N^\beta=0\) when \(Y^\beta=\Delta\). Since \(\phi\in C_b^3(\mathbb R^d)\) and \(\mathcal N(0)\subset[-1,1]^d\),
\[
\sup_{\beta:Y^\beta\ne\Delta}|R_N^\beta|
\le\frac1{6N^{3/2}}\sum_{m,\ell,k=1}^{d}
\|\partial_{m\ell k}\phi\|_\infty
\le CN^{-3/2}.
\]
Substituting \eqref{l2.3_e4} and \eqref{l2.3_e5} into \eqref{l2.3_e2}, and using \eqref{6e1.4} and \eqref{5e1.9}, we obtain
\[
A_t^j(\phi)=\Big(1+\frac\theta N\Big)C_R
\frac1N\sum_{n=0}^{[tN]-1}X_{n/N}^j\Big(\frac{\Delta\phi}{6}\Big)
+\mathcal R_t,
\]
where
\[
\mathcal R_t:=\frac{1+\theta/N}{N}
\sum_{n=0}^{[tN]-1}\sum_{|\beta|=n}
\mathbf1_{\{\zeta_\beta^j>n\}}R_N^\beta.
\]
By \eqref{eq:four-easy-GW-moments} and \eqref{e4.9},
\[
\mathbb E\Big[\sup_{0\le t\le T}|\mathcal R_t|\Big]
\le C N^{-3/2}\sum_{n=0}^{[TN]-1}\mathbb E[X_{n/N}^0(1)]
\le\frac{CX_0^0(1)}{\sqrt N}\longrightarrow0.
\]
Moreover,
\begin{align*}
&\sup_{0\le t\le T}
\bigg|\frac1N\sum_{n=0}^{[tN]-1}
X_{n/N}^j\Big(\frac{\Delta\phi}{6}\Big)
-\int_0^tX_s^j\Big(\frac{\Delta\phi}{6}\Big)\,ds\bigg|
\le\frac{\|\Delta\phi\|_\infty}{6N}
\sup_{0\le t\le T}X_t^0(1).
\end{align*}
Thus, \eqref{eq:four-easy-mass-bound} and \((1+\theta/N)C_R\to1\) imply
\begin{equation}\label{eq4_mart}
\mathbb E\left[\sup_{0\le t\le T}
\bigg|A_t^j(\phi)-\int_0^tX_s^j\Big(\frac{\Delta\phi}{6}\Big)\,ds\bigg|
\right]\longrightarrow0.
\end{equation}

\medskip
It remains to show that $\lim_{R\to\infty} \E[\sup_{t\le T} |\cM_t^j(\phi)|]=0$.\\ 

For \(|\beta|=n\), set
\[D_\beta:=\sum_{i=1}^{V(R)}B^{\beta\vee i}\,\delta_{\phi,N}(\beta,i),\qquad\overline D_\beta:=\E[D_\beta\mid\mathcal G_n].\]
Then \eqref{l2.3_e3} gives
\[
\Delta\mathcal M_{n+1}^j(\phi)
:=\mathcal M_{(n+1)/N}^j(\phi)-\mathcal M_{n/N}^j(\phi)
=\frac1N\sum_{|\beta|=n}\mathbf1_{\{\zeta_\beta^j>n\}}
(D_\beta-\overline D_\beta).
\]
This is a \(\mathcal G_{n+1}\)-measurable finite sum of bounded variables, and
\[
\begin{aligned}
\mathbb E\left[
\Delta\mathcal M_{n+1}^j(\phi)\mid\mathcal G_n
\right]
=
\frac1N\sum_{|\beta|=n}
1_{\{\zeta_\beta^j>n\}}
\mathbb E\left[
D_\beta-\overline D_\beta\mid\mathcal G_n
\right] 
=0.
\end{aligned}
\]
Moreover, each increment is a finite sum of bounded random variables and is therefore square-integrable. Hence \((\mathcal M_{n/N}^j(\phi))_{n\ge0}\) is a square-integrable \((\mathcal G_n)\)-martingale.

For each \(n\ge0\), let \(\mathcal W_{n+1}\) be the \(\sigma\)-field generated by the offspring direction permutations of all generation-\(n\) parents, namely
\begin{equation}\label{eq:four-easy-W-sigma-field}
\mathcal W_{n+1}
:=\sigma\bigl(W^{\beta\vee i}:|\beta|=n,\ 1\le i\le V(R)\bigr).
\end{equation}
The conditional variance formula gives
\begin{equation}\label{eq1mart}
\begin{aligned}
\operatorname{Var}(D_\beta\mid\mathcal G_n)
=\mathbb E\left[
\operatorname{Var}(D_\beta\mid\mathcal G_n\vee\mathcal W_{n+1})
\,\middle|\,\mathcal G_n\right]
+\operatorname{Var}\left(
\mathbb E[D_\beta\mid\mathcal G_n\vee\mathcal W_{n+1}]
\,\middle|\,\mathcal G_n\right).
\end{aligned}
\end{equation}
Since $Y^\beta$ is $\cG_n$-measurable and $W^{\beta\vee i}$ is $\cW_{n+1}$-measurable, $\delta_{\phi,N}(\beta,i)$ are $\cG_n\vee\cW_{n+1}$-measurable for all $1\le i \le V(R)$. The Bernoulli variables \(\{B^{\beta\vee i}: |\beta|=n, 1\le i\le V(R)\}\) are independent of \(\mathcal G_n\vee\cW_{n+1}\), mutually independent, and have common mean $p(R)$. Therefore
\begin{align*}
\mathbb E[D_\beta\mid\mathcal G_n\vee\mathcal W_{n+1}]
&=p(R)\sum_{i=1}^{V(R)}\delta_{\phi,N}(\beta,i),\\
\operatorname{Var}(D_\beta\mid\mathcal G_n\vee\mathcal W_{n+1})
&=p(R)(1-p(R))\sum_{i=1}^{V(R)}\delta_{\phi,N}(\beta,i)^2.
\end{align*}
Since \(|\delta_{\phi,N}(\beta,i)|\le C N^{-1/2}\), \eqref{6e1.4} gives
\begin{align}\label{eq2_mart}
\E\bigl[\operatorname{Var}(D_\beta\mid\mathcal G_n\vee\cW_{n+1})
\mid\mathcal G_n\bigr]\le C_\phi p(R)V(R)N^{-1}\le\frac{C_\phi}{N}.
\end{align}
For the second term in \eqref{eq1mart}, the vector \((W^{\beta\vee i})_{i=1}^{V(R)}\) is a permutation of \(\mathcal N(0)\). Hence, on \(\{Y^\beta\ne\Delta\}\),
\[
\sum_{i=1}^{V(R)}\delta_{\phi,N}(\beta,i)
=
\sum_{w\in\mathcal N(0)}
\left[
\phi\bigg(\frac{Y^\beta+w}{\sqrt N}\bigg)
-
\phi\bigg(\frac{Y^\beta}{\sqrt N}\bigg)
\right].
\]
The sum is zero when \(Y^\beta=\Delta\) by \eqref{l2.4_e6}. Thus the conditional mean \(p(R)\sum_i\delta_{\phi,N}(\beta,i)\) is a function of \(Y^\beta\) alone. It is \(\mathcal G_n\)-measurable, and
\begin{align}\label{eq3_mart}
\operatorname{Var}\left(
\mathbb E[D_\beta\mid\mathcal G_n\vee\mathcal W_{n+1}]
\mid\mathcal G_n
\right)=0.
\end{align}
Combining \eqref{eq1mart}--\eqref{eq3_mart} gives
\[\operatorname{Var}(D_\beta\mid\mathcal G_n)\le \frac{C_\phi}{N}.\]
For distinct parents \(\beta\ne\beta'\) with \(|\beta|=|\beta'|=n\), their offspring blocks are conditionally independent given \(\mathcal G_n\). Hence
\[
\mathbb E\left[
\bigl(D_\beta-\overline D_\beta\bigr)
\bigl(D_{\beta'}-\overline D_{\beta'}\bigr)
\mid\mathcal G_n
\right]=0.
\]
Since \(1_{\{\zeta_\beta^j>n\}}^2
=1_{\{\zeta_\beta^j>n\}}\), the preceding identity gives
\[
\begin{aligned}
\mathbb E\left[
\bigl(\Delta\mathcal M_{n+1}^j(\phi)\bigr)^2
\mid\mathcal G_n
\right]
&=
\frac1{N^2}\sum_{|\beta|=n}
1_{\{\zeta_\beta^j>n\}}
\operatorname{Var}(D_\beta\mid\mathcal G_n)\\
&\le
\frac{C_\phi}{N^3}\sum_{|\beta|=n}
1_{\{\zeta_\beta^j>n\}}
=
\frac{C_\phi}{N^2}X_{n/N}^j(1).
\end{aligned}
\]
Orthogonality of martingale increments, \eqref{eq:four-easy-GW-moments}, and \eqref{e4.9} yield
\[
\mathbb E[\mathcal M_T^j(\phi)^2]
=\sum_{n=0}^{[TN]-1}\mathbb E[(\Delta\mathcal M_{n+1}^j(\phi))^2]
\le\frac{C}{N^2}\sum_{n=0}^{[TN]-1}\mathbb E[X_{n/N}^0(1)]
\le\frac{CX_0^0(1)}{N}.
\]
By Doob's \(L^2\) inequality,
\[
\mathbb E\left[\sup_{0\le t\le T}|\mathcal M_t^j(\phi)|\right]
\le2\left(\mathbb E[\mathcal M_T^j(\phi)^2]\right)^{1/2}
\le C\sqrt{\frac{X_0^0(1)}N}\longrightarrow0.
\]
Together with \eqref{l2.3_e1} and \eqref{eq4_mart}, this proves the lemma.
\end{proof}

\begin{proof}[Proof of Lemma~\ref{l2.4}]
By \eqref{5e1.11} and \eqref{5e1.10},
\[
        E_t^j(\phi)
        =
        -
        \frac1N
        \sum_{n=0}^{[tN]-1}
        \sum_{|\beta|=n}
        1_{\{\zeta_\beta^j>n\}}
        \sum_{i=1}^{V(R)}
        \phi\left(\frac{Y^\beta+W^{\beta\vee i}}{\sqrt N}\right)
        (B^{\beta\vee i}-p(R))
        1_{\{Y^\beta+W^{\beta\vee i}\in S(R_n^{j-1})\}}.
\]
For \(j=0\), \(E_t^0(\phi)=0\) by \eqref{5e1.10}. Fix \(j\ge1\). For \(|\beta|=n\) and \(1\le i\le V(R)\), set
\[
\Phi_{\beta,i}:=
\phi\left(\frac{Y^\beta+W^{\beta\vee i}}{\sqrt N}\right)
1_{\{Y^\beta+W^{\beta\vee i}\in S(R_n^{j-1})\}},
\qquad Y^\beta\neq\Delta.
\]
Let $\Phi_{\beta,i}=0$ if $Y^\beta=\Delta$. By \eqref{5e1.11} and \eqref{5e1.10},
\[
\Delta E_{n+1}^j(\phi)
:=E_{(n+1)/N}^j(\phi)-E_{n/N}^j(\phi)
=-\frac1N\sum_{|\beta|=n}\mathbf1_{\{\zeta_\beta^j>n\}}
\sum_{i=1}^{V(R)}(B^{\beta\vee i}-p(R))\Phi_{\beta,i}.
\]
Recall \(\mathcal W_{n+1}\) from \eqref{eq:four-easy-W-sigma-field}. By \eqref{5e1.4}, \(\mathbf1_{\{\zeta_\beta^j>n\}}\Phi_{\beta,i}\) is \(\mathcal G_n\vee\mathcal W_{n+1}\)-measurable. The Bernoulli variables \(B^{\beta\vee i}\), \(|\beta|=n\), \(1\le i\le V(R)\), are mutually independent and jointly independent of \(\mathcal G_n\vee\mathcal W_{n+1}\). Therefore
\[
\mathbb E[\Delta E_{n+1}^j(\phi)
\mid\mathcal G_n\vee\mathcal W_{n+1}]=0
\]
and \begin{align*}
\mathbb E[(\Delta E_{n+1}^j(\phi))^2
\mid\mathcal G_n\vee\mathcal W_{n+1}]
&=\frac{p(R)(1-p(R))}{N^2}
\sum_{|\beta|=n}\mathbf1_{\{\zeta_\beta^j>n\}}
\sum_{i=1}^{V(R)}\Phi_{\beta,i}^2\\
&\le\frac{\|\phi\|_\infty^2p(R)}{N^2}
\sum_{|\beta|=n}\mathbf1_{\{\zeta_\beta^j>n\}}
\sum_{i=1}^{V(R)}
\mathbf1_{\{Y^\beta+W^{\beta\vee i}\in S(R_n^{j-1})\}}.
\end{align*}
Taking conditional expectations given \(\mathcal G_n\) shows that \(E^j(\phi)\) is a square-integrable \((\mathcal F_t^N)\)-martingale. By \eqref{5e1.4} and \eqref{5e1.24}, every label surviving in \(Z^k\) also survives in \(Z^0\), for each \(k\ge0\). Hence \(\mathbf1_{\{\zeta_\beta^j>n\}}\le \mathbf1_{\{\zeta_\beta^0>n\}}\) and \(S(R_n^{j-1})\subseteq S(R_n^0)\). Orthogonality of the increments and \(p(R)\le C/V(R)\) from \eqref{6e1.4} now give
\begin{equation}\label{error_eq1}
\begin{aligned}
\mathbb E[E_T^j(\phi)^2]
&=\sum_{n=0}^{[TN]-1}\mathbb E[(\Delta E_{n+1}^j(\phi))^2]\\
&\le\frac{C}{N^2}\mathbb E\bigg[
\sum_{n=0}^{[TN]-1}\sum_{|\beta|=n}
\mathbf1_{\{\zeta_\beta^0>n\}}\frac1{V(R)}
\sum_{i=1}^{V(R)}
\mathbf1_{\{Y^\beta+W^{\beta\vee i}\in S(R_n^0)\}}
\bigg]\\
&\le\frac{C}{N}\bigl(X_0^0(1)+X_0^0(1)^2\bigr).
\end{aligned}
\end{equation}
Here the last inequality applies Lemma~\ref{l1.0} to the collision sum with normalization \(1/N\). Finally, Doob's \(L^2\) inequality gives
\[
\mathbb E\Big[\sup_{0\le t\le T}|E_t^j(\phi)|\Big]
\le2\left(\mathbb E[E_T^j(\phi)^2]\right)^{1/2}
\le C\Big(\frac{X_0^0(1)+X_0^0(1)^2}{N}\Big)^{1/2}
\longrightarrow0.
\]
\end{proof}

\end{document}